\documentclass[11pt]{article}
\usepackage{faktor}
\usepackage{amsfonts}
\usepackage{amssymb}
\usepackage{amsmath}
\usepackage{amsthm}
\usepackage{hyperref}
\usepackage{appendix}
\usepackage{cleveref}
\usepackage{mathrsfs}
\usepackage{marvosym}
\usepackage[T1]{fontenc}
\usepackage{epsfig,epic,eepic}
\usepackage[all]{xy}
\usepackage{xcolor}
\usepackage{enumitem}
\usepackage[normalem]{ulem}
\usepackage{bm}

\usepackage{graphicx}

\DeclareFontFamily{U}{wncy}{}
\DeclareFontShape{U}{wncy}{m}{n}{<->wncyr10}{}
\DeclareSymbolFont{mcy}{U}{wncy}{m}{n}
\DeclareMathSymbol{\sha}{\mathord}{mcy}{"78}

\newcommand{\R}{\mathbb R}
\newcommand{\Q}{\mathbb Q}
\newcommand{\T}{\mathbf T}
\newcommand{\Z}{\mathbb Z}
\newcommand{\ZZ}{\mathbb Z}
\newcommand{\RR}{\mathbb R}
\newcommand{\NN}{\mathbb N}
\newcommand{\pr}{\mathbb P}
\newcommand{\ppp}{(\pr\times\pr)}

\newcommand{\Homeo}{\operatorname{Homeo}}
\newcommand{\Id}{\operatorname{Id}}

\newcommand{\N}{\mathbb N}

\newcommand{\ta}{\mathtt a}
\newcommand{\tb}{\mathtt b}

\newcommand{\tr}{\mathtt r}
\newcommand{\tk}{\mathtt u}

\newcommand{\ttt}{\mathtt t}

\newcommand{\cC}{\mathcal C}

\newcommand{\hip}{\vskip .1cm\noindent}

\newcommand{\mrm}{\mathrm}
\newcommand{\wP}{\widetilde {\mathbb P}}

\newcommand{\ff}{\mathcal F}
\renewcommand{\gg}{\mathcal G}
\newcommand{\wff}{\widetilde{\mathcal F}}
\newcommand{\wgg}{\widetilde{\mathcal G}}

\newcommand{\hh}{\mathcal H}\newcommand{\kk}{\mathcal K}
\newcommand{\nhx}{\operatorname{NH}_X}

\newcommand{\card}{\operatorname{Card}}

\newcommand{\Hom}{\operatorname{Hom}}

\newcommand{\cU}{\mathcal U}
\newcommand{\cF}{\mathcal F}
\newcommand{\cG}{\mathcal G}
\newcommand{\cX}{\mathcal X}
\newcommand{\cY}{\mathcal Y}
\newcommand{\cZ}{\mathcal Z}

\newcommand{\Int}{\operatorname{int}}

\newcommand{\ms}{^{-1}}

\newcommand{\Xt}{X^{\mathrm {top}}}
\newcommand{\SpProj}{\boldmath{\mathcal P}} 

\newcommand{\Sp}{\operatorname{Seq}_p}
\newcommand{\Spp}{\operatorname{Seq}_\infty}

\newcommand{\nppppt}{\operatorname{\mathbf{NP}}^\circ_{\mathbb P\times\mathbb P}}
\newcommand{\ppppmh}{\operatorname{\mathbf P}^{*,1}_{\mathbb P\times\mathbb P}}
\newcommand{\pppp}{\operatorname{\mathbf P}_{\mathbb P\times\mathbb P}}
\newcommand{\ppppmhp}{\operatorname{\mathbf P}^{*,hp}_{\mathbb P\times\mathbb P}}
\newcommand{\ppppmfg}{\operatorname{\mathbf P}^{*,fg}_{\mathbb P\times\mathbb P}}

\newcommand{\roic}{\kappa}

\newtheorem{enonce}{}[section]

\newtheorem{thm}[enonce]{Theorem}
\newtheorem{theo}[enonce]{Theorem}
\newtheorem{cor}[enonce]{Corollary}
\newtheorem{prop}[enonce]{Proposition}
\newtheorem{lem}[enonce]{Lemma}

\newtheorem{fact}[enonce]{Fact}
\newtheorem{claim}[enonce]{Claim}

\theoremstyle{definition}
\newtheorem{defi}[enonce]{Definition}

\theoremstyle{remark}
\newtheorem{rema}[enonce]{Remark}
\newtheorem{nota}[enonce]{Notations}
\newtheorem{example}[enonce]{Example}

\title{Foliations on closed surfaces, I}
\author{Nicolas Gourmelon and Pierre Mounoud}
\date{}
\begin{document}
\maketitle
\begin{abstract}
We show that $C^r$-foliation on a closed surface $M$ (a torus or a Klein bottle) are, up to $C^r$-equivalence, in canonical bijection with $C^r$-isomorphism classes of certain actions of the fundamental group of $M$ on certain possibly non-Hausdorff 1-dimensional manifolds, which we call needled lines. To do so we extend to foliations with Reeb components the classical suspension procedure. As an application, we classify transversely projective foliations and transverse pairs of such foliations on the torus. 
\end{abstract}
\tableofcontents

\section{Introduction}
Recall that two foliations of a manifold are called $C^r$-equivalent if there a $C^r$-diffeomorphism that sends one on the other.
This paper is a first of two papers whose goal is to fully classify foliations of closed surfaces up to equivalence, in particular to give a moduli space of classes of foliations up to higher regularity equivalence. This first paper deals with:
\begin{itemize}
\item Classifying foliations  of surfaces, up to equivalence, through the action of the fundamental groups of the spaces of leaves. 
\item Classifying pairs of transverse foliations, up to equivalence, through pairs of so-called couplings of actions as before.
\item Describing the moduli space of transversely projective foliations of surfaces. 
\end{itemize}
 The second paper starts with the observation that a little known result of Hitchin contradicts the classification of Yoccoz of the diffeomorphisms of circles, in the rational rotation number case. Then in that second paper we will:
 \begin{itemize}
 \item prove that, contrary to what was until now believed, characterizing the smooth conjugacy class of a Morse-Smale diffeomorphism of the circle needs much more than the data of the Lyapunov exponents  and the Mather invariants between consecutive periodic points. In particular we will provide a modulus that fibers both above the Mather invariants and above the Hitchin invariant.
 \item Use it to fully describe the moduli space of analytic (resp. smooth) conjugacy classes of analytic diffeomorphisms of the circle not conjugate to rotations. By a standard correspondence, this also classifies  foliations of surfaces without Reeb components.
 \item Applying the correspondence established in the first paper, we will deduce a surprisingly simple  classification of real analytic (resp. smooth) foliations of surfaces, up to diffeomorphisms. 




 \end{itemize}

 In this first paper we work with objects of regularity $C^r$, where $r\in \N\cup\{\infty,\omega\}$\footnote{Unless specified, the results also work for $r=0$, where $C^0$-diffeomorphisms mean homeomorphisms.}
 As is well-known, if a $C^r$-foliation $\cF$ of the torus $\mathbb T^2$ has no Reeb component, it admits transverse circles that intersect all leaves.
  Given such a circle $\cC$ and an orientation of $\cF$, it is possible to define a first return map of $\ff$ on $\cC$. This map is a diffeomorphism of $\cC$ and it is possible to reconstruct $\ff$ from it through the usual suspension procedure.
 This gives a correspondence between $C^r$-diffeomorphy classes of $C^r$-foliations of the torus with no Reeb components and $C^r$-conjugacy classes of $C^r$-diffeomorphisms of the circle.
 Conjugacy classes of diffeomorphism of the circle have been studied in the works of Poincaré, Denjoy, Arnold, Herman, Yoccoz, among others, in order of increasing conjugacy regularity and, coincidentally, in chronological order.

 The first problem is that this correspondence is not one to one, since it involves the choice of an oriented transverse circle, and since the first return map on two non-isotopic such circles are in general not conjugate diffeomorphisms. The second problem is that this leaves out the foliations with Reeb components, that is, most of the foliations: the connected components of the space of foliations are in canonical bijection with the set of group homomorphisms $\Hom(\ZZ^2,\ZZ)$, see \cite{Bru}, and the foliations with no Reeb connected components are all in the  component corresponding to the null homomorphism.

A way to deal with the first problem is to notice that two diffeomorphisms of the circle suspend into equivalent foliations of the torus (that is, such that a diffeomorphism sends one on the other) if and only if their induced $\ZZ^2$-actions to the universal cover of the circle are isomorphic in a sense defined later on. This can be seen as the action of the fundamental group of the foliated manifold (here the torus) on the space of leaves of the lifted foliation at the universal cover.  
This point of view extends naturally to foliations with Reeb components enabling us to deal also with the second problem. This was initially introduced in all generality by Haefliger~\cite{Haef}, and the strategy in was used for  example by Barbot~\cite{Barb1} in his characterization of topological equivalence for Anosov flows.

Consider a closed (ie compact and without boundary) surface $M$ endowed with a $C^r$-foliation $\ff$. Recall that $M$ has to be a torus or a Klein bottle. Denote by $\wff$ its lift to the universal cover $\widetilde M\simeq  \R^2$. It has been known since works by Haefliger and Reeb~\cite{RH} that the leaf space $X$ of $\wff$ is a simply-connected $1$-dimensional $C^r$-manifold, which is  generally non-Hausdorff. Since the action of the fundamental group $\Gamma=\pi_1(M)$ by deck transformations on $\widetilde M$ preserves $\widetilde \ff$, it induces a {\em $C^r$-action} on $X$, that is, an action by $C^r$-diffeomorphisms. 
We refer to this as the  \emph{holonomy action} of $\ff$. Conversely, a foliation whose holonomy action is a given action $\Gamma\curvearrowright X$ will be called a {\em suspension} of that action.

Before we state our main result, we introduce some terminology. 
A \emph{needled line} $X$ is a  $C^r$-manifold that either is diffeomorphic to $\R$ or  is obtained from $\R$ by removing an infinite number of pairwise disjoint open bounded intervals $I_i\subset \R$, and replacing each by what we call a {\em needle} $N$, so that $N\subset X$ is an open set diffeomorphic to $\R$ and its closure is a "double origin half-line", whose double origin is the initial boundary $\partial I$. In the latter case, $X$ is not Hausdorff.

\begin{figure}[h!]
 \def\svgwidth{420pt}           
 {\small 
 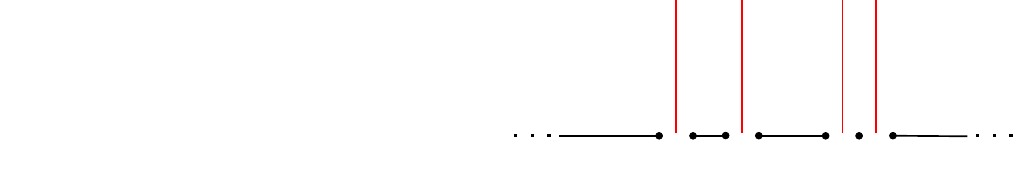}
 \caption{\small A needled line $X$
 where $\bm{.{\raisebox{3.5pt}{|}}.}$ depicts a double-origin half-line.}
 \label{f.spikedline}\label{f.anchon}
 \end{figure} 

\begin{example}
    Given a foliation on a closed surface, the space of leaves $X$ of its lift to the universal cover is a needled line, as proven by Bouma and van Est~\cite{BvE}.
\end{example}

Two group actions on $C^r$-manifolds $\Gamma\curvearrowright X$ and $\Delta\curvearrowright Y$  are {\em $C^r$-isomorphic} if there exists a $C^r$-diffeomorphism $g\colon X\to Y$ and an isomorphism $A\colon \Gamma\to \Delta$ such that the following diagram commutes for each $\gamma\in \Gamma$:
\[\xymatrix{X \ar[rr]^{x\mapsto \gamma\cdot x} \ar[d]^g && X \ar[d]^g \\
           Y \ar[rr]^{x\mapsto A\gamma\cdot x} && Y}.\]
It is clear that the holonomy actions of a pair of $C^r$-equivalent foliations are $C^r$-isomorphic. 

Recall finally that the {\em wandering set} of an action $\Gamma\curvearrowright X$ is the set of points $x\in X$ that admit a neighborhood $U\subset X$ such that 
$\#\{\gamma\in \Gamma\,|\, \gamma\cdot U\cap U\neq\emptyset\}<\infty$.

We have seen that to any $C^r$-foliation on a closed surface $M$ we associate its holonomy action, which is a $C^r$-action of $\Gamma$, the fundamental group of $M$, on a $1$-dimensional $C^r$-manifold.
The following result classifies $C^r$-foliations by characterizing the holonomy actions and proving that they actually determine the foliations. 
Note that its proof only assumes the $C^0$-classification of foliations on closed surfaces, as found in \cite{HH}. Our approach may be compared to that of Barthelmé, Fenley and Mann~\cite{BFM} who gave simple conditions under which a group acting on a bifoliated plane comes from the induced action of a pseudo-Anosov flow on its orbit space.

\begin{theo}\label{theointro}
A $C^r$-action of a group $\Gamma$ on a $1$-dimensional manifold $X$ is the holonomy action of a $C^r$-foliation on a closed surface if and only if the following holds:
\begin{itemize}
    \item the group $\Gamma$ is isomorphic either to $\Z^2$ or the Klein bottle group  $\langle \ta,\tb |\ta\tb=\tb^{-1}\ta\rangle$,
    \item $X$ is a needled line,
    \item the action has no finite orbit and its wandering set contains the needles.
\end{itemize}
Moreover, two foliations on closed surfaces are $C^r$-equivalent if and only if their holonomy actions are $C^r$-isomorphic.
\end{theo}
An action satisfying these three items will be called \emph{needle-moving}.  Note that if $\ZZ^2\curvearrowright X$ is an action on a needled line and $\cF$ is its suspension, then \Cref{p.admiss} provides generators  $\ta,\tb$ of $\Z^2$ such that $\ta$  acts as a "translation" on the needled line $X$. The space $X/\langle \ta\rangle$ is then a "needled circle" (most of the time a manifold but not always) on which $\tb$ induces a "diffeomorphism". We may then understand $\cF$ as some kind of suspension of that needled circle 
 diffeomorphism.

\begin{rema}
Let $\ff$ be a foliation with a Reeb component on a closed surface $M$ and $X$ be its needled line (ie the leaf space of $\wff$, its lift to the universal cover).  It is well known that $X$ does not determine $\wff$, for example the foliations in \Cref{f.machin} have the same leaf space (see \Cref{e.ggzample} for an explicit example), but it almost does!
    \begin{figure}[h!]
    \centering 
    \includegraphics[scale=.7]{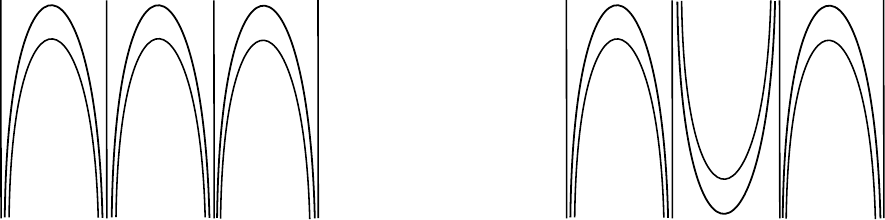}
    \caption{Distinct foliations with the same leaf space}\label{f.machin}
    \end{figure}    
    In fact, the only information missing, in order to reconstruct $\wff$ from $X$, concerns the directions of the Reeb components (but, of course, this information is contained in the holonomy action). It is not difficult to adapt the arguments of the proof of Palmeira's Theorem \cite{Palm} to prove that an oriented foliation on $\R^2$ is determined by its leaf space endowed with an order on its non separated points. 
\end{rema}
\begin{example}\label{e.ggzample}
    Let us illustrate the abundance of needled lines, and of smooth actions on them, which by \Cref{theointro} implies the abundance of smooth foliations. 
    Let $\alpha\in \RR_{>0}^\ZZ$ be a $k$-periodic sequence in $\RR_{>0}$ such that 
    \[\prod_{0\leq i\leq  k-1}\alpha_i=1.\]
    Define the analytic needled line $X_\alpha$ as the quotient of $\RR\times \ZZ$  by the relation generated by $(x,i)\sim(-x^{\alpha_i},i+1)$ for all $i\in \ZZ$ and $x>0$.
    Two needled line $X_\alpha$ and $X_\beta$ are diffeomorphic if and only if the sequence $\beta$ is a shift of $\alpha$ or of the sequence $(\alpha^{-1}_{-n})_{n\in \Z}$.

    Consider the analytic maps $h_\ta$ induced by $(x,i)\mapsto (x,i+k)$
    and $h_\tb$ induced by $(x,i)\mapsto (2^{\prod_{0\leq j<i}\alpha_j}x,i)$ for $i\geq 0$ and $(x,i)\mapsto (2^{\prod_{i\leq j<0}\alpha_j}x,i)$ for $i<0$.
    The maps $h_\ta$ and $h_\tb$ commute and therefore induce an analytic action $\ZZ^2\curvearrowright X_\alpha$. These actions satisfy the hypothesis of \Cref{theointro} and therefore are the holonomy actions of foliations on the torus. These foliations are made of $k$ Reeb components, all pointing  in the same direction (the fixed points are hyperbolic) and are pairwise non equivalent (even their lift to $\R^2$ are pairwise non equivalent). 
    
If we replace $h_\tb$ by a map induced by diffeomorphisms of $\R$  fixing only $0$ that are attracting on one side and repulsive on the other side, we obtain foliations (associated to the same needled lines) still made of $k$ (now $k$ must be even) Reeb components such that no consecutive Reeb components points toward the same direction. For example, 
take $h_\tb$  the analytical diffeomorphism of $X_\alpha$ fixing each needle and induced by $x\mapsto x+\frac{x^2}{{1+x^2}}$ on the image of $\R\times \{0\}$ (the exact expression is complicated and of limited interest). 
\end{example}


In order to prove that any needle-moving  action is indeed realized by a foliation, we extend from regular lines to needled lines the classical suspension process. 
Our construction is inspired from the one introduced in \cite{BetM} by Bavard and the second author.
In fact, we suspend \emph{pairs} of needle-moving actions $(\Gamma\curvearrowright X, \Gamma\curvearrowright Y)$ that satisfy a compatibility condition (we say that the actions are \emph{coupled}, see \Cref{d.klein}). What we obtain is a pair of transverse foliations $(\ff,\gg)$ on the surface whose pair of holonomy actions is the initial pair of actions.
When $\Gamma=\Z^2$, $X=Y=\R$ and the action on $Y$ is the standard one $(n,m)\cdot x=x+n$, our process coincides with the usual suspension process (in this case the second foliation is a circle foliation). 
We prove with \Cref{t.toto2} that \emph{this process realizes a one-to-one correspondence between diffeomorphism classes of pairs of transverse foliations and  isomorphism classes of pairs of coupled needle-moving actions.}

The first assertion of \Cref{theointro}, the fact that any needle-moving action is a holonomy action,   is then 
a direct  consequence of the fact that every needle-moving action can be completed into a pair of coupled needle-moving actions. 
In order to prove the second assertion of \Cref{theointro}, we need to prove 
that the first foliation obtained by suspending a pair of coupled action does not depend on the choice of the second action. 

It follows from \Cref{t.toto2}, that we just need to prove that if two foliations $\ff$ and $\ff'$ have conjugated holonomy actions then there exists a foliation $\gg$ transverse to $\ff$ and a foliation $\gg'$ transverse to $\ff'$ that also have conjugated holonomy actions.
When $\ff$ and $\ff'$ have no Reeb components, such foliations are easily found among foliations whose leaves are circles. It is just a reinterpretation of the fact that, in this case,  $\ff$ and $\ff'$ can be seen as suspensions of conjugated diffeomorphisms of the circle. 
When $\ff$ and $\ff'$ do have Reeb components, we look 
for simplest transverse foliations among the so-called transversely projective foliations.

Recall that a projective structure on a manifold $X$ is given by an atlas taking values in the projective space and whose transition functions are (restrictions of) homographies. One dimensional projective Hausdorff manifolds have been classified by Kuiper in \cite{Kuikui}. The higher dimensional situation is much more involved, see the research report \cite{ChoiGold} by Choi and Goldman for the classification of compact projective surface.

We say that a foliation $\ff$ on a closed surface $M$ is {\em transversely projective} if its needled line is equipped with a projective structure that is invariant by the holonomy action; see Definitions \ref{def_projstruc} and \ref{deftp2} (see also \cite{God} and \cite{chichinou}). For example, the suspension of any homography is a transversely projective foliation. 
Projective structures are rigid and simple  enough to make it possible to classify needle-moving projective actions on projective needled lines, see \Cref{c.class} and other results in \Cref{ss.needleproj}. On the other hand, they are flexible enough so that any foliation on a closed surface is transverse to a 
rather simple transversely projective foliation, see \Cref{lemmeenforme}. It means that 
any foliation is obtained by suspending its holonomy action thanks to one of these tractable projective needle moving actions. It 
allows us to complete the proof of \Cref{theointro}.

Let us finally classify transversely projective foliations and pairs of transverse transversely projective foliations on the torus. Note that there are two ways to address this question depending on whether or not we consider the projective structure to be part of the data. Hence, we will say that two transversely projective foliations $\ff$ and $\gg$ are projectively equivalent if there exists a diffeomorphism that sends $\ff$ on $\gg$ and preserves the projective structures.
However, Chihi \cite{chichinou} proved that the two points of view are equivalent when the foliations have "non-trivial holonomy".
  We distinguish therefore between transversely projective foliations with trivial or non trivial holonomy, that is, in our case, foliations that are homeomorphic to a linear foliation or not. 

 Consider first  transversely projective foliations with trivial holonomy. Their classification up to simple equivalence (ie up to diffeomorphism and regardless of their transverse structure) is very simple since such a foliation is $C^\omega$-equivalent to a linear foliation. Hence, on the torus, two transversely projective foliations with trivial holonomy are simply equivalent if and only if their directions (see \Cref{d.dirfo} and \Cref{s.addend} for a definition) are equal modulo $\operatorname{GL}(2,\Z)$. 
   Alas, any linear foliation $\ff$ has several non equivalent transverse projective structure. When the direction of $\ff$ is irrational, then it follows from \Cref{kuikui3} that it has precisely 3 non equivalent transverse projective structures. Moreover, when its direction is rational the situation is even richer.  The projective equivalence classes of transversely projective foliations with rational direction are in bijection with isomorphism classes of projective circles  and also in bijection with conjugacy classes in $\widetilde{PGL}(2,\R)$ of elements $g\neq \mrm{id}\in \widetilde{PSL}(2,\R)$, cf. \Cref{p.infidele} or \cite{Kuikui}. This correspondence is given by the map that associates to a projective circle $\cC$ the suspension of the identity seen as an automorphism of $\cC$ .

 Consider then transversely projective foliations with nontrivial holonomy. In this case there is no need to distinguish between simple equivalence or projective equivalence. Before we state the classifying theorem, we define some group actions. Their precise meaning is explained after the statement of theorem.
For $\ell\geq 1$, let $D_\ell=\Z/\ell\Z\rtimes\{\pm 1\}$ be the dihedral group of order $2\ell$,
acting on $\Z/\ell\Z$ by $(m,\epsilon)\cdot k=\epsilon k+m$. The group $G_\ell=\{\pm 1\}\times D_\ell$
acts on
\[
\Sigma_\ell=\R_{\geq 0}\times\{\pm 1\}^{\Z/\ell\Z}\times\R/\Z
\]
by
\[
(\iota,\sigma)\cdot(\lambda,\nu,\bar s)
=\bigl(\lambda,\ \iota\,\epsilon_\lambda\,(\nu\circ\sigma^{-1}),\ \iota\epsilon\,\bar s\bigr),
\]
where $\sigma=(m,\epsilon)\in D_\ell$, and $\epsilon_\lambda=\epsilon$ if $\lambda>0$, while
$\epsilon_0=1$.

\begin{theo}\label{theointro2}
The projective equivalence classes of transversely projective foliations on $\T^2$ with non-trivial holonomy are in
canonical bijection with the disjoint union
\[
\bigsqcup_{\ell\geq 1} \Sigma_\ell/G_\ell .
\]
\end{theo}

Here $\ell$ denotes the number of compact leaves of the foliation, so that they form a family $(L_i)_{i\in \Z/\ell\Z}$ whose cyclic order is compatible with how they are embedded in the torus. Once oriented, the compact leaves of the foliation are all homotopic to a primitive element $\gamma\in \Z^2=\pi_1(\T^2)$, $\nu_i\lambda$ is the Lyapunov exponent value of the action of $\gamma$ in transversal holonomy along the leaf $L_i$. The quantity $\bar s$ above is a global invariant; transverse surgeries along closed transversals that do not cut any compact leaf 
modify $\bar s$ while they preserve the other invariants.
We call therefore $\bar s$ the twist parameter of the foliation (see \Cref{r.twist}).



The difficulty of dealing with foliations with trivial holonomy arises again when we classify, up to projective equivalence, pairs of transverse transversely projective foliations $\ff$ and $\gg$ on the torus,  what we call a $\ppp$-torus and denote $\ff\times\gg$. 
We distinguish between "product" and "nonproduct" $\ppp$-tori. A $\ppp$-torus $\ff\times\gg$ is of product type if there exists an homeomorphism of $\R^2$ sending the  lifts of $\ff$ and $\gg$ respectively on the horizontal and vertical foliations. Of course, if $\ff$ or $\gg$ has trivial holonomy then $\ff\times \gg$ is of product type. This is the reason why the most satisfying result we obtain in this context concerns the nonproduct case. Indeed, \Cref{Theo2}
 says that a marked nonproduct $\ppp$-torus $\ff\times\gg$, is determined by:
\begin{itemize}
\item its "ribbon-sequence", which is a cyclically ordered tuple of positive integers that describe combinatorially which leaves of $\wff$ intersect which leaves of $\wgg$ (which we call the \emph{intersection locus} of $\ff\times\gg$).

\item the Lyapunov exponents and the twist parameters of each foliation, 
\item the dynamical behavior (left-attracting or left-repulsing) of \emph{one} compact leaf,
\item a shift coefficient in $\Z$ describing the relative position of the isotopy class of each foliation.
\end{itemize}
See \Cref{ss.product} for a classification of $\ppp$-tori of product type.


The article ends with two appendices. \Cref{s.addend} is devoted to the description of $\Z^2$ actions on $\R$ without fixed points. Its main result is that such an action has a well defined direction. It has the notable property that two actions $\Z^2\curvearrowright \R$ and $\Z^2\curvearrowright \R$ without globally fixed points have different directions if and only if the product action $\Z^2\curvearrowright \R^2$ is free and properly discontinuous. The direction notion also gives an elementary and intrinsic way to recover the "unoriented projective asymptotic cycle" of a foliation on the torus, defined in  \cite{SS} and \cite {KY} and appearing for example in \cite{Suhr} or \cite{MMM}. 

In \Cref{a.2}, we examine how the classification of $\ppp$-tori relates to the results of \cite{MBLMS}, a previous work by the second author, on the conformal Lorentzian geometry of surfaces. Recall that to any orientable Lorentzian surface we can associate  a pair of transverse "lightlike" foliations so that two Lorentzian metrics are conformal if and only if they share the same lightlike foliations. Thus,  conformal geometry of orientable Lorentzian surfaces is the study of pairs of transverse foliations. Hence, \cite{MBLMS} gives in fact a classification of pairs of transverse foliations on $\T^2$ that are invariant by a nontrivial $S^1$-action. Since, nonproduct $\ppp$-tori are $S^1$-invariant, they must appear in this classification. We find in particular that the family of tori identified by Mehidi in \cite{Lilia} in her investigation of Lorentzian surfaces without conjugate points consists of (hyperbolic) $\ppp$-torus. We give a parabolic analogue of this family.
\bigskip

{\bf Acknowledgments.} The authors hardly ever talked to anyone about this work, especially the second one. AI was only used for syntactic help.

\section{Definitions and statement of results}

\subsection{Needled lines} 
In this paper, we define the {\em double-origin half-line} as the quotient topological space \[[-1,1]\smallsetminus \{0\}_{/-x\sim x {\mbox{\scriptsize \ for all }}|x|<1}.\] The set $\{-1;1\}$ is then its {\em double-origin}. 
 \begin{defi}
     In a topological space $X$, a {\em  needle} is an open subset $N\subset X$ homeomorphic to $\RR$ whose closure $\overline{N}=N\sqcup \partial{N}$ is homeomorphic to the double origin half-line. 
 \end{defi} 
    
A pair of points $\{x,y\}\subset X$ is called {\em non-Hausdorff} if any neighborhood $U$ of $x$ and $V$ of $y$ have a nonempty intersection.

\begin{fact}
    The boundary $\partial N$ of a needle $N\subset X$ is a non-Hausdorff pair. 
 \end{fact}
   
\begin{proof} Let a homeomorphism $h$ between $\overline{N}$ and the double-origin half-line. Since the only open and dense subset of the double origin half-line that is homeomorphic to $\RR$ is the complement set of the double origin, the boundary $\partial N$ is sent by $h$ on the double-origin $\{-1;1\}$.
\end{proof}

%
\begin{defi}\label{defSL}
    A $C^r$-{\em needled line} is a simply connected one-dimensional $C^r$-manifold without boundary such that any non-Hausdorff pair bounds a needle. 
\end{defi}

\begin{rema}\label{r.istourne}
    As all manifolds in this paper, a needled line is assumed to be second countable. It is separated if and only if it has no needles. The regularity we will consider will be some $r\in \NN\cup \{\infty\}$, or analytic, that is, $r=\omega$. 
\end{rema}

\begin{figure}[h!]
\centering
\includegraphics[scale=0.38]{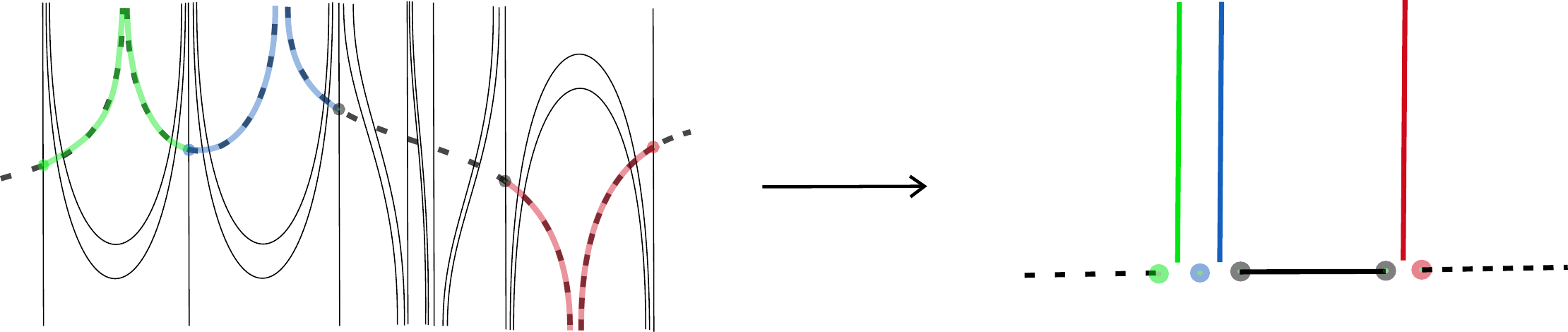}
\caption{From transversal curves to the leaf space. 
}\label{f.ontaine}
\end{figure}

\begin{example}\label{e.pée}
Let $r\in \NN\cup \{\infty,\omega\}$. Let $\ff$ be a $C^r$-foliation on a closed surface $M$ and $\widetilde \ff$ its lift to the universal cover $\widetilde M$. 
It is well known \cite{RH} that the leaf space $X$ of $\widetilde \ff$ is a $1$-dimensional manifold, endowed with a unique  $C^r$-structure such that the projection $p$ is a $C^r$-submersion. 
The topological classification of foliations on tori and Klein bottles \cite{HH} gives that $X$ is a $C^r$-needled line, where each needle is the leaf space of a lift of a Reeb component, as illustrated by \Cref{f.ontaine}. 
\end{example}

We prove that needled lines are  the (possibly infinite) concatenation of segments and of double-origin half-lines. More exactly:
\begin{prop}\label{p.defSL}
    Topologically, needled lines are the quotient spaces $X_I:=(\R\smallsetminus I){\mbox{\raisebox{-1mm}{$/$}}}_{\displaystyle \sim}$, where $I\subset \Z$ (possibly empty) is such that $\forall i\neq j \in I, |i-j|\geq 2$ and $i-x\sim i+x$ if $i\in I$ and $|x|<1$. 
\end{prop}

The needles of $X_I$ are the subsets $(i-1,i)\cup(i,i+1){\mbox{\raisebox{-1mm}{$/$}}}_{\displaystyle \sim}$, for $i\in I$. They  are pairwise disjoint, therefore so are the needles of any needled line (see \Cref{f.anchon}).


\begin{lem}[Reeb, Haefliger {\cite[Lemma p.113]{RH}}]\label{l.halfreeb}
    The complement set of any singleton of a simply connected manifold of dimension $1$ is disconnected.
\end{lem}

\begin{lem}\label{l.lemmedeL3v2}
    Given locally finite covers $(K_j)_{j\in J}$ and $(L_j)_{j\in J}$ of topological spaces $X$ and $Y$ by closed sets, if a bijection $h\colon X\to Y$ restricts into homeomorphisms $h_j\colon K_j\to L_j$ for each $j\in J$, then $h$ is a homeomorphism. 
\end{lem}

\begin{proof}[Proof of \Cref{p.defSL}]
    Clearly, each space $X_I$ is a needled line. Conversely, denote by $\nhx$ the union of the non-Hausdorff pairs of a needled line $X$. Let $a\in \partial  N$ be a boundary point of a needle and let $V$ be a neighborhood of $a$ homeomorphic to $\R$. The set $V$ is Hausdorff, therefore $V\cap\partial  N$ is reduced to $\{a\}$, so that $V\cap\overline{ N}=(V\cap  N)\cup\{a\}$. It is a closed subset of $V$, therefore, the open set $V\cap  N$ is one of the connected components of $V\smallsetminus\{a\}$. In particular, any subset $V\subset X$ homeomorphic to $\R$ contains at most $2$ boundary points of needles. We just proved that $\nhx$ is discrete and closed in $X$.

   The set $X\smallsetminus \nhx$ is therefore a Hausdorff open subset of a $1$-dimensional manifold. Therefore, it is a disjoint union of open intervals $(U_j)_{j\in J}$. Let $K_j:=\overline{U_j}$. 

\begin{claim}
    Each $x\in \nhx$ is in $\partial K_j=\partial U_j$ for exactly two indices $j\in J$. There is then a homeomorphism $h_j$ from $\{x\}\sqcup U_j$ to the half-line.
\end{claim}

\begin{proof}
    Let $V\subset X$ be an open interval containing $x$ such that $V\cap \nhx=\{x\}$. The subset $V\smallsetminus\{x\}\subset \cup U_j$ has two connected components, and therefore meets at most two of the sets $U_j$. If it were entirely contained in one $U_j$ then $X\smallsetminus \{x\}$ would be connected, contradicting \Cref{l.halfreeb}. Finally, the connected open set $V\cup U_i\subset X$ is Hausdorff and simply connected, therefore, homeomorphic to $\RR$, a restriction and renormalization of that homeomorphism gives~$h_j$.
\end{proof}

\begin{claim}
  For each $j\in J$, one of the following cases occurs:
   \begin{itemize}
       \item $\card(\partial K_j)=0$, in which case $K_j=U_j=X$ is homeomorphic to $\R$,
       \item $\card(\partial K_j)=1$ and there is a homeomorphism $h_j$ from $K_j$ to the half-line,
       \item $\card(\partial K_j)=2$ and there is a homeomorphism $h_j$ from $K_j$ to $[-1,1]$ or to the double-origin half-line such that $h_j(\partial K_j)=\{-1,1\}$.  
   \end{itemize}
   \end{claim}

   \begin{proof}
       If $\card(\partial K_j)\leq 1$, then this is a consequence of the previous claim.  
       Assume  $\card(\partial K_j)>1$. If $K_j$ is Hausdorff then it is homeomorphic to $[-1,1]$. If not, there exists  two non-separated points  $a\neq b$ in $\partial K_j$. According to \Cref{defSL}, $\{a,b\}=\partial  N$ for some needle $ N$. The closed subset $\overline{N}\cap U_j$ of $U_j$ is the union of the open subset $N\cap U_j$ and of $\partial N\cap U_j=\emptyset$. On the other hand $N\cap U_j\neq \emptyset$, otherwise $X\smallsetminus \{a\}$ would be connected,  contradicting \Cref{l.halfreeb}. Therefore $N\cap U_j=U_j$. Finally, the set $ N\cup U_j$ is  a connected subset of $X\smallsetminus \nhx$, therefore $U_j=N$ and $\partial K_j=\{a,b\}$.
   \end{proof}
    
As a consequence of the two previous claims and of \Cref{l.halfreeb}, we  may choose the indexation and the homeomorphisms $h_j$ so that $J$ is an interval of $2\Z$, and 
\begin{itemize}
       \item for all $i,j\in J$, $|i-j|>2\Rightarrow K_i\cap K_j=\emptyset$,
       \item if $j=\min J$ then $h_j\colon K_j\to (-\infty, 1]$ and if $j=\max J$ then $h_j\colon K_j\to [-1,+\infty)$,
       \item if $j,j+2\in J$ then  $K_j\cap K_{j+2}=\{a\}$ and $h_j(a)=1$ and $h_{j+2}(a)=-1$.
\end{itemize}
Let then $I\subset J$ be the subset of indices $i$ such that $K_i$ is a double origin half-line. By \Cref{l.lemmedeL3v2}, the map $h\colon X\to X_I$ such that $h_{|K_j}:=h_j+j$ for all $j\in J$ is a homeomorphism.
\end{proof}


\subsection{Needle-moving actions on needled lines}\label{s.admissactions}

In this section we prove some elementary facts on continuous group actions on needled lines, and in particular on the actions we are interested in, that is, the {\em needle-moving  actions} (see \Cref{d.admiss}). 
\smallskip

\noindent {\bf Observation.} {\em Each orbit of a continuous group action on a needled line has cardinality $1$, $2$ or $\infty$.}

\begin{proof}
By \Cref{p.defSL} it is enough to prove it on the needled lines $X_I$, for $I\subset 2\ZZ$. Define  on $X_I$ the total order $\leq_I$ induced by the restriction of the usual order on $\RR$ to $\RR\smallsetminus \sqcup_{i\in I} [i,i+1)$. 
Let $x\in X_I$. If $h\colon X_I\to X_I$ is increasing, then either $h(x)=x$ or the orbit $\langle h\rangle \cdot x$ is infinite, hence for any subgroup $\Gamma\subset \Homeo(X_I)$  of increasing bijections, each orbit $\Gamma\cdot x$ has either cardinality $1$ or $\infty$.

Note that the second iterate $h^2$ of any homeomorphism $h\in \Homeo(X_I)$ is increasing for $\leq_I$, therefore for any subgroup $\Gamma\subset \Homeo(X_I)$, the subgroup $H\subset \Gamma$ of increasing homeomorphisms is of index $1$ or $2$. We deduce that $\Gamma\cdot x$ has cardinality $1$, $2$ or $\infty$. 
\end{proof}

Recall that a point $x\in X$ is {\em wandering} for an action $\Gamma\curvearrowright X$ if it has a neighborhood $U\subset X$ such that there are only finitely many $\gamma\in \Gamma$ such that $\gamma\cdot U\cap U\neq \emptyset$. The {\em wandering set} is the set of such points. The action is called {\em wandering} if the wandering set is the whole space $X$.

\begin{defi}\label{d.admiss}
Let $\Gamma$ be isomorphic either to $\Z^2$ or to the fundamental group of the Klein bottle. A continuous action  on a needled line $\Gamma\curvearrowright X$ is {\em needle-moving} if it has no finite orbit and if its wandering set contains the needles. 
\end{defi}

%
\begin{rema}
    Since the group $\Gamma$ is torsion free and the union of the needles is a $\Gamma$-invariant Hausdorff space, a point $x$ in a needle is wandering if and only if it has a neighborhood $U\subset X$ such that $\gamma\cdot U\cap U\neq \emptyset\Rightarrow \gamma=1_G$.
\end{rema}


\begin{example}
    Given a foliation $\cF$ on a closed surface, consider the action by deck transformations on the leaf space of the lift $\widetilde \cF$ to the universal cover. It is needle-moving, as proven in \Cref{p.pée}. Moreover the regularity of the foliation is the same as the regularity of the action.
\end{example}

\begin{rema}\label{r.elou}
If there exists a needle-moving   action $\Gamma\curvearrowright X$ then the set of needles of $X$ is either empty or "bi-infinite", i.e. each component of the complement of a needle contains countably many needles.
Indeed, if there is a needle $N\subset X$, then the set of boundary points of needles in $X$ contains the bi-infinite set $\Gamma\cdot \partial N$.
\end{rema}

\begin{lem}\label{l.ène}
    An action by homeomorphisms of the group $\Gamma=\langle \ta,\tb |\ta\tb=\tb^{-1}\ta\rangle$ on a needled line $X$ is needle-moving  if and only if the action of $\Gamma_0=\langle \ta^2,\tb\rangle\simeq \ZZ^2$ is needle-moving .
\end{lem}

\begin{proof}[Proof of \Cref{l.ène}]
    Since $\Gamma_0$ has finite index in $\Gamma$, the set $\Gamma_0\cdot x$ is finite if and only if $\Gamma\cdot x$ is finite. 
 On the other hand, the union of needles is a Hausdorff $1$-dimensional manifold, therefore we conclude with \Cref{p.wand.propdiscont} and \Cref{f.illeduproviseur}.
\end{proof}

The following is a straightforward consequence of \Cref{l_admissible_characterisation} and \Cref{l.ène}.
\begin{prop}
   Let $\Gamma=\pi_1(M)$ where $M$ is a Torus or a Klein bottle. If a needled line $X$ has no needles, then a continuous action $\Gamma\curvearrowright \RR$ is needle-moving  if and only there exists $\ta\in \Gamma$ such that $\ta\cdot x\neq x$ for all $x\in X$. 
 \end{prop}

When $X$ has a bi-infinite set of needles, choose then a homeomorphic identification to some $X_I$ and an indexation $(N_i)_{i\in \ZZ}$ of the needles compatible with the order $\leq_I$. Homeomorphisms of $X$ then permute the needles: we have an induced action $\Homeo(X)\curvearrowright\Z$.
A homeomorphism of $X$ then either acts by a translation  $n\mapsto \tau+ n$, or by a symmetry $n\mapsto \sigma - n$. This is independent from the choice of the identification to $X_I$ and of the indexation $(N_i)_{i\in \ZZ}$.

 \begin{prop}\label{p.admiss}
Let $X$ be a needled line with needles $(N_i)_{i\in \ZZ}$.  A continuous action $\Gamma\curvearrowright X$  is needle-moving  if and only if 
\begin{itemize}
    \item $K$, the kernel of the induced $\Gamma$-action on $\Z$,  acts freely on $\bigcup_i N_i$, 
    \item there exists a presentation $\Gamma\!_\iota=\langle \ta,\tb|\ta\tb=\tb^\iota\ta\rangle$ with $\iota\in\{-1,1\}$ such that  
     \begin{itemize}
        \item either 
    $K=\langle \tb\rangle$,
    \item or $K=\langle \ta^2\rangle$ and $\iota=-1$.
    \end{itemize}
 \end{itemize} 
\end{prop}
Noting that the needles correspond to the Reeb components of foliations, this proposition accounts for the fact that on the Klein bottle of fundamental group $\Gamma\!_{-1}$, we have two fundamentally different cases: either the Reeb components are {\em vertical}, that is, the homotopy class of the boundary circle is $\tb$, or they are {\em horizontal}, that is, the homotopy class of the boundary circle is $\ta^2$.

\begin{rema}\label{r.truc}
    Let   $K$ and a presentation $\Gamma_\iota$ be as in \Cref{p.admiss}. If $K=\langle \tb\rangle$  then $\ta$ acts by a non trivial translation  on $\Z$. If $K=\langle \ta^2\rangle$ then $\ta$ acts by a symmetry and $\tb$ acts by a non trivial translation.
\end{rema}

\begin{proof}[Proof of \Cref{p.admiss}]
The converse implication is a direct consequence of \Cref{r.truc}. We now prove the direct implication. 
Assume that the action $\Gamma\curvearrowright X$ is needle-moving . By isomorphism of group actions, it is enough to treat the two following cases:
\medskip

\noindent {\underline{Case $\Gamma=\Z^2$:}}
 Note that $K$ is non zero since its $\Gamma/K$ embeds in the infinite diedral group $D_\infty$ which does not contain any copy of $\Z^2$. Also, $K$ induces a wandering action on each needle, so by \Cref{r.ouge}, $K$ does not contain a copy of $\Z^2$. Hence $K=\langle \tb\rangle$ for some $\tb\in \Z^2$ and in particular there is $\ttt\in \Z^2$ such that $2\ttt\notin K$, which implies that $\ttt$ acts by a non-trivial translation on $\Z$. By commutativity of $\Gamma$, all elements of $\Gamma$  act  by translation.
We deduce that $\tb$ is primitive. In other words, $K=\langle \tb\rangle$ is a maximal cyclic subgroup. Take then $\ta\in \Z^2$ such that $\det(\ta,\tb)=1$. This ends the proof when $\Gamma=\Z^2$.\hfill $\Box$
\medskip

\noindent {\underline{Case $\Gamma=\langle \ta,\tb|\ta\tb=\tb^{-1}\ta\rangle$:}} The group $\Gamma_0=\langle\ta^2,\tb\rangle$ is needle-moving  by \Cref{l.ène}. Thus the previous case gives that $K_0=\Gamma_0\cap K$ is a maximal cyclic subgroup of $ \Gamma_0$. The subgroups $\Gamma_0$ and $K$ are both invariant by the conjugacy $\sigma\colon g\mapsto \ta^{-1}g\ta$, therefore so is $K_0$. We compute that $\sigma$ is the symmetry $\ta^m\tb^n\mapsto \ta^m\tb^{-n}$, hence the only maximal cyclic subgroups of $\Gamma_0$ invariant by $\sigma$ are $\langle\ta^2\rangle$ and $\langle\tb\rangle$. Since $\Gamma_0$ has index $2$ in $\Gamma$, the group $K_0$ has index $1$ or $2$ in $K$. The only finite index extensions of the groups $\langle\tb\rangle$ or $\langle\ta^2\rangle$ in $\Gamma$ are $\langle\tb\rangle$, $\langle\ta^2\rangle$ and the groups $\langle\ta\tb^n\rangle$. Since $K\subset \Gamma$ is normal, we deduce $K=\langle\tb\rangle$ or $\langle\ta^2\rangle$.
\end{proof}

\begin{cor}\label{p.pée}
Let $r\in \N\cup\{\infty,\omega\}$. Let $\ff$ be a $C^r$-foliation 
on a closed surface $M$ of fundamental group $\Gamma:=\pi_1(M)$, let $\pi:\widetilde M \rightarrow M$ be the universal cover, and let $X$ be the leaf space of the lifted foliation $\wff=\pi^*\ff$.
Then the action by deck transformations $\Gamma\curvearrowright \widetilde M$ induces  a needle-moving  $C^r$-action $\Gamma\curvearrowright X$. 
\end{cor}

We shall call that action $\Gamma\curvearrowright X$ the {\em holonomy action} associated to the foliation $\ff$. 

%

\begin{proof}[Proof of \Cref{p.pée}]
We already noticed in \Cref{e.pée} that the leaf space $X$ is a $C^r$-needled line. Note also that any $C^r$-diffeomorphism of $\widetilde M$ preserving the foliation induces a  $C^r$-diffeomorphism  on the leaf space $X$, so that the action $\pi_1(M)\curvearrowright\widetilde M$ induces a $C^r$-action $\pi_1(M)\curvearrowright X$.

By \Cref{l.ène}, we may if necessary take the orientable double cover and assume  that $M$ is a torus. The compact leaves of $\ff$ are then all freely homotopic. This homotopy class is represented by a primitive element $\pm \tb\in \pi_1(M)$. The stabilizer of each lift of a compact leaf is then the subgroup $\langle \tb\rangle$ of $\pi_1(M)$.  Each Reeb component of $\ff$ lifts into a needle of $X$, and the stabilizer of each needle is also $\langle \tb\rangle$. The interior of a Reeb component has non compact leaves therefore $\tb$ fixes no point on a needle. Moreover, $\tb$ being primitive in $\pi_1(M)\simeq \Z^2$, there exists $\ta$ such that $\langle \ta,\tb\rangle=\pi_1(M)$. Clearly, $\ta$ fixes no point and acts by translation on the needles. The action is therefore needle-moving .\end{proof}

\subsection{Needle-moving actions classify foliations}

While the proof of \Cref{p.pée} builds an operator which to a $C^r$-foliation $\cF$ on a closed surface, associates a needle-moving  $C^r$-action, in this section we exhibit an inverse operator, the {\em suspension operator}, which to a needle-moving  $C^r$-action associates a $C^r$-foliation on a closed surface, of which it is the holonomy action. Recall that group actions on $C^r$-manifolds $\Gamma\curvearrowright X$ and $\Delta\curvearrowright Y$  are {\em $C^r$-isomorphic} if there exists a $C^r$-diffeomorphism $g\colon X\to Y$ and an isomorphism $A\colon \Gamma\to \Delta$ such that the following diagram commutes for each $\gamma\in \Gamma$:
\[\xymatrix{X \ar[rr]^{x\mapsto \gamma\cdot x} \ar[d]^g && X \ar[d]^g \\
           Y \ar[rr]^{x\mapsto A\gamma\cdot x} && Y}.\]
We call the two $C^r$-isomorphic actions above {\em $C^r$-conjugate} if $\Gamma=\Delta$ and one can choose $A=\Id$.
Recall finally that two foliations are called {\em $C^r$-isotopic} if they are equivalent by a $C^r$-diffeomorphism isotopic to identity. We now state the main theorem:

\begin{theo}\label{surjectif}
For any regularity $r\in \N\cup \{\infty,\omega\}$, we have the following: 
\begin{enumerate}
\item \label{elabett} 
the needle-moving $C^r$-actions are the holonomy actions of $C^r$-foliations on compact surfaces, and 
\item\label{auboisdormant} two $C^r$-foliations on closed surfaces are $C^r$-equivalent (resp. $C^r$-isotopic)
if and only if their holonomy actions are $C^r$-isomorphic (resp. $C^r$-conjugate).
\end{enumerate}
\end{theo}

We call the $C^r$-foliation corresponding to a given needle-moving $C^r$-action the {\em suspension} of that action. 
In order to build this suspension, 
we need another needle-moving  $C^r$-action $\Gamma \curvearrowright Y$, so that the pair of actions has an adequate coupling property, which will allow us to build a torus endowed with a pair of foliations whose holonomy actions are $\Gamma \curvearrowright X$ and $\Gamma \curvearrowright Y$. This will be the object of the next section.

\section{Classification of pairs of transverse foliations}\label{s.ouris}

Our main result \Cref{surjectif} classifies foliations of closed surfaces by needle-moving actions. In order to prove it, we actually classify pairs of transverse foliations. And we do it through pairs of needle-moving actions satisfying some {\em coupling} property.

In this section, we will first introduce that coupling notion and state \Cref{t.toto2} which classifies pairs of transverse foliations. We will  prove it and deduce \Cref{elabett} of \Cref{surjectif} on the torus as a direct corollary (the proof on the Klein bottle is postponed to \Cref{s.proof} in order to limit repetitions). The proof of \Cref{auboisdormant} will need some projective geometry and is postponed to \Cref{s.item2}.

First note that a pair of transverse foliations on a compact surface need not be of product type, that is, such that, in the universal cover, every leaf of one lifted foliation intersects every leaf of the other.
Our coupling notion will then be accordingly divided into two subnotions: 
\begin{itemize}
\item a "product" case, adapted to describing transverse foliations of product type.
\item a "nonproduct" case, adapted to describing other pairs of transverse foliations. 
\end{itemize}
The above alternative can be found in different papers under different names. In Lorentzian geometry, see for example  \cite{MMM} or \cite{Suhr}, a class A (resp.\ class B) torus is a Lorentzian torus whose pair of lightlike foliations is of product type (resp.\ nonproduct type). In \cite{Bonatti} the authors consider pairs of transverse foliations on tori with or without parallel compact leaves, it corresponds to the product and nonproduct cases (see \Cref{p.np=pcl}). 

\subsection{Preliminaries on transverse foliations}
We state here for completeness a few definitions and elementary facts about pairs of transverse foliations on surfaces. Some may be folklore. 

\begin{defi}\label{d_CanEmbedding}
    Given a pair $(\ff,\gg)$ of transverse $C^r$-foliations  on a closed surface $M$ with respective needled lines  $X$ and $Y$, we define the {\em  canonical embedding} \[E:\widetilde M\rightarrow X\times Y\] sending a point of the universal cover of $M$ to the pair of leaves containing it.
\end{defi}

\begin{fact}\label{f.afafa}
    The canonical embedding is a $\Gamma$-equivariant $C^r$-embedding. 
\end{fact}

\begin{proof}
As noted in \Cref{e.pée}, the natural projections from $\widetilde M$ into $X$ and $Y$ are both $C^r$-submersions. Here the two foliations are transverse, therefore $E$ is a local $C^r$-diffeomorphism.
Moreover $E$ is clearly $\Gamma$-equivariant, by definition of the holonomy action in \Cref{p.pée}. Finally it is injective since the lifted foliations $\wff$ and $\wgg$ are transverse in the simply connected surface $\widetilde M$, therefore each leaf of the first intersects a leaf of the other at most at one point.
\end{proof}

\begin{prop}\label{p.np=pcl}
A pair of transverse foliations $(\ff,\gg)$ on a closed surface is of nonproduct type if and only if $\ff$ and $\gg$ both have compact leaves and the compact leaves of $\ff$ do not intersect those of $\gg$. In that case, if the surface is a torus, those compact leaves are all in the same homotopy class.
\end{prop}
\begin{proof}
Replacing possibly $M$ by a $2$-cover of it, we assume that $M$ is a torus. Obviously, if 
$(\ff,\gg)$ is  of product type then any compact leaf of $\ff$ intersects any compact leaf of $\gg$. 
It is well known that a  Reeb component does not admit any complete transversal, therefore when $\ff$ or $\gg$ has Reeb components, the pair $(\ff,\gg)$ cannot be of product type and both $\ff$ and $\gg$ have  compact leaves. It is well-known that the compact leaves of $\ff$ and $\gg$ are all in the same homotopy class. Transversality of the foliations implies then that they do not intersect. 

We assume now that $\ff$ and $\gg$ do not contain Reeb components:  their respective needled lines  $X$ and $Y$ are homeomorphic to $\R$. Note that such nonproduct pairs of transverse foliations exist, as depicted in \Cref{f.Nonproduct_without_Reeb}.
\begin{figure}[h!]
 \def\svgwidth{220pt}           
\begin{center}
    {\small 
 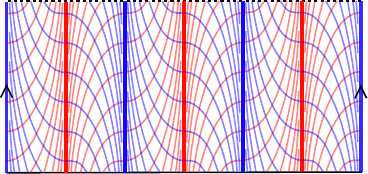}
\end{center}
 \caption{\small A nonproduct pair of transverse foliations without Reeb components.}
 \label{f.Nonproduct_without_Reeb}
 \end{figure}  By \Cref{f.afafa} the induced action of $\Z^2$ on $X\times Y$ extends the action of $\Z^2$ on $\widetilde M$.
The pair $(\ff,\gg)$ is of product type if and only if the canonical embedding $E$ is surjective, which is equivalent to the fact that $\Z^2$ acts freely and properly discontinuously on $X\times Y$. 
According to \Cref{c.line} it happens if and only if the holonomy actions have different {\em directions} as in \Cref{d.cadente}. The foliation $\ff$ has a compact leaf if and only if its holonomy action is not free, that is, by \Cref{r.rationalaction}, if and only if the direction of its holonomy is rational. 

Hence, if $(\ff,\gg)$ is of nonproduct type then 
both holonomy actions have the same direction. According to 
\Cref{l.emagourmi} below, this direction is rational. It follows that $\ff$ and $\gg$ have compact leaves and that these are freely homotopic loops in the torus. By transversality of the foliations, they cannot intersect each other.
\end{proof}
\begin{lem}\label{l.emagourmi} 
    Let $({\cal F},{\cal G})$ be a pair of transverse $C^r$-foliations without Reeb components on the 2-torus $\T^2$: their associated needled lines are lines $X$ and $Y$. Assume that these foliations have the same asymptotic directions, in other words, their holonomy actions $\ZZ^2\curvearrowright X,Y$ have the same direction $\delta$. Then the line $\delta$ is rational, that is, $\delta\cap \Z^2$ is not reduced to $0$.
\end{lem} 
\begin{proof}
Put a metric on $M$ that makes both foliations orthogonal at each point. 
Let $\xi_\theta$ be a path of unit vector fields so that $\xi_\theta$ makes and angle $\theta$ with ${\cal F}$ at each point. The vector fields $\xi_0$ and $\xi_{\pi/2}$ have opposite asymptotic directions, so that there exists $0<\theta<\pi/2$ such that $\xi_\theta$ has a closed orbit. This gives a transverse circle $T$ to both foliations. 

Let $T_0$ and $T_1$ be two consecutive lifts of that circle in $\RR^2$ and let $\gamma\in \pi_1(M)=\Z^2$ that sends  $T_0$ on $T_1$. Choosing an identification of $T$ to $\T=\RR/\ZZ$ gives an identification of $T_0$ and to $\RR$. The line $T_1$ is then also identified to $\RR$ by identifying it to $T_0$ through the action of the element $\gamma$. Then the holonomy of each foliation gives two homeomorphisms $f,g$ of $\RR$ such that $f(t+1)=f(t)+1$ and $g(t+1)=g(t)+1$ for all $t\in \RR$. Let $\tau_f$ and $\tau_g$ be their translation numbers. 

The identification of $T$ to $\T=\RR/\ZZ$ gives an orientation on the circle $T$ that identifies its isotopy class to an element of $\pi_1(M)=\Z^2$. The 
 asymptotic direction of ${\cal F}$ and ${\cal G}$ is then $\delta=\RR\cdot (\tau_f.T+\gamma)=\RR\cdot (\tau_g.T+\gamma)$. The vectors $T$ and $\gamma$ in $\Z^2\subset \R^2$ are not colinear, so $\tau_f=\tau_g$. But, since both foliations are transverse, one has $f>g$ or $f<g$. However, at irrational values, the rotation and translation numbers are strictly increasing -- see for instance~\cite{KatokHasselblatt}. Therefore $\tau_f$ is rational, as is the asymptotic direction $\delta=\RR\cdot (\tau_f.T+\gamma)$.
\end{proof}

\subsection{Coupled actions: definitions and examples}

In order to define couplings, we need first a notion of partitioning for needled lines.


\begin{defi}\label{d_partitionedline}
A needled line $X$ is {\em partitioned} if endowed with a partition ${\cal X}$ such that
\begin{itemize}
    \item either $\cX$ is trivial reduced to $\cX=\{X\}$ and $X$ is a line,
    \item or the parts of $\cX$ admit a {\em compatible} indexation $(X_i)_{i\in \Z}$, i.e. such that 
\begin{enumerate}
      \item the parts $X_i$ are alternatively {\em open intervals} (homeomorphic to $\RR$) and  {\em segments} (homeomorphic to a segment $[a,b]\subset \RR$, possibly reduced to a singleton).
\item for each segment $X_i$, the union $X_{i-1}\sqcup X_i\sqcup X_{i+1}$ is homeomorphic to $\R$.
   \end{enumerate}
\end{itemize}
\end{defi}


\begin{rema}
    Clearly, condition 2 implies that each  union $X_i\sqcup X_{i+1}$ of consecutive parts is homeomorphic to $\R_{\geq 0}$. One could actually prove that, all other things equal, this is an equivalence.
\end{rema}

\begin{example}
    Let $\ff$ and $\gg$ be transverse foliations of a surface and let $X$, $Y$ be their needled lines. Define the {\em incidence} equivalence relation on $X$  by $x\sim x'$ if $x$ and $x'$ intersect the same leaves of $Y$. Let ${\cal X}$ be the partition into equivalence classes (the {\em incidence classes}). We will see in \Cref{e.partitionedSL} that the pair $(X,{\cal X})$ is a partitioned needled line.
\end{example}

\begin{lem}\label{l.needlesareparts}
    Each needle of a partitioned needled line $(X,\cX)$ is necessarily an open interval of $\cX$. 
\end{lem}

\begin{proof}
    Let $N$ be a needle, then $\cX$ is not trivial and admits a compatible indexation $(X_i)_{i\in \Z}$. Let $X_i$ and $X_j$, with $i\leq j$, be the parts containing the boundary points of $N$. Since $X_i\sqcup X_j$ is not separated, we have $i+1<j$. 
    On the other hand $X_{i-1}\sqcup X_i\sqcup X_{i+1}$ and $X_{j-1}\sqcup X_j\sqcup X_{j+1}$ are lines containing each a boundary point of $N$, therefore they must intersect in a nonempty subset of $N$. We have therefore $X_{i+1}= X_{j-1}\subset N$. 
    
The intervals $X_i$ and $X_j$ are disjoint, therefore at least one of the boundary points of $N$ is an extreme point of one of these intervals. Hence the interval $X_{i+1}= X_{j-1}\subset N$ contains in its closure one, and therefore both, of the boundary points of $N$. So if $X_{i+1}$ were not equal to $N$, the set $X\smallsetminus X_{i+1}$ would have three connected components, but the connected sets $\cup_{j>i+1}X_j$ and $\cup_{j<i+1}X_j$ would only cover two of them which is absurd. We just showed that $N=X_{i+1}$. It is in particular an open interval. 
\end{proof}

Given a partitioned needled line  $(X,\cX)$, if a $C^r$-action $\Gamma\curvearrowright X$ permutes the parts of the partition $\cX$, we shall write $\Gamma\curvearrowright (X,\cX)$. A coupled pair of needle-moving actions will be a pair of needle-moving actions on partitioned needled lines $\Gamma\curvearrowright (X,\cX)$ and $\Gamma\curvearrowright (Y,\cY)$ endowed with a {\em coupling}, that is, a $\Gamma$-equivariant bijection $\phi\colon \cX\to \cY$ so that certain properties are satisfied.

We first define for the case of trivial partitions, meaning that $\cX=\{X\}$, $\cY=\{Y\}$ and $X$ and $Y$ are lines. The "coupling" will then be the trivial bijection $\phi\colon \cX\to \cY$. Nevertheless we want some additional property. 

The group $\Gamma$ is still isomorphic either to $\Z^2$ or to the fundamental group of the Klein bottle.
Let $\Gamma_0\subseteq \Gamma$ be the maximal subgroup isomorphic to $\Z^2$. Choosing an identification of $\Gamma_0$ to $\Z^2$ allows to define the direction $\delta$ of an action on a line $\Gamma_0\curvearrowright X$ without globally fixed point, as in \Cref{d.cadente}.

\begin{defi}[product coupling]\label{d.coupling}
A {\em product-coupling} is a pair of needle-moving  actions $\Gamma\curvearrowright (X,\cX)$ and $\Gamma\curvearrowright (Y,\cY)$ on trivially partitioned needled lines such that the actions $\Gamma_0\curvearrowright X$ and $\Gamma_0\curvearrowright Y$ have different directions. 
\end{defi}

Obviously the direction of an action $\Gamma_0\curvearrowright X$ depends on the choice of an identification of $\Gamma_0$ to $\Z^2$. However the fact that its direction is different from that of the action $\Gamma_0\curvearrowright Y$ does not depend on that choice. Our product coupling notion is therefore well-defined.

\begin{example}\label{e.product} Let $({\cal F},{\cal G})$ be a pair of transverse foliations on a torus $M$ with a global product structure, and let $(\widetilde{\cal F},\widetilde{\cal G})$ be their lifts to the universal cover $\widetilde{M}$, so that their  respective leaf spaces are two lines $X$ and $Y$.
According to \Cref{c.line}, the induced actions of $\Gamma:=\pi_1(M)$ on the trivially partitioned lines $(X,{\cal X})$ and $(Y,{\cal Y})$ through deck transformations are product-coupled. 
\end{example}

We now deal with nontrivially partitioned needled lines and nonproduct couplings. An {\em action of a group $\Gamma$ on a partitioned needled line} $(X,\cX)$  is an action $\Gamma\curvearrowright X$ that permutes the elements of $\cX$. We denote it by $\Gamma\curvearrowright (X,\cX)$. 
Given a compatible indexation $(X_i)_{i\in\Z}$, that action induces an action of $\Gamma$ on $\ZZ$ by monotonous bijections, defined by $\gamma\cdot X_i=X_{\gamma\cdot i}$. Indeed, since $X$ is simply connected and by \Cref{l.halfreeb} the set $X\smallsetminus X_i$ has exactly two connected components $\cup_{j>i}X_j$ and $\cup_{j<i}X_j$ which are therefore sent by the action of $\gamma$ on the two connected components $\cup_{j>\gamma\cdot i}X_j$ and $\cup_{j<\gamma\cdot i}X_j$ of $X\smallsetminus X_{\gamma\cdot i}$. Therefore \Cref{l.needlesareparts} implies:

\begin{prop}\label{p_kernel}
    If the needled line $X$ has at least two needles, then the kernel of the action $\Gamma\curvearrowright \cX$ induced by the action $\Gamma\curvearrowright (X,\cX)$, is the same as the kernel of the action on the set of needles. 
    
    In particular, when that action is needle moving, it is 
    described in \Cref{p.admiss}.
\end{prop}

Let ${\tk}\in \Gamma$ and a compact set $\Sigma \subset X$. We call the set of points $x\in X$ such that the $\omega$-limit of the sequence ${\tk}^n\cdot x$ is in  $\Sigma$ the {\em basin of attraction} of $\Sigma$  {\em for the action of $\tk$}. The  basin of attraction of $\Sigma$ for the action of $\tk^{-1}$ is the {\em basin of repulsion} of $\Sigma$ {\em for the action of $\tk$}.
If ${\tk}\in \Gamma$ leaves invariant an open interval $X_i\in \cX$ and a neighbouring segment $X_j$ where $j=i\pm 1$, but fixes no point inside $X_i$, then  $X_i$ is either in the basin of attraction or in the basin of repulsion of the segment $X_j$. We say then that $X_i$ is respectively {\em $\tk$-attracted} and {\em $\tk$-repelled} by $X_j$. 

\begin{rema}
If an open interval $X_i$ is not a needle, then it is attracted by one of the segments $X_{i\pm 1}$ and repelled by the other. If it is a needle, then it is either attracted by both or repelled by both, and we may simply call it {\em attracted} or {\em repelled}, respectively.
\end{rema}


\begin{defi}[nonproduct coupling]\label{d.klein}
A {\em nonproduct-coupling} is a pair of needle-moving  actions $\Gamma\curvearrowright (X,\cX)$ and $\Gamma\curvearrowright (Y,\cY)$ on non-trivially partitioned needled lines, endowed with a {\em coupling}, that is, a $\Gamma$-equivariant bijection $\phi\colon \cX\to \cY$ such that 
\begin{enumerate}
\item the common kernel of the induced actions $\Gamma\curvearrowright\cX$ and $\Gamma\curvearrowright \cY$ is nontrivial of the form $K=\langle\tk\rangle$.
\item the action of $\tk$ fixes no points in the open intervals of $\cX$ and $\cY$,
\item there are compatible indexations $(X_i)_{i\in \Z}$ and  $(Y_i)_{i\in \Z}$ of $\cX$ and $\cY$ so that $\phi(X_i)=Y_i$ and such that we have the following equivalences for all $i\in \Z$:
 \begin{align*}X_i \mbox{ open} &\Leftrightarrow Y_i\mbox{ closed}\\
 \mbox{ for $j=i\pm 1$, }\quad X_i \mbox{ is $\tk$-attracted by }X_{j}&\Leftrightarrow Y_{j}\mbox{ is $\tk$-attracted by }Y_i \qquad\qquad
        \end{align*}
   \end{enumerate}     
 \end{defi}

A {\em coupled pair of actions} is then a pair of needle-moving actions on partitioned needled lines $\Gamma\curvearrowright (X,\cX)$ and $\Gamma\curvearrowright (Y,\cY)$ and a bijection $\phi\colon \cX\to \cY$ that form either a product-coupling or a nonproduct coupling. We denote it by $ \Gamma\curvearrowright (X,\cX)\overset{\phi}\longrightarrow\Gamma\curvearrowright (Y,\cY)$

\subsection{Coupled actions classify transverse foliations}

\begin{prop}\label{e.partitionedSL}
Let $(\ff,\gg)$ be a pair of transverse foliations on a closed surface $M$. Then the partitions into incidence classes give partitioned needled lines $(X,{\cal X})$, $(Y,{\cal Y})$ and a canonical coupling $\Gamma\curvearrowright (X,\cX)\overset{\phi}\longrightarrow\Gamma\curvearrowright (Y,\cY)$ where, for any interval $X_i\in \cX$,
\begin{itemize}
\item  if $X_i$ is open then $\phi(X_i)\in \cY$ is the set of leaves that only intersect leaves in $X_i$,
\item if not then $\phi(X_i)$ is the set of leaves that intersect a (equivalently any) leaf in $X_i$.
\end{itemize}
\end{prop}

We call that coupled pair of actions the {\em coupled pair of holonomy actions} of the pair of foliations $(\ff,\gg)$. We prove \Cref{e.partitionedSL} in \Cref{sss.trans}.

\begin{defi}  
  Given two couplings of $C^r$-actions, $\Gamma\curvearrowright (X,\cX)\overset{\phi}\longrightarrow\Gamma\curvearrowright (Y,\cY)$ and  $\Delta\curvearrowright (X',\cX')\overset{\psi}\longrightarrow\Delta\curvearrowright (Y',\cY')$, a {\em $C^r$-isomorphism} between them
is the data of
\begin{itemize} \item a pair of $C^r$-diffeomorphisms $f\colon X\to X'$ and $g\colon Y\to Y'$ that send partitions on partitions and that commutes to the couplings: $g\circ \phi=\psi\circ f$
\item a group isomorphism $A\colon \Gamma\to
 \Delta$ for which the following diagrams commute:

\[\xymatrix{X \ar[rr]^{x\mapsto \gamma\cdot x} \ar[d]^f && X \ar[d]^f \\
           X' \ar[rr]^{x\mapsto A\gamma\cdot x} && X'} \qquad 
           \xymatrix{Y \ar[rr]^{y\mapsto \gamma\cdot y} \ar[d]^g && Y \ar[d]^g \\
           Y' \ar[rr]^{y\mapsto A\gamma\cdot y} && Y'}\]
\end{itemize}
 When $\Gamma=\Delta$ and  $A=\mathrm{id}$, we say that the couplings of actions are \emph{$C^r$}-conjugated.
  \end{defi}

\begin{example}
    Consider transverse $C^r$-foliations $\cF$ and $\cG$ on 
    a closed surface $M$
    and their images $\cF'$ and $\cG'$ by a diffeomorphism $\Phi\colon M\to N$. Then $\Phi$ induces a $C^r$-isomorphism between their respective coupled pairs of holonomy actions.

 When $M=N$ and $\Phi$ is isotopic to $\mrm{Id}$, the pairs of coupled holonomy actions are $C^r$-conjugated. In that case, we say that the pairs $(\ff,\gg)$ and $(\ff',\gg')$ are {\em $C^r$-isotopic}.
\end{example}

\begin{thm}\label{t.toto2}
Coupled $C^r$-actions classify pairs of transverse  $C^r$-foliations on compact surfaces. Precisely:
\begin{itemize}
    \item any coupled pair of $C^r$-actions of $\Gamma$ is the coupled pair of holonomy actions of two transverse $C^r$-foliations on a surface $M$ such that $\pi_1(M)=\Gamma$.
    \item two pairs of transverse $C^r$-foliations on closed surfaces are $C^r$-equivalent (resp. $C^r$-isotopic) if and only if their coupled pairs of holonomy actions are $C^r$-isomorphic (resp. $C^r$-conjugated).
\end{itemize}
\end{thm}


We prove \Cref{t.toto2} in \Cref{sss.proofpairs}.

\subsubsection{Proof of \Cref{e.partitionedSL}: transverse foliations give coupled actions}\label{sss.trans}
It is true if the pair $(\ff,\gg)$ is of  product type, as noted in \Cref{e.product}. We assume therefore that it is of nonproduct type.

Let $\overline \ff$ and $\overline \gg$ be the lifts of the foliations $\ff$ and $\gg$ to  the orientation cover $\overline M$ of $M$.
    By \Cref{p.np=pcl}, there 
    exists  
    ${\tk}\in \pi_1(\overline M)\subset \pi_1(M)$ 
    such that the free homotopy class of  any  compact leaf of $\overline \ff$ and $\overline \gg$ is represented by $\tk^{\pm 1}$. Let $\widehat M:=\widetilde M/\langle \tk\rangle$ be the infinite cylinder and $\widehat\pi\colon  \widetilde M\to \widehat M$ the canonical projection. Let $\mathcal C$ be the formal disjoint union  $\mathcal C_X \sqcup \mathcal C_Y$ where \[\mathcal C_X:=\{x\in X, \widehat\pi x \mbox{ compact}\}\] and 
    \[\mathcal C_Y:=\{y\in Y, \widehat\pi y \mbox{ compact}\}.\]
    Let $\leq$ be one of the two total orders on $\cC$ such that, for all $z\in \cC$, the set $\{a\leq z\}$ is the subset of $\cC$ of the leaves in one of the connected components of $\widetilde M\smallsetminus z$.

\begin{figure}[ht!]
 \def\svgwidth{380pt}           
\begin{center}
    {\small 
 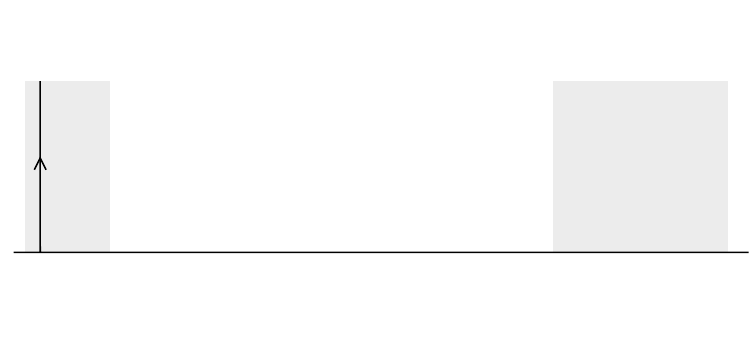
 }
\end{center}
 \caption{\small Coding of a pair of needled lines associated to transverse foliations. The sets $X_i$ are intervals of leaves of the red foliation $X$ and the sets $Y_i$ are intervals of leaves of the blue foliation~$Y$.} 
 \label{f.Codage_feuilletages_transverses1}
 \end{figure}

    There exists $\varepsilon>0$ such that for all $x\in \cC_X$ and $y\in \cC_Y$ the minimal distance between $\widehat\pi x$ and $\widehat\pi y$ is greater than $\varepsilon$.
As a consequence and as depicted in \cref{f.Codage_feuilletages_transverses1}, there are two sequences $(x_i)$ and $(y_i)$ of $\cC$ such that $\cC_X=\sqcup_{2\ZZ}[x_i,x_{i+1}]\cap \cC_X$, $\cC_Y=\sqcup_{2\ZZ}[y_{i+1},y_{i+2}]\cap \cC_Y$ and $y_i< x_{i}\leq x_{i+1}< y_{i+1}\leq y_{i+2}$ for all $i \in 2\Z$.

For all $i\in 2\ZZ$, let $X_i\subset X$ be the closed 
subset of $X$ delimited by $x_i$ and $x_{i+1}$, and let $X_{i+1}\subset X$ be the open 
subset delimited by $x_{i+1}$ and $x_{i+2}$. The sets $X_i$ form a partition $\cX$ of the needled line $X$. 
Non Hausdorff pairs of $X$ are elements of $\mathcal C_X$ and separated by at least an element of $\mathcal C_Y$, therefore  $X_{i-1}\sqcup X_i\sqcup X_{i+1}$ is an open connected Hausdorff set, that is an open interval. In particular $X_i$ is a segment and $X_{i+1}$ an open interval which we respectively denote by $[x_i,x_{i+1}]$ and $(x_{i+1},x_{i+2})$. This proves that $(X,\cX)$ is a partitioned needled line with compatible indexation $§(X_i)_{i\in \ZZ}$.

We now show that $\cX=(X_i)_{i\in \Z}$ and $\cY=(Y_i)_{i\in \Z}$ are the partitions of $X$ and $Y$ into incidence classes. We recall the following: 

\begin{fact}\label{f.accumulation}
 For any $y\in Y\smallsetminus \cC_Y$, the projection $\widehat \pi y$ accumulates on two different circles $\widehat\pi y_{-}$ and $\widehat \pi y_{+}$, where $y_{-}, y_{+}$ are the elements of $\cC_Y$ closest to $y$, that is, the unique pair such that the connected component of $y$ in $Y\smallsetminus \{y_{-}, y_{+}\}$ does not intersect $\cC_Y$.
The same obviously holds if we replace $Y$ by $X$.   
\end{fact}

Thus, when $i\in 2\Z$, the projection $\widehat\pi y$ of any $y\in Y_i$ accumulates on $\widehat\pi y_i$ and $\widehat\pi y_{i+1}$. In particular it crosses $\widehat\pi x_i$, that is, $y$ crosses $x_i$. Conversely any leaf $y\in Y$ that crosses $x_i$ is separated from the other lines of $\cC_Y$ by $y_i$ and $y_{i+1}$ therefore $y\in Y_i$. Hence $Y_i$ is the set of leaves of $Y$ that intersect $x_i$. It is a union of incidence classes.
In order to finish the proof that $Y_i$ is a single incidence class, we are left to prove that if $x\in X$ intersects one leaf of $Y_i$, then it intersects all of them. Let $x\in X$ intersect one leaf of $Y_i$ and let $y\in Y_i$. 
We have the following cases: 
\begin{itemize}
    \item the leaf $x$ is in $[x_{i},x_{i+1}]$, that is, in between  $x_{i}$ and $x_{i+1}$. Then the leaf $\widehat\pi y$, which accumulates on the circles $\widehat\pi y_{i}$ and $\widehat\pi y_{i+1}$, has to cross the circles $\widehat\pi x_{i}$ and  $\widehat\pi x_{i+1}$. The leaf $y$ therefore has to cross the lines $x_{i}$ and $x_{i+1}$, that is, the restriction of the canonical projection $\tilde{M}\to X$ to $y\subset \tilde{M}$ contains the elements $x_{i},x_{i+1}\in X$. As subset $y\subset \tilde{M}$ is connected, so is its image in $X$ which, by simple connectedness of $X$ and by \Cref{l.halfreeb}, has to contain the whole segment $[x_i,x_{i+1}]$. In particular, $y$ cuts $x\in [x_{i},x_{i+1}]$. 
    \item the leaf $x$ is not in $\cC_X$ and lies in between $x_{i-1}$ and $x_{i}$. As a consequence of \Cref{f.accumulation}, $\widehat\pi x$ accumulates on $\widehat\pi x_{i-1}$ and $\widehat\pi x_{i}$, in particular the line $x_{i}$ is an asymptote of the line $x$. Any such $x$ cuts the strip in $\widetilde M$ delimited by $y_{i}$ and $x_{i}$ into two connected components: one that contains one half $y^+_{i}$ of the line $y_{i}$ and another that contains $x_{i}$. 
A picture makes it clear that the transversality of the foliations forces $y$ to accumulate on the half-line $y^+_{i}$. By connectedness of $y$, $y$ meets~$x$.
\item the leaf $x$ is not in $\cC_X$ and lies in between $x_{i+1}$ and $x_{i+2}$. This is treated the same way as the previous case.
\end{itemize}
This proves that $Y_i$ is an incidence class. 
The previous reasoning also straightforwardly implies that $X_i$ is the set of leaves $x\in X$ that meet each of the leaves $y\in Y_i$ and only these leaves of $Y$. Therefore $X_i$ is also an incidence class of $X$. 
Exchanging the roles of $X$ and $Y$ we get the same conclusion for all $i\in 2\Z+1$. Thus $\cX=(X_i)_{i\in \Z}$ and $\cY=(Y_i)_{i\in \Z}$ are the partitions of $X$ and $Y$ into incidence classes.

\begin{figure}
 \def\svgwidth{440pt}           
\begin{center}
  {\small 
 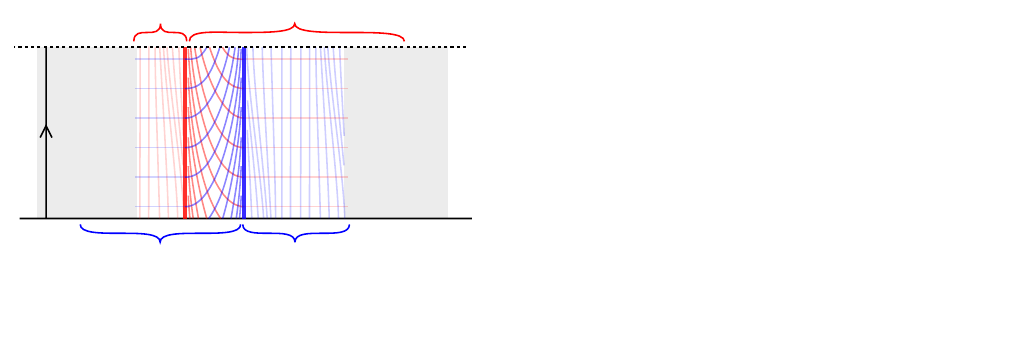}
\end{center}
 \caption{\small Dynamics of the action of $\tk$ on the needled lines $X$ and $Y$: this picture illustrates that $X_{i}$ is $\tk$-attracted by $X_{i-1}$ if and only if $Y_{i-1}$ is $\tk$-attracted by $Y_{i}$. A symmetrical picture would illustrate the equivalence obtained by replacing $i-1$ by $i+1$.
Note that the action of $\tk$ on $X$ is the inverse of the holonomy action as usually defined.
 }
 \label{f.Codage_feuilletages_transverses2}
 \end{figure}

We now show that we have indeed a coupling.
Note that the action $\Gamma:=\pi_1(M)\rightarrow \widetilde{M}$ preserves the foliations, therefore the induced holonomy actions $\Gamma\curvearrowright X,Y$ send incidence classes on incidence classes and the map $\phi$ defined in \Cref{e.partitionedSL} is $\Gamma$-equivariant. Note also that for all $i\in \ZZ$, the set $Y_i$ is indeed $\phi(X_i)$.
 Item 1 of \Cref{d.klein} is satisfied by construction and Item 2 is clear from the fact that the fixed points of the action of $\tk$ are the leaves that project on compact leaves. Finally Item 3 comes from the fact that for each $i\in 2\Z$, if $X_i$ were $\tk$-attracted by $X_{i-1}$ and $Y_{i-1}$ is $\tk$-repelled by $X_i$ then the action of $\tk$ on the $\tt$-invariant set $E^{-1}(X_i\times Y_{i-1})\subset \widetilde M$, where $E$ is the canonical embedding defined in \Cref{d_CanEmbedding}, is not properly discontinuous. This contradicts that $\Gamma$ acts properly discontinuously on $\widetilde M$. Note that the equivalence can also be read on a picture, see \Cref{f.Codage_feuilletages_transverses2}.
This ends the proof of \Cref{e.partitionedSL}.

\subsubsection{Proof that coupled actions classify transverse foliations}\label{sss.proofpairs}

In this section, we prove \Cref{t.toto2}.

\begin{proof}[Proof of \Cref{t.toto2} in the product case]
Consider product-coupled $C^r$-actions $\Gamma \curvearrowright X$ and $\Gamma \curvearrowright Y$. Then by \Cref{c.line} and \Cref{f.illeduproviseur}, the  product action $\Gamma \curvearrowright X\times Y$ is free and properly discontinuous, 
and the quotient $X\times Y/\Gamma$ is a $C^r$-torus or Klein bottle endowed with a pair of transverse $C^r$-foliations whose holonomies are the actions $\Gamma \curvearrowright X$ and $\Gamma \curvearrowright Y$. It shows the first point, the proof of the second point is straightforward.
\end{proof}
\begin{proof}[Proof of \Cref{t.toto2} in the nonproduct case]
Consider now a nonproduct coupling of $C^r$-actions $\Gamma\curvearrowright (X,\cX)\overset{\phi}\longrightarrow\Gamma\curvearrowright (Y,\cY)$. 
We build a surface $M$ endowed with a pair of transverse $C^r$ foliations $\cF$ and $\cG$ whose coupled pair of holonomy actions is that coupled pair of actions. 

Choose compatible indexations $(X_i)$ and $(Y_i)$ of $\cX$ and $\cY$ satisfying the assumptions of \Cref{d.klein}.
If $X_i$ is an open interval, then $Y_i$ is a segment and $Y_{i-1}\cup Y_i\cup Y_{i+1}$ is an open subset of $Y$ homeomorphic to $\RR$. Consider then the open subset $\Delta_i=X_i\times (Y_{i-1}\cup Y_i\cup Y_{i+1})\subset X\times Y$. If $X_i$ is not an open interval, then $Y_i$ is, and we consider the open subset $\Delta_i=(X_{i-1}\cup X_i\cup X_{i+1})\times Y_i\subset X\times Y$. 
As noted before the statement of \Cref{p_kernel}, the induced action $\Gamma\curvearrowright \Z$ is an action by monotonous bijections, and since $\phi(X_i)=Y_i$ for all $i\in \ZZ$, the product action of $\ZZ^2$ on $X\times Y$ permutes the sets $\Delta_i$, therefore $\cU=\cup_{i\in \ZZ} \Delta_i$ is an open $\Gamma$-invariant set.
Note that $\Delta_{i}\cap \Delta_{i\pm 1}$ are two disjoint open disks in $\Delta_i$. As a consequence $\cU$ is a plane. As a useful remark for later, note also that the set of sets $\{\Delta_i,i\in \ZZ\}$, therefore $\cU$, do not depend on the choice of compatible indexations.
Since $\Gamma$ acts by $C^r$-diffeomorphisms on $X$ and $Y$, it also does on $\cU$.

\begin{figure}
\centering
\def\svgwidth{0.9\textwidth}
\includegraphics[scale=.8]{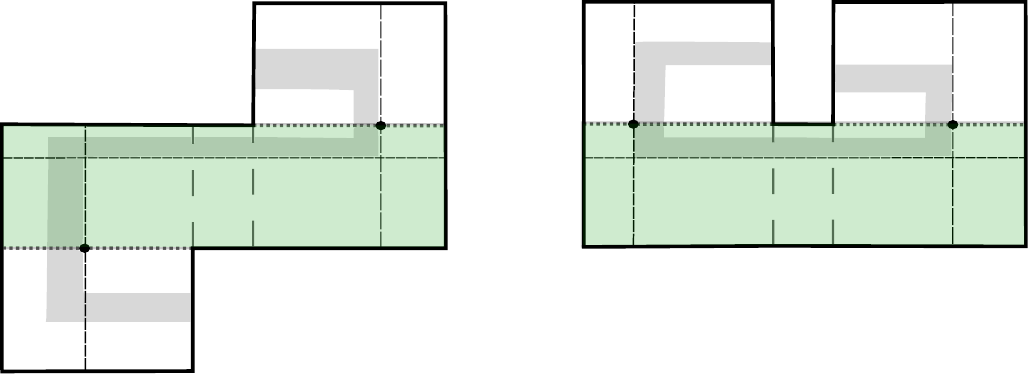}
\caption{$\Delta_{i-1}\cup\Delta_i\cup \Delta_{i+1}$  when $X_{i}$ is a non trivial segment ($\Delta_i$ is in green) and the segments $Y_{i-1}$ and $Y_{i+1}$ are both trivial. The leaves of $\widetilde\ff$ (resp. $\widetilde\gg$)  are vertical (resp. horizontal) lines. On the left the attractive case, on the right the semi-attractive one. The grey area represents  the domain delimited by $C$ and ${\tk}\cdot C$.}\label{fi}
\end{figure}
Note also that the coordinate projections of $\cU$ are surjective submersions whose fibres are connected,  so that those fibres form two foliations $\widetilde\cF$ and $\widetilde\cG$ on $\cU$  that are invariant by the $\Z^2$-action and whose leaf spaces are $X$ and $Y$ (they read as the horizontal and vertical foliations on Figure \ref{fi})  and such that $\cU$ is the set of the pairs $(x,y)\in X\times Y$ such that the corresponding leaves in $\widetilde\cF$ and $\widetilde\cG$ intersect. We now prove that $\Gamma$ acts properly discontinuously on $\cU$. 
\begin{itemize}
    \item \underline{First case: $\Gamma$ isomorphic to $\ZZ^2$.} The chosen compatible indexations $(X_i)_{i\in \ZZ}$ and $(Y_i)_{i\in \ZZ}$ make those actions equivalent to a common action $\Gamma\curvearrowright\Z$ by monotonous bijections. Since the kernel $K=\langle \tk\rangle$ of that action is cyclic, there is an element of $\Gamma$ that acts by a non-trivial translation on $\Z$ and therefore, by commutativity of $\Gamma$, all elements of $\Gamma$ act by translations on $\Z$. Then $\tk$ is primitive and $\Gamma=\langle\tk, c\rangle$ where for some $\ell\neq 0$, we have ${\tt c}\cdot X_i=X_{i+\ell}$, for all $i\in \Z$. That $\ell$ is actually even (open intervals are sent on open intervals).

For all $0\leq i<\ell$, if $X_i$ is an open interval, let $x_i\in X_i$ else let $y_i\in Y_i$. This extends uniquely into two families of points $x_i\in X_i$ and $y_i\in Y_i$, indexed by $i\in 2\Z$ and $i\in 2\Z+1$ respectively, such that for all respective $i$ we have ${\tt c}\cdot x_i=x_{i+\ell}$ and ${\tt c}\cdot y_i=y_{i+\ell}$.


If $X_i$ is an open interval, define $I_i=\{x_i\}\times [y_{i-1},y_{i+1}]$ else define $I_i=[x_{i-1},x_{i+1}]\times\{y_i\}$.
Let $C$ be the union of the sets $I_i$. This is a ${\tt c}$-invariant line disjoint from its image ${\tk}\cdot C$ by the action of ${\tk}$ (it is enough to control the image of the breaking points of $C$, see figure \ref{fi}). Then the curve $C$ and its image ${\tk}\cdot C$ delimit a ${\tt c}$-invariant fundamental domain ${\cal D}_K$ of the action of $K$  on $\cU$, this is easily checked by restriction to each subset $X_i\times Y_j$ of $\cU$.

Let $J=X_0\times \{y_{-1}\}$ and ${\tt c}\cdot J=X_\ell\times \{y_{\ell-1}\}$. These curves clearly delimit a $K$-invariant fundamental domain ${\cal D}_{\tt c}$ for the $\langle{\tt c}\rangle$-action on $\cU$.
Any compact set $L$ is contained in a finite union $\cup_{|m|\leq p}m{\tk} \cdot {\cal D}_K$ and a finite union $\cup_{|n|\leq p}n{\tt c}\cdot {\cal D}_{\tt c}$. Therefore $((n{\tt c}+m{\tk})\cdot L)\cap L\neq\emptyset$ implies $|n|,|m|\leq 2p$. This proves proper discontinuity.
    \item \underline{Second case:  $\Gamma=\langle \ta,\tb |\ta\tb=\tb^{-1}\ta\rangle$.}
The subgroup $\Gamma_0=\langle \ta^2,\tb\rangle$ is isomorphic $\Z^2$ and of index $2$. By \Cref{l.ène}, we have induced coupled actions $\Gamma_0\curvearrowright(X,\cX)\overset{\phi}\longrightarrow\Gamma_0\curvearrowright(Y,\cY)$. By the first case, $\Gamma_0$ acts properly discontinuously on $\cU$. By \Cref{f.illeduproviseur} $\Gamma$ also acts properly discontinuously.
\end{itemize}
The torsion-free $\Gamma$ acts properly discontinuously therefore it acts freely. Then the $\Gamma$-invariant foliations $\widetilde{\cal F}$ and $\widetilde{\cal G}$ on $\cU$ induce on the torus or Klein bottle $M=\cU/\Gamma$ a pair of $C^r$ foliations ${\cal F}$ and ${\cal G}$ whose coupled holonomy actions are the actions $\Gamma \curvearrowright (X,{\cal X})$ and $\Gamma \curvearrowright(Y,{\cal Y})$.

We are left to prove the converse implication of the second  point of \Cref{t.toto2}. Consider a $C^r$-isomorphism $f\colon X\to X'$, $g\colon Y\to Y'$ and $A\colon \Gamma\to \Delta$ between a pair of coupled $C^r$-actions
\begin{align*}
    \Gamma&\curvearrowright (X,\cX)\overset{\phi}\longrightarrow\Gamma\curvearrowright (Y,\cY)\\
    \Delta&\curvearrowright (X',\cX')\overset{\psi}\longrightarrow\Delta\curvearrowright (Y',\cY').
\end{align*}
That isomorphism
naturally induces the $C^r$-diffeomorphism $\widetilde{\Phi}=(f,g)$ between open sets $\cU\subset X\times Y$ and $\cU'\subset X'\times Y'$ as we defined above, and thereby induces an isomorphism between the actions $\Gamma\curvearrowright \cU$ and $\Delta\curvearrowright \cU'$. That isomorphism sends the foliations $\widetilde{\cal F}$ and $\widetilde{\cal G}$ on the foliations $\widetilde{\cal F}'$ and $\widetilde{\cal G}'$, therefore it induces a $C^r$-diffeomorphism between the quotient surfaces $M$ and $M'$ that sends the foliations ${\cal F}$ and ${\cal G}$ on the foliations ${\cal F}'$ and ${\cal G}'$. Moreover, if $A=\rm{id}$ then $\widetilde {\Phi}$ commutes with the $\Gamma$-action, therefore, see \cite{Epstein}, $\Phi$ is isotopic to $\rm{id}$ and $\ff$ and $\gg$ are isotopic.
This ends the proof of \Cref{t.toto2}.
\end{proof}



\subsubsection{Proof that $\Z^2$ needle-moving actions are holonomy actions
}
  In this section, we deduce from our classification of pairs of transverse foliations the proof of the first part of our main result, \Cref{surjectif}, in the Abelian case. Namely, we prove that needle-moving $C^r$-actions of $\Z^2$ are holonomy actions of $C^r$-foliations. The case of the Klein bottle is postponed to \Cref{s.proof} in order to limit repetitions. 

\begin{proof}[Proof of \Cref{surjectif} \Cref{elabett} (toric case)]
Let $(X_i)_{i\in \ZZ}$ be the partition of $X$ into intervals and needles with an indexation that respects the natural order. The partition is permuted by the action of $\Gamma=\langle {\tt c}, {\tk}\rangle$, where ${\tk}\cdot X_i=X_i$ and there exists $\ell\neq 0$ such that ${\tt c}\cdot X_i=X_{i+\ell}$.

There exists a needled line $Y$ admitting a partition $(Y_i)_{i\in \ZZ}$ and  
an action of $\Gamma$ on $Y$ such that 
\begin{itemize}
\item for any $i$, we have  ${\tt c}\cdot Y_i=Y_{i+\ell}$
\item if $X_i$ is a needle, then $Y_i$ is a  point,
\item if $X_{i-1}$ and  $X_{i+1}$ are both attracted (resp. repelled) needles (for ${\tk}$), then $Y_i$ is an attractive (resp. repelling) needle (for ${\tk}$),
\item For $\epsilon=\pm 1$, if $X_{i-\epsilon}$ is an attractive needle and $X_{i+\epsilon}$ is a repelling one, then $Y_i$ is the interior of a ${\tk}$-invariant segment $I_i=[Y_{i-\epsilon},Y_{i+\epsilon}]$ so that for any $x\in Y_i$, we have $n{\tk}\cdot x\xrightarrow{n\to -\infty}Y_{i-\epsilon}$ and $n{\tk}\cdot x\xrightarrow{n\to +\infty}Y_{i+\epsilon}$. 
\end{itemize}

Then the actions $\Gamma \curvearrowright (X,{\cal X}),(Y,{\cal Y})$ form a coupled $C^r$-action. Its suspension gives a torus with a foliation $\ff$ whose holonomy action is $\Gamma \curvearrowright X$.
\end{proof}

The idea now is to show that a foliation whose holonomy action is $\Gamma \curvearrowright X$ is equivalent to a foliation obtained by the above construction with the help of an action $\Gamma \curvearrowright Y$ as specific (if not canonical) as possible.

\section{Projective needled lines and foliations}\label{s.projective}

\subsection{Definitions}
We denote by $\mathbb P$ the real projective line and by $\widetilde{\mathbb P}$ its universal cover. We identify $\mathbb P$ with $\R/\pi\Z$ and so $\widetilde{\mathbb P}$ with $\R$. Hence, the map $\tau:\R\rightarrow \R, x\mapsto x+\pi$  
is seen as a generator of the fundamental group of $\mathbb P$. In order to simplify the notation, the lift to $\widetilde {\mathbb P}$ of a homography will also be called a homography.
\begin{defi}\label{def_projstruc}
A projective $1$-dimensional manifold $X$ (Hausdorff or not) is a topological manifold $\Xt$ endowed with a (maximal) atlas taking values in $\widetilde {\mathbb P}$ and whose transition functions are restrictions of homographies. 

A (local) isomorphism between projective manifolds is a (local) homeomorphism that reads as a homography in projective coordinates. We denote by $\mrm{Aut}(X)$ the group of (projective) automorphisms of $X$ and by $\mrm{Aut}_0(X)$ its neutral component (for the compact-open topology).
\end{defi}
The following is classical for Hausdorff spaces and elementary in our $1$-dimensional case. We give a proof for the sake of completeness.
\begin{prop}\label{p.rohh}
Let $X$ be a projective simply connected 1-dimensional manifold. There exists a local isomorphism $D_X:X \rightarrow  \wP$, unique up to left composition by homography. It is called a developing map of~$X$.

Moreover, there exists a group homomorphism $\roic_X:\mrm{Aut}(X)\rightarrow  \mrm{Aut}(\wP)$ such that for any $\varphi\in \mrm{Aut}(X)$, we have $D_X\circ \varphi=\roic_X(\varphi)\circ D_X$. We call  this map the holonomy\footnote{it is unfortunate but the word holonomy is used in two different situations, we hope that it will not create too much confusion for the reader} homomorphism  of $X$.
\end{prop}

\begin{lem}\label{l.con}
    If $U$ and $V$ are two open connected subsets of a  simply connected 1-dimensional manifold $X$, then $U\cap V$ is connected.
\end{lem}

\begin{proof}
Let $x,y\in U\cap V$, and let a path $\gamma$ in $U$ fron $x$ to $y$. If there were $z\in \gamma\smallsetminus V$, then $U\cap V\smallsetminus \{z\}$ would be connected and therefore so would be $X\smallsetminus \{z\}$ since $U$ and $V$ are open and $X$ is connected. This would contradict \Cref{l.halfreeb}. Therefore $\gamma\subset U\cap V$. 
\end{proof}

\begin{fact}\label{f.dev}[Uniqueness of developing map]
    Let  $X$ be a projective simply connected 1-dimensional manifold. Let $C,D\colon X\to \wP$ be two developing maps. Then there exists a homography $h\colon \wP\to \wP$ such that $D=h\circ C$.
\end{fact}

\begin{proof}[Proof of \Cref{f.dev}]
    Let an open subset $U\subset X$ such that the restrictions of $C$ and $D$ to $U$ are isomorphisms on their images. Then there exists a homography $h\colon \wP\to \wP$ such that $D=h\circ C$ on $U$. Let $V\subset X$ be the maximal connected open set on which $D=h\circ C$. Let $x$ be in the closure $\overline{V}$ and let $U_x$ be a connected open neighborhood of $x$ such that $C$ and $D$ are isomorphisms from $U_x$ on their images. Let then a homography $g\colon \wP\to \wP$ such that $D=g\circ C$ on $U_x$.  Since $D=h\circ C$ on an open set of $U_x$ and that a homography of $\wP$ is determined by its value on any open set, we have $g=h$. In particular $x\in V$. So $V$ is closed and open in the connected set $X$. We deduce $V=X$.
\end{proof}

\begin{proof}[Proof of \Cref{p.rohh}]
Let $x_0\in X$. Let $\cU$ be the set of open connected subsets $U\subset X$ such that $x_0\in U$ and such that there exists a developing map $D_U\colon U\to \wP$. Let $U_0\in \cU$. For all $U\in \cU$, $U\cap U_0$ is connected  by \Cref{l.con}, so $D_U=h_U\circ D_{U_0}$ for some homography $h_U$ of $\wP$ by \Cref{f.dev}. Change now each $D_U$ to $h_U^{-1}\circ D_U$ so that all the maps $D_U$ coincide on a neighborhood of $x_0$. By \Cref{l.con} and \Cref{f.dev}, we have then $D_U=D_V$ on $U\cap V$ for all $U,V\in \cU$. Therefore the union $W=\cup_{U\in \cU} U$ is also in $\cU$. Let $x\in \overline{W}$, $V_x$ a small connected open neighborhood of $x$ such that there is a developing map $D_x\colon V_x\to \wP$. Then again \Cref{l.con} and \Cref{f.dev} allow to build a developing map on $W\cup V_x$. So $x\in W$. We deduce that $W=X$

If $\varphi\in  \mrm{Aut}(X)$ then $D_X\circ \varphi$ is another developing map, therefore there exists a homography $\roic_X(\varphi)$ such that $D_X\circ \varphi=\roic_X(\varphi)\circ D_X$. Clearly the map $\varphi\mapsto \roic_X(\varphi)$ is a homomorphism. 
\end{proof}
\begin{rema}\label{r.homagogo}
\begin{enumerate}
\item Let $\Xt$ be a simply connected $1$-dimensional topological manifold and $D:\Xt\rightarrow \wP$ be a local homeomorphism. Then there is a unique projective structure on $\Xt$ making $D$ a developing map of it. Moreover, if  $\varphi:\Xt\rightarrow \Xt$ is a homeomorphism, then the projective structures associated to $D$ and $D\circ \varphi$ are isomorphic.
\item
Let $I\subset \Z$ such that for all $i\neq j \in I, |i-j|\geq 2$. Let  $\Xt_I=\R\smallsetminus I{\mbox{\raisebox{-1mm}{$/$}}}_{\displaystyle \sim}$ be the topological needled line associated to it and $p_I:\R\smallsetminus I\rightarrow \Xt_I$ be the natural projection. Let $D:\Xt_I\rightarrow \wP$ be a local homeomorphism and $\Delta:\R\rightarrow \wP\cup\{\infty\}$ be  the continuous map coinciding with $D\circ p_I$ on $\R\smallsetminus I$. The projective structure associated to $D$ depends only on the following list modulo left composition by a homography:
\begin{itemize}
\item for each $i\in I$, $\Delta(i-1)$, $\Delta(i)$ and $\Delta(i+1)$ 
\item when $I$ is upper bounded, $\lim_{t\rightarrow +\infty}\Delta(t)$,
\item when  $I$ is lower bounded,  $\lim_{t\rightarrow -\infty}\Delta(t)$.
\end{itemize}
\end{enumerate}
It does not give yet a classification of projective needled lines since we did not consider isomorphisms acting non trivially on the set of needles.
\end{rema}
\begin{defi}[compare with \cite{chichinou} or \cite{God}] \label{deftp2}
Let $\ff$ be a foliation on a closed surface, $X$ its needled line. 
A projective structure on $X$ whose automorphism group contains the holonomy group of $\ff$ is called \emph{a transverse projective structure on $\ff$}.

A foliation with a \emph{given} transverse projective structure is called a transversely projective foliation.
\end{defi}
Let $\ff$ be a transversely projective foliation  on a closed surface $M$. Recall that the natural map $\pi_\ff:\widetilde M\rightarrow X$, which sends a point to the leaf of $\wff$ through it, is a submersion. The map $D_\ff=D_{X} \circ \pi_\ff$ is called a \emph{developing map} of $\ff$, it is thus a submersion. The leaves of $\wff$ are the connected components of its fibers.  The composition of the (foliated) holonomy action of $\ff$ with the holonomy homomorphism of $X$ gives a group homomorphism $\roic_\ff: \Gamma=\pi_1(M)\rightarrow \mrm{Aut}(\wP)$, called the \emph{geometric holonomy homomorphism} of $\ff$, such that $D_\ff\circ u=\roic_\ff(u)\circ D_\ff$ for any $u\in \Gamma$.
The projection in $\mrm{Aut}(\mathbb P)\simeq\mathrm{PGL}(2,\R)$ of $\roic_\ff(\Gamma)$ is called the \emph{reduced} (geometric) holonomy group of $\ff$. 
\begin{defi}\label{d.isomo}
Let $\ff$ and $\gg$ be two transversely projective $C^r$-foliations on a closed surface $M$. Let $X$ and $Y$ be their needled lines. We will say that $\ff$ and $\gg$ are {\em projectively equivalent} if there exists a $C^r$-diffeomorphism of $M$ sending $\ff$ on $\gg$ and inducing a projective isomorphism between $X$ and $Y$. 
\end{defi}
\begin{rema}
The (foliated) holonomy actions of two projectively equivalent transversely projective foliations are conjugated by a projective isomorphism. 
\end{rema}
\begin{defi}
A projective needled line $X$ is said to be \emph{useful} if there exists a needle-moving  $\Z^2$-action by automorphisms on $X$.
\end{defi}
\subsection{Classification of useful projective needled line} 
We denote by $\mathcal E=\{I\subset \Z\,|\, I  \text{ is bi-infinite, } \, \forall i\neq j\in I, |i-j|\geq 2 \}$, by bi-infinite we mean neither upper nor lower bounded. 
There is a natural action of $D_\infty$, the infinite dihedral group, on $\mathcal E$ induced by the usual action on $\Z$. The space of orbits of this action is denoted $\mathcal E{\mbox{\raisebox{-1mm}{$/$}}}_{\displaystyle D_{\infty}}$,  for any $I\in \mathcal E$ we denote by $\mathrm{Stab}(I)$ its stabilizer and by $[I]$ its orbit.

Let $\SpProj$ be the set  of isomorphism classes of projective needled lines $X$ such that 
\begin{itemize}
\item the set of needles of $X$  is bi-infinite,
\item there exists an element of $\mrm{Aut}_0(X)$ 
whose wandering set contains the needles.
\end{itemize}
There is a natural correspondence between $\mathcal E{\mbox{\raisebox{-1mm}{$/$}}}_{\displaystyle D_{\infty}}$ and $\SpProj$. First,  we need to introduce a transitional object, cf. \cite{Winny}.
\begin{defi}\label{d.pam}
Let $I\in \mathcal E$ and $c\in \{1,2\}$. We denote by $\Delta_{I,c}:\R\mapsto \wP$ the piecewise affine map having break points at \emph{each} $x\in I$ and only there, such that $|\Delta_{I,c}'(x)|=\frac{c\pi}2$ for every $x\not\in I$, $\Delta_{I,c}(0)=0$ and $\Delta_{I,c}(1)=\frac{c\pi}2$.
\end{defi}
For each $I\in \mathcal E$, we denote by $\Xt_I=\R\smallsetminus I{\mbox{\raisebox{-1mm}{$/$}}}_{\displaystyle \sim}$ the topological needled line defined in \Cref{p.defSL} and by $p_I:\R\smallsetminus I\rightarrow \Xt_I$ the natural projection.
\begin{fact}\label{f.def}
Let $I\in \mathcal E$, $c\in \{1,2\}$ and $\Delta_{I,c}$ be the associated piecewise affine map. There exists a unique local homeomorphism $D_{I,c}: \Xt_I\rightarrow \wP$ such that $\Delta_{I,c}=D_{I,c}\circ p_I$.
\end{fact}
We denote by $X_{I,c}$ the projective needled line having $D_{I,c}$ for developing map.
We can state now the correspondence:
\begin{theo}\label{p.bij}
The map  $\Psi:\mathcal E{\mbox{\raisebox{-1mm}{$/$}}}_{\displaystyle D_{\infty}}\times \{1,2\}\rightarrow \SpProj$ sending $([I],c)$ on the isomorphism class of $X_{I,c}$ is a bijection.
\end{theo}
\begin{cor}\label{t.classproj}
A projective needled line  $X$ is useful if and only if it is isomorphic to $\wP$, $(0,\frac \pi 2)$ or $(0,\pi)$ or to some $X_{I,c}$ with $I\in \mathcal E$ such that $\mathrm{Stab}(I)$ contains a translation.  
\end{cor}
\begin{figure}
\centering
\def\svgwidth{0.7\textwidth}
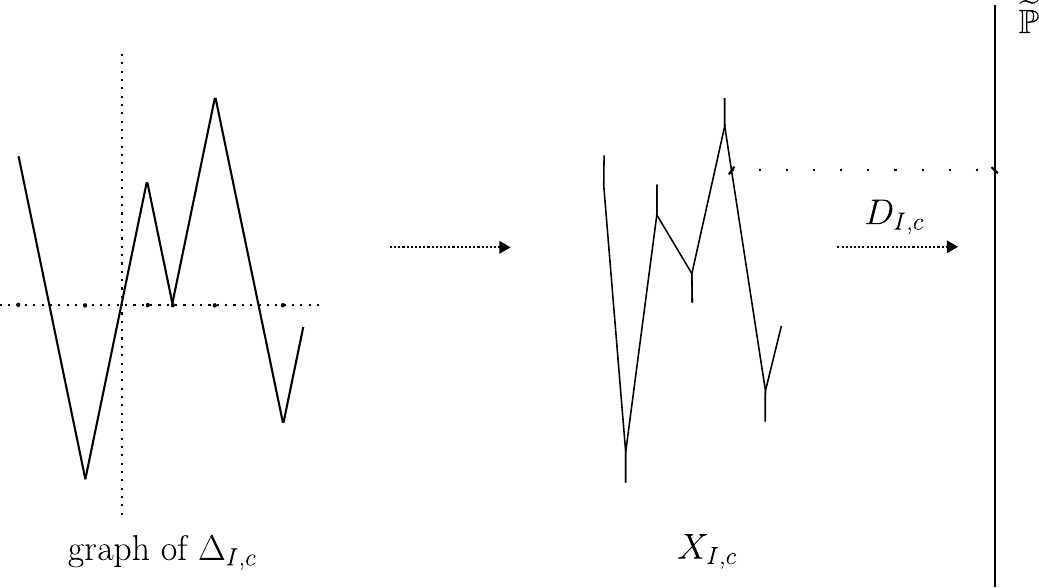
\caption{From $\Delta_{I,c}$ to $D_{I,c}$, through $X_{I,c}$}
\end{figure}
\begin{nota}\label{n.transfo}
\begin{itemize}
\item
For any $t\in \R$, we denote by  $h^t:\widetilde{\mathbb P}\rightarrow \widetilde{\mathbb P}$  the lift with fixed points of the hyperbolic homography that reads $[x:y]\mapsto [e^t x:e^{-t}y]$ in homogenous coordinates.  The fixed points of $h^t$, $t\neq 0$, are the lifts of $[0:1]$ and $[1:0]$ i.e.\ the points of $\frac \pi 2\Z$. We denote by $H$ the $1$-parameter subgroup they define and by $V^h$ its infinitesimal generator.
\item For any $t\in \R$, we denote by $p^t$ the lift to $\widetilde{\mathbb P}$ of the parabolic homography $[x:y] \mapsto  [x+ty:y]$ with fixed points. When $t\neq 0$, its set of fixed points is $\pi\Z$. We denote by $P$ the $1$-parameter subgroup they define and by $V^p$  its infinitesimal generator.
\end{itemize}
\end{nota}
Recall that $H$ is in the normalizer of $P$ and $HP$, being  a simply connected non Abelian $2$-dimensional Lie group, is isomorphic to the affine group of the real line.
\begin{prop}\label{p.autgroup}
Let $I\in \mathcal E$, $c\in \{1,2\}$ and $X_{I,c}$ the associated projective needled line.
Let $\roic$ be the holonomy homomorphism of $X_{I,c}$ associated to $D_{I,c}$. 
Then 
 the restriction of $\roic$ to $\mathrm{Aut}_0(X_{I,c})$ is injective, and 
 $$\roic(\mathrm{Aut}_0(X_{I,c})) =\left\{\begin{array}{lll}
 H, &\quad \text{ if } c=1, \\
 HP, &\quad \text{ if } c=2.
 \end{array}
 \right.
 $$
Moreover, there exists a subgroup $G$ isomorphic to $\mathrm{Stab}(I)$ such that $\mrm{Aut}(X)=\mrm{Aut}_0(X)\rtimes G$ and the projection of  $\roic(G)$ in $\mathrm{PGL}(2,\R)$ is finite (we will say that the element of $G$ are untwisted)
\end{prop}
\begin{proof} 
In order to have lighter notations, we set $X=X_{I,c}$.
Denote by $\mathfrak g$ the Lie algebra of projective vector fields of $\wP$. 
The group $\mrm{Aut}_0(X_{I,c})$ is spanned by the flows of the complete vector fields in $D_{I,c}^*\mathfrak g$. A vector field $V\in \mathfrak g$ induces a complete vector field on $X$ if $\Delta_{I,c}^*V$ extends continuously to $\R$ and vanishes on $I$. Consequently,  the Lie algebra of $\mrm{Aut}_0(X)$ is spanned by $D_{I,1}^*V^h$ when $c=1$ and 
by $D_{I,2}^*V^h$ and $D_{I,2}^*V^p$, if $c=2$.
It proves that $\roic(\mrm{Aut}_0(X))$ is equal to $H$ or $HP$. Note that any automorphism fixing the needles must be  in $\mrm{Aut}_0(X)$.

Let $\zeta\in \mathrm{Aut}(X)$ and $Z$ its lift to $\R$ (i.e. such that $\zeta\circ p_I=p_I\circ Z$). The homography  $\roic(\zeta)$ normalizes $\roic(\mathrm{Aut}_0(X))$, i.e. $H$ or $HP$, and therefore stabilizes $\frac {c\pi}2\Z$. 
It implies that $Z$ sends $\Z$ monotonously on itself and stabilize $I$, i.e. $Z|_\Z\in \mathrm{Stab}(I)$.  The map $\mu: \zeta\mapsto Z|_\Z$ is a group homomorphism between $\mathrm{Aut}(X)$ and  $\mathrm{Stab}(I)$ whose kernel is $\mathrm{Aut}_0(X)$. 

If  $n\mapsto n+\ell$ belongs to  $\mathrm{Stab}(I)$,  the map $\R\rightarrow \R,  x\mapsto x+\ell$ induces a diffeomorphism 
$T^\ell_X$ 
on $X$. Moreover,  $\Delta_{I,c}(x+\ell)=(-1)^k\Delta_{I,c}(x) +\Delta_{I,c} (\ell)$, with $k:=\# I\cap [0,\ell)$, therefore 
$T^\ell_X$ 
is an automorphism.
Similarly, if  $n\mapsto -n+m$ belongs to  $\mathrm{Stab}(I)$, 
then  $\Delta_{I,c}(-x+m)+\Delta_{I,c}(x)=2\Delta_{I,c}(\frac m2)$ if $\frac m2\in I$ and  $\Delta_{I,c}(-x+m)-\Delta_{I,c}(x)=0$ otherwise. Hence, the map $\R\rightarrow \R,  x\mapsto -x+m$ induces an automorphism denoted 
$S^m_X$ on $X$. 

Finally, we conclude by noting that the map from $\mathrm{Stab}(I)$ to $\mrm{Aut}(X)$ 
is a section of $\mu$ and 
$\roic(T^\ell_X)$ and $\roic(S^m_X)$ are  
translations or symmetries.
\end{proof}
\color{black}
\begin{nota}\label{n.couic}
Given $X$  of the form $X_{I,c}$. 
For any $t\in \R$ and $f\in \{h,p\}$, we denote by $\mathbf f_X^t$ the element of $\mathrm{Aut}_0(X)$ such that $\roic(\mathbf f_X^t)=f^t$. It is an element of the flow of $D_{I,c}^*V^f$.
Of course  $\mathbf p^t_X$ is defined only when $c=2$.

We denote by $T^\ell_X$, where $\ell\in \Z$,  the automorphism of $X=X_{I,c}$ that lifts to $x\mapsto x+\ell$ and by $S^m_X$ the one that lifts to $x\mapsto x+m$ (when they exist). 

We extend these notations to the Hausdorff case by setting $X_{\emptyset,c}=\wP$. Hence, when $I=\emptyset$,  $ \mathbf f^t_X=f^t$ and $T^\ell_X=(x\mapsto x+\ell)$ and $S^\ell_X=(x\mapsto -x+\ell)$.

\end{nota}\label{n.odoc}
The following fact precise the group structure of $\mrm{Aut}(X_{I,c})$.
\begin{fact}\label{f.rel} Let $(I,c)\in \mathcal E\times\{1,2\}$, $X=X_{I,c}$ and $\roic$ be its holonomy homomorphism. Following \Cref{n.couic}, we have 
\begin{itemize}
\item 
$\roic(T^\ell_X)$
is  direct if and only if $k=\#(I\cap [0,\ell))$ is even, 
 $\roic(S^m_X)$ is direct if and only if $ \frac m2 \in I$.
\item 
If $c=1$, then 
$T^\ell_X\circ \mathbf h_X^t=\mathbf h_X^{(-1)^\ell \,t}\circ T^\ell_X$ and  
$S^\ell_X\circ \mathbf h_X^t=\mathbf h_X^{(-1)^\ell \,t}\circ S^\ell_X$.
\item
If $c=2$, then 
\begin{itemize}
\item 
$T^\ell_X\circ \mathbf p_X^t=\mathbf p^{(-1)^k \,t}\circ T^\ell_X$,
where $k=\#(I\cap [0,\ell))$ and 
 $S^m_X$ and $\mathbf p^t_X$ commutes if and only if $\frac m2\in I$ or $t=
 0$. 
\item $T^\ell_X$ and $S^m_X$ always commute with $\mathbf h_X^t$. 
 \end{itemize} 
 \end{itemize}
\end{fact}
\begin{proof}[Proof of \Cref{f.rel}] The first point has been proven during the proof of \Cref{p.autgroup}. The second one is a direct consequence of the fact that a homography commutes (resp. anticommutes) with the elements of $H$ if and only it preserves $\pi\Z$ and $\frac{\pi}2\Z$ (resp. $\frac{\pi}2\Z$ but not $\pi\Z$). The third one follows from the fact that a homography commutes (resp. anticommutes) with the elements of $P$ if and only it preserves $\pi\Z$ and the orientation (resp. $\pi\Z$ but reverses the orientation).
\end{proof}
\begin{proof}[Proof of \Cref{p.bij}]
Let $c\in \{1,2\}$, $I,J$ in $\mathcal E$ and $d\in D_\infty$ such that $d\cdot J=I$. 
For each $K\in \{I,J\}$, let  $\Delta_{K,c}$ and $D_{K,c}$ be the piecewise affine maps and developing maps associated to $(K,c)$. 
The real affine map induced by $d$ defines a homeomorphism $\bar d$ between $\Xt_J$ an $\Xt_I$.
It is not difficult to see that there exists a homography $f$ (in fact a translation or a reflexion) such that $D_{J,c}=f\circ D_{I,c}\circ \bar d$. Consequently, $X_{J,c}$ and $X_{I,c}$ are isomorphic.
Moreover, for $t\neq 0$, if $c=1$ then $\mathbf h_X^t$ acts freely  on the needles of $X_{I,c}$, if $c=2$, so does  $\mathbf p_X^t$. Hence, the isomorphism class of $X_{I,c}$ belongs to $\SpProj$ and the map $\Psi$ is well defined.

 Let $(U_i)_{i\in I}$ be the sequence of the components of $\R\smallsetminus I$ (indexed by their minimum). Since for any  $p\in \Z$ and any $q<r\in \N^2$ no homography sends $(p\frac {c\pi}2, (p+q)\frac {c\pi}2)$ on $(p\frac {c\pi}2, (p+r)\frac {c\pi}2)$, the $D_\infty$-orbit of the  sequence $(\Delta_{I,c}(U_i))_{i\in I}$ is a projective invariant of $X_{I,c}$. Hence, $\Psi$ is injective.
\hip

Reciprocally, let $Y\in \SpProj$, 
$D$ be a developing map of $Y$ and $\roic$ be the associated holonomy homomorphism.  Let $\zeta\in \mrm{Aut}_0(Y)$ whose wandering set contains the needles and  $f=\roic(\zeta)$.

Let $N$ be a needle of $Y$. Since $f(D(N))=D(\zeta (N))=D(N)$ and $f(x)\neq x$ for any $x\in D(N)$, $D(N)$ is an interval delimited by two consecutive fixed points of $f$.  If $\xi$ is an automorphism fixing $N$ but no points in $N$ then $\roic(\xi)$ has the same fixed points as $f$,  therefore $\roic(\xi)$ and $f$ belong to the same $1$-dimensional hyperbolic or parabolic subgroup $L$. It implies also that  $\xi$ and $\zeta$  have the same fixed points. Let $c=1$ if $L$ is hyperbolic  and  $c=2$ if it is parabolic.

According to \Cref{p.defSL}, there exists $I\in \mathcal E$ and a homeomorphism $\varphi: \Xt_I\rightarrow Y$. We can choose $I\in \mathcal E$ such that for any two consecutive elements $i$ and $j$ in $I$, $|i-j|-1$ is equal to the number of fixed points of $\zeta$ in $\varphi\circ p_I((i,j))$. Note that this condition  defines a unique $D_\infty$-orbit in $\mathcal E$ and depends only on the isomorphism class of $Y$. 

We  choose $D$ such that $L=H$ or $P$ i.e. such that  the set of $L$-fixed points is  $\frac{c\pi}2\Z$. Let $\Delta:\R\rightarrow \wP\cup\{\infty\}$ be the continuous map defined on $\R\smallsetminus I$ by $\Delta=D\circ \varphi\circ p_I$. 
For any $i\in I$, $\Delta(i-1)=\Delta(i+1)$ and $|\Delta(i)-\Delta(i+1)|=\frac{c\pi}2$. It follows that $\Delta$ is alternatively increasing and decreasing on $\R\smallsetminus I$.
Moreover, according to \Cref{r.homagogo},  we can choose $\varphi$ such that $\Delta$ is piecewise affine with slope $\pm \frac{c\pi}2$.  After a possible left composition by a homography stabilizing $\frac{c\pi}2\Z$, we can also assume that $\Delta(0)=0$ and $\Delta'(\frac 12)>0$. It implies that $Y$ is isomorphic to $X_{I,c}$ and concludes the proof.
\end{proof}
\begin{proof}[Proof of \Cref{t.classproj}]
According to \Cref{p.admiss}, if $X$ has needles and is useful then $X\in \SpProj$ and there exists an automorphism that acts by translation on the set of needles. Thus, by \Cref{p.bij}, $X$ is isomorphic to some $X_{I,c}$ and by \Cref{p.autgroup}, $\mathrm{Stab}(I)$ contains a non trivial translation. 

If $X$ is Hausdorff, it is isomorphic to an interval of $\wP$ that is either $\wP$ or delimited by two consecutive fixed points of a hyperbolic or parabolic homography.
%
\end{proof}
\subsection{Classification of needle moving projective $\Z^2$-action}\label{ss.needleproj}
\subsubsection{free or non-faithful projective actions}\label{sss.free}
Clearly, if $\rho:\Z^2 \curvearrowright X$ is a needle moving projective action that is free or non-faithful then $X$ must be Hausdorff that is isomorphic to an interval of $\wP$ and the action must preserve the orientation.
\begin{prop}\label{kuikui3}
Let $X$ be a projective needled line. If $\rho:\Z^2 \curvearrowright X$ is a free projective action, then it is conjugated to one of the following projective actions:
\begin{enumerate}
\item The elliptic action $\rho_e^{a,b}:\Z^2 \curvearrowright \wP$ defined by $(m,n)\cdot x=x+ma+nb$, 
\item the hyperbolic action $\rho_h^{a,b}:\Z^2\curvearrowright (0,\frac \pi2)$ defined by $(m,n)\cdot x=h^{am+nb}(x)$;
\item The parabolic action $ \rho_p^{1,c}:\Z^2\curvearrowright (0,\pi)$ defined by $(m,n)\cdot x=p^{m+cn}(x)$.
\end{enumerate}
with $(a,b,c)\in \R^3$ such that $\frac ab\not\in \Q$ and $c\notin \Q$.

Furthermore, for $f\in \{e,h,p\}$,  $\rho_f^{a,b}$ 
is isomorphic to $\rho_f^{a',b'}$ 
if and only $(a',b')$ 
is in the $\mrm{GL}(2,\Z)$ orbit of $(a,b)$.
\end{prop}
This result is folkloric and contains results from \cite{Kuikui}, we give a proof for sake of completeness.
\begin{proof}
Since the action is free, $X$ must be Hausdorff and therefore isomorphic to an interval of $\wP$. Moreover, the direction of the action, as defined in \Cref{s.addend} must be irrational.   Since $\Z^2$ is abelian the image of $\rho$ is contained in a preimage of a one parameter subgroup of $\mrm {PGL}(2,\R)$. We split the study according to the type of this subgroup.

If it is elliptic, there is a unique conjugate of $\rho$ such that $(m,n)\cdot x=x+am+nb$ with $a>0$. Its direction is given by $(a,b)$ therefore $a/b\not\in \Q$. 

If it is hyperbolic, we can assume that  $(m,n)\cdot x=h^{am+bn}(x)+m\alpha +n\beta$ with $(a,b)\in \R^2$ and $\alpha,\beta\in \Z^2$. The direction of the action being irrational, $(\alpha,\beta)=(0,0)$ and $X$ is an interval delimited by two consecutive fixed points of $H$. 
There is a unique conjugate of $\rho$ such that $X=(0,\frac \pi2)$ and $a>0$.  The direction of the action is given  by $(a,b)$ therefore $a/b\not\in \Q$. 

In the parabolic case, the same arguments show that we can assume that $(m,n)\cdot x=p^{dm+cn}(x)$ with $d/c\not\in \Q$ and that $X=(0,\pi)$. There is unique conjugate of $\rho$ such that $d=1$ (the normalizer of $P$ contains $H$). 
\end{proof}
\begin{prop}\label{p.infidele}
The class of isomorphism of non-faithful needle moving projective $\Z^2$-action are parameterized by the conjugacy classes  in $\widetilde{PGL}(2,\R)$ of elements $g\neq \mrm{id}\in \widetilde{PSL}(2,\R)$.

Moreover, two isomorphic non-faithful needle moving projective action are conjugated if and only if they have the same kernel. 
\end{prop}
\begin{proof}
Since the kernel of $\rho$ is non trivial, $X$ has no needles and is therefore an interval of $\wP$. According to \Cref{l_admissible_characterisation}, $\rho$ is orientation preserving, therefore its image is torsion free. It follows that $K=\ker (\rho)$ and $G=\rho(\Z^2)$ are cyclic, therefore $K$ is primitive. Let $(\tk, \tt e)$ be a basis of $\Z^2$ such that  $\tk\in K$. Since $g=\rho(\tt e)$ is conjugated to its inverse, It follows from \Cref{f.uniqint} that the conjugacy class of $\rho$ is determined by $K$ and the conjugacy class of $g$.
\begin{fact}\label{f.uniqint}
Let $g\in \widetilde{\mrm{PSL}(2,\R)}$. If $g\neq \mrm{Id}$, then there exist an interval $I\subset \wP$ such that $g(I)=I$ and the restriction of $g$ to $I$ has no fixed points.

Moreover, if  $J$ is another such interval, then there exists $f\in \widetilde{\mrm{PGL}(2,\R)}$ such that $f(I)=J$ and $f\circ g\circ f\ms=g$.
\end{fact}
Since $GL(2,\Z)$ acts transitively on primitive subgroups of $\Z^2$, two non faithful actions  are isomorphic if  and only if their images are generated by conjugated elements.
\end{proof}

\subsubsection{Non-free and faithful actions}
For $\ell\geq 1$, let $D_\ell=\Z/\ell\Z\rtimes\{\pm 1\}$ be the dihedral group of order $2\ell$,
acting on $\Z/\ell\Z$ by $(m,\epsilon)\cdot k=\epsilon k+m$. The group $G_\ell=\{\pm 1\}\times D_\ell$
acts on
\[
\Sigma_\ell=\R_{\geq 0}\times\{\pm 1\}^{\Z/\ell\Z}\times\R/\Z
\]
by
\[
(\iota,\sigma)\cdot(\lambda,\nu,\bar s)
=\bigl(\lambda,\ \iota\,\epsilon_\lambda\,(\nu\circ\sigma^{-1}),\ \iota\epsilon\,\bar s\bigr),
\]
where $\sigma=(m,\epsilon)\in D_\ell$, and $\epsilon_\lambda=\epsilon$ if $\lambda>0$, while
$\epsilon_0=1$.

It also acts on $\mrm{GL}(2,\Z)$ by 
$$(\iota,(m,\epsilon))\cdot g= g\begin{pmatrix}\iota&0\\0&\epsilon\end{pmatrix}.$$

The goal of this section is to prove the following: 
\begin{theo}\label{c.class}
Let $\mathcal A$ and $\mathcal A_0$ be respectively the sets of isomorphism and conjugacy classes of needle moving non-free faithful $\Z^2$-actions. 
There exist canonical bijections
$$
\begin{aligned}
\mathcal I_0&: \mathcal A_0\rightarrow \bigsqcup_{\ell\geq 1} (\Sigma_\ell\times \mrm{GL}(2,\Z))/G_\ell  \quad  \text {and}\\
\mathcal I&: \mathcal A\rightarrow \bigsqcup_{\ell\geq 1} \Sigma_\ell/G_\ell .
\end{aligned}
$$
\end{theo} 

Denote    by $\Sp$ the set $\{((\nu_i),\ell)\in \{-1,1\}^\Z\times \N_{>0}\,;\, \nu_{i+\ell}=\nu_i\}$. Note that $\Z$ acts naturally on it by translation on the indices. An element of $\Sp/\Z$ is therefore a $\ell$-tuple with a cyclic order, what is sometimes called a "necklace". Hence, $\bigsqcup_{\ell\geq 1}\{\pm 1\}^{\Z/\ell\Z}/\Z/\ell\Z\simeq\Sp/\Z$. We will denote by $[\nu_1,\dots,\nu_\ell]$ or $((\nu_i),\ell)\mod \Z$ the class of $((\nu_i),\ell)\in \Sp$.

In order to define the maps in \Cref{c.class}, we begin by marking the actions and classifying the  marked actions.
Let $\rho$ be  needle moving projective action on a needle line $Y$ that is faithful and non-free. According to \Cref{l_admissible_characterisation} and \Cref{p.admiss}, the elements of $\Z^2$ fixing a point form a primitive cyclic subgroup of $\Z^2$, that we denote $K$. Note that when $Y$ is Hausdorff it implies that $Y=\wP$. We choose a generator $\tk$ of $K$ and of a generator $\bar \tr$ of $\Z^2/K$, we call such a choice a \emph{marking} of $\rho$. Note that a needle moving action has four markings.

We say that two marked actions $(\rho, (\tk,\bar\tr))$ and $(\rho', (\tk',\bar\tr'))$  are isomorphic if there exists an isomorphism between $\rho$ and $\rho'$ sending the pair  $(\tk,\bar \tr)$ on $(\tk',\bar\tr')$. Note that conjugacy preserves markings.

%
Let $(\rho,(\tk,\bar \tr))$ be a marked needle moving projective action on $Y$. Let  $D$ and $\roic$ be a developing map of $Y$ and its holonomy homomorphism.
Let $\tr \in  \bar \tr\subset \Z^2$ and let $F\subset Y$ be the set of $\tk$-fixed points. We choose a $\Z$-indexation of $F=\{v_i,i\in \Z\}$ respecting the topological orders on $F$ and such that the integer $\ell$ such that  $\tr(v_i)=v_{i+\ell}$ is positive. Note that such an indexation is uniquely determined by the choice of $v_0$.


The first two coefficients of $\mathcal I_0(\rho)$ are defined by the following considerations:
\begin{enumerate}
\item  Note that for any $v\in F$, the Lyapunov exponent of $\tk$ at $v$ is equal to the one of $\roic(\tk)$ at $D(v)$. Since $\roic(\tk)$ is conjugated to an element of $H$ or $P$, the absolute value of the Lyapunov exponent does not depend on the choice of $v$.
\\
We call this number the Lyapunov coefficient of $\rho$ and denote  $\lambda$.
\item We define $(\nu_i)_{i\in\Z}\in \{\pm1\}^\Z$ by $\nu_i=1$ if $v_i$ is left attracting\footnote{ie if any point in $(v_{i-1},v_i)$ is $\tk$-attracted by $v_i$}. We call it the \emph{germ-sequence} of $(\rho,(\tk,\tr))$.  Since $\tr$ and $\tk$ commutes, $\nu_i=\nu_{i+\ell}$. The pair $((\nu_i),\ell)\in \Sp$ depends on the chosen indexation but its class modulo $\Z$ does not. However, it depends on the choice of the marking.

\end{enumerate}

To define the last two coefficients of $\mathcal I_0(\rho)$ we need to precise things further. 
\begin{lem}\label{l.kibouge}
Let $(\rho$, $(\tk,\bar \tr))$ be a marked action on a needled line $Y$ and let $\tr\in \bar \tr$. There exists 
$(I,c)\in (\mathcal E\cup \emptyset) \times \{1,2\}$ 
and a isomorphism between $Y$ and $X_{I,c}=X$  that conjugates $\rho$  to the  action $\rho'$ given by  
$$\rho'(\tk,\tr)=(\mathbf f^t_X, T^n_X\circ \mathbf f_X^{st})$$
with $(t,s)\in \R^*\times\R$, $n \in \Z_{>0}$ and 
\begin{itemize}
\item 
either $(c,f)=(1,h)$ and $n$ even;  
\item or $(c,f)=(2,p)$, $|t|=1$\footnote{$1$ can be replace by any given positive value} and $k=\# I\cap [0,n)$ is even.
\end{itemize}
Moreover, $c$, $n$, |t|, $s\mod \Z$ and the class of $I$ modulo translation are conjugacy invariants and do not depend on the choice of $\tr$.
 
\end{lem}
\begin{proof}[Proof of \Cref{l.kibouge}] 
Assume first that $Y$ has needles, then, according to \Cref{p.bij}, there exists $(I,c)$ such that $Y$ is isomorphic to $X_{I,c}=X$. We choose such an isomorphism and denote by  $\rho'$ the conjugated action. Possibly replacing $I$ by another element of $[I]$, we can assume that $\tr\cdot p_I(1)=p_I(n)$ with $n>0$.
Necessarily, see \Cref{p.autgroup},

\begin{itemize}
\item$\rho'(\tk)=\mathbf f^t_X$ for some $t\neq 0$, with $(c,f)=(1,h)$ or $(2,p)$, since $\rho'(\tk)\in \mathrm{Aut}_0(X)$ and acts freely on the needles.
\item $\rho'(\tr)=T_X^n\circ \zeta$, with $\zeta\in \mathrm{Aut}_0(X)$ and $n>0$.
\end{itemize}

In the hyperbolic case, i.e. $c=1$,  $\zeta=\mathbf h_X^u$ for some $u\in \R$ and there exists $s$ such that $u=st$. Since $\tk$ and $\tr$ commutes,  $n$ has to be even. 

In the parabolic case, i.e. $c=2$, a priori $\zeta=\mathbf h_X^u\circ \mathbf p_X^s$. From \Cref{f.rel}, 
$$\mathbf p_X^t\circ (T_X^n\circ\mathbf p_X^s\circ \mathbf h_X^u)=T_X^n \circ \mathbf p_X^s\circ \mathbf p_X^{(-1)^k\,t}\circ\mathbf h_X^u=(T_X^n \circ \mathbf p_X^s\circ \mathbf h_X^u)\circ \mathbf p_X^{e^{2u}(-1)^k\,t}.$$
Thus, since $\rho'(\tk)$ and $\rho'(\tr)$ commute, $k$ is even and $u=0$. 
Moreover,  $\mathbf h_X^{-\frac12\log t}\circ \mathbf p_X^t\circ \mathbf h_X^{\frac 12\log t}=\mathbf p_X^{1}$, therefore $\rho'$ is conjugated
to the action $\rho''$ defined by $\rho''(\tk)=\mathbf p_X^1$ and $\rho''(\tr)=T_X^n\circ \mathbf p_X^s$.

 Assume now that $X$ has no needles, it is then isomorphic to an interval of $\wP$. The orbit by $\rho(\tr)$ of the fixed points of $\rho(\tk)$ being infinite and pointwise fixed by $\rho(\tk)$, this interval must be equal to $\wP$. If $\rho(\tk)$ is hyperbolic (respectively parabolic) it is conjugated to an element $h^t\in H, t\neq 0$ (resp. $p^{\pm 1}\in P$). Since, $\rho(\tr)$ commutes with $\rho(\tk)$ and has no fixed points, adapting the above arguments shows that $\rho(\tr)$ is conjugated to $T^n\circ h^{st}$ or $T^n\circ p^{\pm s}$, where $T(x)=x+\pi$, has wanted (cf. \Cref{n.couic}).

Note that if $\tr'$ is in $\bar r$ then there exists $m\in \Z$ such that $\tr'=\tr+m\tk$ and therefore $\rho'(\tr')=T^n_X\circ f_X^{(s+m)t}$. Hence, the class of $s$ modulo $\Z$ is independent of the choice of $\tr\in \bar \tr$.

 Let $\Phi_{J,I}:X_{J,d}\rightarrow X_{I,c}$ be an isomorphism. According to \Cref{p.bij}, $d=c$ and  $J\in [I]$. We denote by $\roic$ and $\roic'$ the holonomy homomorphisms of $X=X_{I,c}$ and $X'=X_{J,c}$. We denote by $\rho''$ the action on $X'$ conjugated to $\rho'$ by $\Phi_{J,I}$.
  By uniqueness of the developing map, there exists a homography $g$ such that $D_{J,c}=g\circ D_{I,c}\circ \Phi_{J,I}$, therefore, for any $\psi\in \mrm{Aut}(X_{I,c})$, $\roic'(\Phi_{J,I}\ms\circ \psi \circ \Phi_{J,I})=g\ms\circ \roic(\psi)\circ g$. 
It implies that there exists $\iota\in \{\pm 1\}$ and $r\neq 0$ such that
$$\rho'(\tk)=\Phi_{J,I}\ms\circ \mathbf f_X^t \circ \Phi_{J,I}=\mathbf f_{X'}^{rt}\quad \text { and } \quad \rho'(\tr)=\Phi_{J,I}\ms\circ (T_X^n\circ \mathbf f_X^{st})  \circ \Phi_{J,I}=T_{X'}^{\iota n}\circ \mathbf f_{X'}^{srt},\qquad (\star)$$ 
where $f\in \{h,p\}$ equal to $h$ if $c=1$ and to $p$ otherwise. Note that $r=\pm 1$ when $c=1$.
The action on $\rho''$ has the wanted form if $\iota=1$, i.e. if $J$ is a translated of $I$, and if $c=2$ implies $|rt|=1$. It proves the last assertion.
\end{proof}
\begin{defi}\label{f.adjust}
\begin{itemize}
\item The number denoted $s$ in \Cref{l.kibouge}'s statement is called the twist coefficient of the basis $(\tk,\tr)$.
\item The unique basis $(\tk,\tr)$ such that $s\in [0,1)$ is called the \emph{adjusted basis} of the marked action $(\rho, (\tk,\bar \tr))$.
\item The class modulo $\Z$ of $s$ is called the \emph{twist coefficient} of the marked action.
\end{itemize}
\end{defi}
\begin{rema}\label{r.ccc}
The Lyapunov exponents of the fixed points of $h^t$ are $\pm t$ and the Lyapunov exponents of the fixed points of $p^t$ are all equal to $0$. In particular, $\tk$ is hyperbolic  if and only if its Lyapunov exponents are non vanishing. Moreover,  $p^t, t> 0,$ is conjugated by an orientation preserving homography to $p^1$. Hence, $t$ and $\nu_i$ determine the germ of $\tk$ at the fixed point $v_i$. 

Note also that when  $\tk$ is hyperbolic (resp. parabolic), two consecutive $\tk$-fixed points $v_i$ and $v_{i+1}$ are separated by a needle (resp. an interval) if and only if $\nu_i=\nu_{i+1}$.
\end{rema}

%
\begin{prop}\label{p.izero}
Let $\mathcal A^*$ be the set of isomorphism classes of marked $\Z^2$-action on needled lines and $\mathcal A^*_0$ be the set of their conjugacy classes. 

There exists canonical bijective maps
$$
\begin{aligned}
\mathcal I_0^*&: \mathcal A^{*}_0 \rightarrow \R_{\geq 0}\times \Sp/\Z\times \R/\Z \times \mrm{GL}(2,\Z),\quad  \text {and}\\
 \mathcal I^*&: \mathcal A^{*} \rightarrow \R_{\geq 0}\times \Sp/\Z\times \R/\Z.
\end{aligned}
$$
\end{prop}
\begin{proof}[Proof of \Cref{p.izero}]
To a marked action $(\rho,(\tk,\bar \tr))$ we associate $(\lambda,[\nu_1,\dots,\nu_\ell], \bar s, g)$ respectively  its Lyapunov coefficient, its germ-sequence $(\nu_i)$ modulo $\Z$, its twist coefficient modulo $\Z$ and the element of $\mrm{GL}(2,\Z)$ sending the canonical basis on the adjusted basis of $(\rho,(\tk,\bar \tr))$.
It follows from the above discussion, including \Cref{l.kibouge} that this map is constant on conjugacy classes, defining~$\mathcal I_0^*$.

Let $\delta=(\lambda,[\nu_1,\dots,\nu_\ell], \bar s, g)\in   \R_{\geq 0}\times \Sp/\Z\times \R/\Z \times \mrm{GL}(2,\Z)$. In order to find a preimage to $\delta$, we gather the following ingredients:
\begin{itemize}
\item
 $(\nu_i)$ in  $[\nu_1,\dots,\nu_\ell]$ and $s\in [0,1)\cap \bar s$.
%
\item  $c$ equal to $1$ if $\lambda>0$ and to $2$ otherwise. 
\item $N_c=\{1\leq i\leq \ell, \nu_i=(-1)^{c+1} \nu_{i+1}\}$  and $k_c(i)=\#(N_c\cap [1,i])$. 
\item  $n_c=\ell+k_c(\ell)$, note that $n_1$ and $k_2$ are even. 
\item  $(\tk,\tr)=(g(0,1),g(1,0))$ and $\bar \tr =\tr \mod \tk$. 
\end{itemize}

There exists a unique $I\in \mathcal E\cup \emptyset$ that is $n_c$-periodic and such that $I\cap [1,n_c]=\{i+k_c(i), i\in N_c\}$. 
Using \Cref{n.couic} with $X=X_{I,c}$, we define a needle moving $\Z^2$-action $\rho_\delta$ on $X_{I,c}$ by 
$$
\rho_\delta(\tk,\tr)= (\mathbf f_X^{\nu_1 t}, T^{n}_X\circ \mathbf f_X^{s\nu_1 t}),
$$
with $(c,f)=(1,h)$ or $(2,p)$ and $(c,t)=(1,\lambda)$ or $(2,1)$.
It follows from \Cref{r.ccc} that $\mathcal I_0^*(\rho_\delta,(\tk,\bar\tr))=(\lambda,[\nu_1,\dots,\nu_\ell],\bar s,g)=\delta$. Thus $\mathcal I_0^*$ is surjective.

Let $(\rho, (\tk,\bar \tr))\in \mathcal I_0^*{}\ms (\delta)$ and let $(\tk,\tr)$ be its adjusted basis. According to \Cref{l.kibouge}, there exists $\rho':\Z^2\curvearrowright X_{J,d}=Y$ conjugated to $\rho$ defined by 
$$
\rho'(\tk,\tr)= (\mathbf f_Y^{t'}, T^m_Y\circ \mathbf f_Y^{s't'}),
$$
with $(c,f)=(1,h)$ or $(2,p)$, $m>0$, of course $s'=s$ and $d=c$.
Since $J$ is defined up to translation we can assume that $1\not\in J$ and index the fixed points of $\tk$ starting from $p_J(1)$. We can further assume that the germ-sequence obtained is the one used  to construct $\rho_\delta$.  It follows from \Cref{r.ccc} that we can recover $J$ from the associated germ-sequence. Hence, $J=I$ and $m=n$. Noting that $p_J(1)$ is left attractive for $\mathbf f_Y^t$ if and only if $t>0$, we see that $(\lambda,t')=(\lambda,\nu_1\lambda)$ or $(0,\nu_1)$. It proves that $\rho$ is conjugated to $\rho_\delta$ and therefore $\mathcal I_0^*$ is injective.
\hip
The action of $\mrm{GL}(2,\Z)$ on the set of marked actions reads $g\cdot(\rho,(\tk,\bar \tr))=(\rho_g=\rho\circ g\ms, (g(\tk), \overline{g(\tr)}))$.  The adjusted basis to  $g\cdot(\rho,(\tk,\bar \tr))$ is therefore the image by $g$ of the adjusted basis of $(\rho,(\tk,\bar \tr))$. Let $p: \R_{\geq 0}\times \Sp/\Z\times \R/\Z \times \mrm{GL}(2,\Z)\rightarrow \R_{\geq 0}\times \Sp/\Z\times \R/\Z$ be the projection. Clearly, $p\circ \mathcal I_0^*$ is constant on the $\mrm{GL}(2,\Z)$-orbits. Consequently, $p\circ \mathcal I_0^*$ induces a bijective map $\mathcal I^*:\mathcal A^*\rightarrow \R_{\geq 0}\times \Sp/\Z\times \R/\Z$.
\end{proof}
\begin{proof}[Proof of \Cref{c.class}] The theorem is an immediate consequence of \Cref{p.izero}   and the following observation. 
  For any $(\iota,\epsilon)\in \{\pm 1\}^2$ and any marked action $(\rho,(\tk, \bar \tr))$, if 
  $$\begin{aligned} 
  \mathcal I_0^*(\rho,(\tk, \bar \tr))&=(\lambda,[ \nu_1, \dots ,\nu_{\ell}],\bar s, (\tk,\tr)),\quad\text{then}\\
 \mathcal I_0^*(\rho,(\iota\tk, \epsilon\bar \tr))&=(\lambda,[\epsilon_\lambda\iota\, \nu_{\epsilon}, \dots ,\epsilon_\lambda\iota\,\nu_{\epsilon \ell}],\iota\epsilon \bar s, (\iota \tk,\epsilon\tr)),
\end{aligned} 
 $$ 
where $\epsilon_\lambda=\epsilon$ if $\lambda>0$, while
$\epsilon_0=1$. It defines an action of $\{\pm 1\}^2$ on  
$ \R_{\geq 0}\times \Sp/\Z\times \R/\Z$. Since $\Sp/\Z$ is in bijection with $\bigsqcup_{\ell\geq 1}\{\pm 1\}^{\Z/\ell\Z}/\Z/\ell\Z$, there exists a  bijection between $ (\R_{\geq 0}\times \Sp/\Z\times \R/\Z)/\{\pm 1\}$ and  $\bigsqcup_{\ell\geq 1}(\R_{\geq 0}\times \{\pm 1\}^{\Z/\ell\Z}\times \R/\Z)/G_\ell$, where $G_\ell=\{\pm 1\}\times D_\ell$ acts on $\R_{\geq 0}\times \{\pm 1\}^{\Z/\ell\Z}\times \R/\Z$ as indicated in the statement of the theorem.
\end{proof}

\subsection{Projective needle moving actions of the Klein bottle group}

In this section, $\Gamma$ denotes the Klein bottle group.
We denote by $\mrm{Out}(\Gamma)$, the quotient of its group of automorphism by its group of inner automorphism. It is well known, and easy to prove, that it is isomorphic to $(\Z/2\Z)^2$. It is generated by the automorphisms that we will denote $\alpha$ and $\beta$ defined by $\alpha(\tb)=\beta(\tb)=\tb$ and $\alpha(\ta)=\ta\ms$ and $\beta(\ta)=\ta\tb$, where $(\ta,\tb)$ is a basis of $\Gamma$, ie $\Gamma=\langle\ta,\tb\,| \ta\tb=\tb\ms\ta\rangle$. 

If $\rho$ is an action of $\Gamma$ and $g$ is an inner automorphism, then the action $\rho\circ g\ms$ is conjugated to $\rho$. Consequently, the set of isomorphism class of a family of $\Gamma$-actions is the quotient of the set of their conjugacy classes by the action of $\mrm{Out}(\Gamma)$. 

Recall, that a needle moving $\Gamma$-action $\rho$ is called vertical if $\rho(\tb)$ has fixed points.
\subsubsection{Non faithful case}
If $\rho:\Gamma\curvearrowright X$ is a non faithful needle moving projective action then $X$ is Hausdorff. \Cref{p.admiss} implies that $\ker \rho$ is  $\langle \tb\rangle$, the vertical case, or  $\langle \ta^2\rangle$, the horizontal case  (these are characteristic subgroups of $\Gamma$).
\begin{prop}\label{k.infidele}
The classes of isomorphism of non-faithful vertical (resp. horizontal) needle moving projective $\Gamma$-action are parameterized by the conjugacy classes in $\widetilde{\mrm{PGL}(2,\R)}$ of elements $g\neq \mrm{id}\in \widetilde{\mrm{PSL}(2,\R)}$.

Moreover, two  non-faithful needle moving projective $\Gamma$-action are isomorphic if and only if they are conjugated.
\end{prop}
\begin{proof}
Let $\rho$ be non-faithful needle moving projective $\Gamma$-action. If $\rho$ is vertical, since $\ta$ fixes no points it is the restriction of an element $g$ in $\widetilde{\mrm{PSL}(2,\R)}$. By \Cref{f.uniqint}, the isomorphism class and conjugacy class of $\rho$ is then determined by the conjugacy class of $g$.

If $\rho$ is horizontal, then $\tb$ is the restriction of an element $g$ in $\widetilde{\mrm{PSL}(2,\R)}$ to an interval $I$ of $\wP$ and  any $\ta\tb^n$ is the restriction of an order two homography $\sigma$ preserving $I$ satisfying $\sigma\circ g \circ \sigma=g\ms$. The proposition  follows from the fact that such an element is unique up to conjugacy by the centralizer of $g$ (we leave the case by case study to the reader).
\end{proof}
\subsubsection{Vertical faithful case}
 We introduce $\Sp^-=\{((\nu_i),\ell)\in \{\pm 1\}^\Z\times \N_{>0}\,;\, \nu_{i+\ell}=-\nu_i\}\subset \Sp$. The group $\Z$ still acts by translation on the indices. We will denote $[\nu_1,\dots,\nu_{2\ell}]$ or $((\nu_i),\ell) \mod \Z$ the orbit of $((\nu_i),\ell)$.  
 We define an action of $\{\pm 1\}$ on $\R_{\geq 0}\times \Sp^-/\Z$ by $\eta\cdot (\lambda,[\nu_1,\dots ,\nu_{2\ell}])=(\lambda,[\eta_\lambda  \nu_{\eta}, \dots ,\eta_\lambda\nu_{\eta 2\ell}])$, where $\eta_\lambda=\eta$ if $\lambda>0$, while $\eta_0=1$.
 
\Cref{p.izero} has  the following corollary:
\begin{cor}\label{c.kleinvertical}
Let $\mathcal B^\text{ve}_0$ (respectively $\mathcal B^\text{ve}$) be the set of conjugacy classes (resp. isomorphism classes) of vertical faithful needle moving projective $\Gamma$-actions.

There exists bijections  $$\begin{aligned} \mathcal J_0^\mrm{ve}&:\mathcal B^\mrm{ve}_0\mathcal \rightarrow\ \R_{\geq 0}\times \Sp^-/\Z,\\
\mathcal J^\mrm{ve}&:\mathcal B^\mrm{ve}\mathcal \rightarrow\ (\R_{\geq 0}\times \Sp^-/\Z)/\{\pm 1\}\end{aligned}$$ where 
the $\{\pm 1\}$-action is the one defined above.
\end{cor}

\begin{proof} We fix a basis  $(\ta,\tb)$ of $\Gamma$. 
To any vertical $\Gamma$-action $\rho$, we associate the marked $\Gamma_0$-action $(\rho_0, (\tb,\bar \ta^2))$, where $\rho_0$ is the restriction of $\rho$ to $\Gamma_0$.


According to \Cref{l.kibouge}, we can assume that there exists $I,c,t,n_0,f,s$ such that $\rho(\ta^2)=T_X^{n_0}\circ \mathbf f_X^s$ and $\rho(\tb)=\mathbf f_X^t$, where $X=X_{I,c}$.
Let $n=\frac {n_0} 2$ and $j=\# I\cap [0,n)$. Clearly, there exists $\zeta\in \mrm{Aut}_0(X_{I,c})$ such that $\ta=T^n_X\circ \zeta$. The arguments used in the proof of \Cref{l.kibouge} show that  $\ta\tb=\tb\ms\ta$, if and only if  $\zeta=\mathbf f^v$ for some $v\in \R$ and either  $c=1$ and  $n$ is odd or  $c=2$ and $j$ is odd. Note that it implies that $s=0$ and that $(\tb,\ta^2)$ is the adjusted basis of $(\rho_0, (\tb,\bar \ta^2))$.

Let $(\nu_i)$ be a germ sequence of $\tb$. Since $\ta\tb\ta\ms=\tb\ms$, $\ta$ sends left-attractive points of $\tb$ on left-repulsive one, therefore there exists $\ell>0$ such that  $\nu_{i+\ell}=-\nu_i$. It follows from this discussion that $$\mathcal I_0^*(\rho_0, (\tb,\bar \ta^2))\in \R_{\geq 0}\times \Sp^-/\Z\times\{0\}\times\{(\tb,\ta^2)\}\simeq \R_{\geq 0}\times \Sp^-/\Z.$$

This process defines a map $\mathcal J_0^\mrm{ve}$ from $\mathcal B_0^\mrm{ve}$ to $\R_{\geq 0}\times \Sp^-/\Z.$ Furthermore, $\mathbf f_X^{\frac v2}\circ (T_X^n\circ \mathbf f_X^v)\circ \mathbf f_X^{-\frac v2}=T_X^{n}$, therefore the pair $(\rho(\ta),\rho(\tb))$  is conjugated to $(T_X^n,\mathbf f_X^t)$. Hence, two vertical $\Gamma$-actions inducing the same marked $\Gamma_0$-action are conjugated. Consequently, $\mathcal J_0^\mrm{ve}$ is injective.  The obvious adaptation of the beginning of the proof of \Cref{p.izero}, shows that it is surjective too.

Since inner automorphisms of $\Gamma$ act trivially on $\mathcal B_0^\mrm{ve}$, we consider the action of $\mrm{Out}(\Gamma)=\langle \alpha,\beta\rangle$. Since   $\beta\cdot\rho(\ta)=\rho(\beta\ms(\ta))=T_X^{n}\circ \mathbf f_X^{-t}$ is also conjugated to $T_X^n$, we see that $\beta$ acts trivially on $\mathcal B_0^\mrm{ve}$. On the other side, since $((\alpha\cdot \rho)_0, (\tb,\bar\ta^2))$ and $(\rho_0, (\tb,\bar \ta^{-2}))$ are isomorphic, $\mathcal J^\mrm{ve}_0(\alpha\cdot\rho)=(\lambda,[(-1)_\lambda\, \nu_{-1}, \dots ,(-1)_\lambda\nu_{-2\ell}\,])$.
\end{proof}
\subsubsection{Horizontal faithful case}
 We denote by $\Spp=\{((\nu_i),\ell,k,\epsilon)\in \{\pm 1\}^\Z\times \N_{>0}\times\Z\times\{\pm 1\}\,;\,  \nu_{i+\ell}=\nu_i, \nu_{-i+k}=\epsilon \nu_i\}$. We define an action of $\Z\times\{\pm 1\}^2$ on it by $(n,(\iota,\eta))\cdot ((\nu_i),\ell,k,\epsilon)=((\iota\nu_{i+n}),\ell,k+2n+\frac{1-\eta}2\ell,\epsilon)$.

 \begin{cor}\label{c.kleinhorizon}
 Let $\mathcal B^{\text{ho}}_0$ (respectively $\mathcal B^{\text{ho}}$) be the set of conjugacy classes (resp. isomorphism classes) of  horizontal faithful needle moving projective $\Gamma$-actions.

There exists injective maps $\mathcal J_0^{\mrm{ho}}:\mathcal B^{\mrm{ho}}_0\mathcal \rightarrow\ \R_{+}\times \Spp/\Z$ and $\mathcal J^{\mrm{ho}}:\mathcal B^{\mrm{ho}}\mathcal \rightarrow\ \R_{+}\times \Spp/(\Z\times\{\pm 1\}^2)$. 

Moreover, $(\lambda, ((\nu_i),\ell,k,\epsilon)\mod\Z)$ belongs to the image of $\mathcal J_0^{\mrm{ho}}$ if and only if 
\begin{itemize}
\item either $\lambda>0$ and $\epsilon=1$,
\item or $\lambda=0$, $\ell$ is even, $k$ is odd and $\epsilon=-1$.
\end{itemize}
\end{cor}
\begin{proof}
We fix a basis  $(\ta,\tb)$ of $\Gamma$. 
To any horizontal  $\Gamma$-action $\rho$, we associate the marked $\Gamma_0$-action $(\rho_0, ( \ta^2, \bar \tb))$, where $\rho_0$ is the restriction of $\rho$ to $\Gamma_0$. We prove first that $(\ta^2,\tb)$ is an adapted basis of this marked $\Gamma_0$-action. 

According to \Cref{l.kibouge}, we can assume that there exists $I,c,t\neq 0$, $n$ even, $s$ and $f\in\{p,h\}$ (if $f=p$, then $t=2$)  such that $$\rho(\tb)=T^{n}_X\circ \mathbf f_X^s \quad \text{and}\quad  \rho(\ta^2)=\mathbf f_X^t,$$
where $X=X_{I,c}$.
It follows from \Cref{r.truc}, that there exists $m\in \Z$, $v,w\in \R$  such that $\rho(\ta)=S_X^{m}\circ \mathbf h_X^v$, if $c=1$  or $\rho(\ta)=S_X^m\circ (\mathbf p_X^v\circ \mathbf h_X^w)$. However, in the latter case, since $\mathbf h_X^w$ and $S_X^m$ commute,  $\rho(\ta^2)\equiv h^{2w} \mod P$ (the parabolic subgroup) and $w=0$.

According to \Cref{f.rel}, $\rho(\ta)^2= 
\mathbf f_X^{2v}$ if $m$ is even and $(c,f)=(1,h)$ or if $\frac m2\in I$ and $(c,f)=(2,p)$ otherwise $\rho(\ta)^2=\mrm{id}\neq \rho(\ta^2)$.
Consequently, 
$$\rho(\ta\tb\ta\ms)=S_X^{m}\circ \mathbf f_X^v \circ (T_X^{n}\circ \mathbf f_X^s)\circ \mathbf f_X^{-v}\circ S_X^m=T_X^{-n}\circ \mathbf f_X^s$$ which is $\rho(\tb)\ms$ if and only if $s=0$. It implies that $(\ta^2,\tb)$ is an adjusted basis of our marked $\Gamma_0$-action.

Let $(\nu_i)$ be a germ-sequence of $\ta^2$ and $\ell$ be its period induced by $\tb$.
Since $\rho(\ta)$ acts by reflection on the sequence $(\nu_i)$, there exists $k\in \Z$ and $\epsilon\in \{\pm 1\}$ such that  $\rho(\ta)\cdot (\nu_i)=( \epsilon\, \nu_{-i+k})$. Since, $\rho(\ta)$ sends left attracting points of $\rho(\ta^2)$ on right attracting one, we have $\epsilon=1$ if $f=h$ and $\epsilon=-1$ if $f=p$. Moreover, in the parabolic case, since $m/2\in I$, $\rho(\ta)$ fixes a needle and permutes its end points, therefore $k$ is odd. The same proof shows that so does $\rho(\tb\ta)$, therefore  $\ell+k$ is odd too and $\ell$ is even.
Hence, abusing notations, we state:
$$\mathcal I_0^*(\rho_0, (\ta^2,\bar \tb))\in \R_{+}\times \Spp/\Z\times\{0\}\times\{(\ta^2,\tb)\}\simeq \R_{+}\times \Spp/\Z.$$

It  defines a map  $\mathcal J_0^{\mrm{ho}}$ from $\mathcal B_0^{\mrm{ho}}$ to $\R_{+}\times \Spp/\Z.$ 
Let $\rho'$ such that $\mathcal J_0^{\mrm{ho}}(\rho')=\mathcal J_0^{\mrm{ho}}(\rho)$. 
According to \Cref{p.izero}, we can assume that $\rho_0=\rho'_0$. 
The value of $k$ determines the value of $m$ modulo $2n$ and therefore  $\rho'(\ta)$ is conjugated to $\rho(\ta)$ by a power of $\rho(\tb)$. Consequently,  $\mathcal J_0^{\mrm{ho}}$ is injective.

Let $\delta=(\lambda,((\nu_i),\ell,k,\epsilon))\in \R_{+}\times\Spp$ with either $\lambda>0$, $k\in \{2,3\}$, $\epsilon=1$ or $\lambda=0$, $\ell$ even, $k=3$ and $\epsilon=-1$. 
Let $N=\{1\leq i\leq \ell, \nu_i=\epsilon \nu_{i+1}\}$  and $d(i)=\#(N\cap [1,i])$. Let $n=\ell+d(\ell)$, note that $n$ is even. Let  $m=2$ if $k=2$ and $m=4$ if $k=3$.

There exists a unique $I\in \mathcal E$ (possibly empty) that is $n$-periodic and such that $I\cap [1,n]=\{i+d(i), i\in N\}$, note that $1\not\in I$ and $2\in I$ when $k=3$  and that $I$ is invariant by $i\mapsto -i+m$. 
Using \Cref{n.couic}, we define a needle moving  $\Gamma$-action $\rho"$ on $X=X_{I,c}$ by 
$$
\rho"(\tb,\ta)=
(T^{n}_X,S_X^m\circ \mathbf f_X^{\nu_1 t}), 
$$
with $(c,f)=(1,h)$ and $t=\frac\lambda 2$ when $\lambda >0$ and $(c,f)=(2,p)$ and $t=1$ when $\lambda =0$.
A direct computation shows that $\rho_\delta$ is indeed a preimage of $\delta$, proving surjectivity. 

Let $\alpha$ and $\beta$ be the usual generators of $\mrm{Out}(\Gamma)$. If  $((\nu_i),\ell,k,\epsilon)$ describes the germ-sequence of an action $\rho$, then the class of the germ-sequence of  $\alpha\cdot \rho$ is associated to $((-\nu_i),\ell,k,\epsilon)\mod \Z)$ and $\beta\cdot\rho$ to $((\nu_i),\ell,k+\ell,\epsilon)$.
\end{proof}
\subsection{Proof of \Cref{surjectif} \Cref{elabett}}\label{s.proof}
Let $\Gamma$ be the Klein bottle group (the case $\Gamma=\Z^2$ can be readily deduced from this one). Consider a needle-moving  action $\rho:\Gamma\curvearrowright X$ on a needled line~$X$. 

Assume first that $X$ has no needle. According to \Cref{l_admissible_characterisation}, there exists $\tr\in\{\ta^2,\tb\}$ that acts without fixed points on $X$. Let $Y$ be a line and  $\Gamma\curvearrowright Y$ be a needle-moving  action such that $\tr$ acts trivially on $Y$. The directions of these actions are different, therefore they are  product-coupled. We conclude with \Cref{t.toto2}.

Assume now that $X$ has needles. Let $\cX=(X_i)_{i \in \ZZ}$ be a partition of $X$ such that $(X,\cX)$ is a partitioned needled line, and such that the sets $X_{2i}$ are the needles of $X$. It is clearly $\Gamma$-invariant.
There exists $\tk,\tr \in \{\ta^2,\tb\}$ such that $\tk\cdot X_i=X_i$ and $\tr\cdot X_i=X_{i+c}$, with $c\neq 0$ even.
Let $(\nu_i)\in \{\pm 1\}^\Z$ defined by $\nu_i=1$ if the needle $X_{2i}$ is $\tk$-attracted, $\nu_i=-1$ otherwise. This sequence is $\frac c2$-periodic.

If $\tr=\ta^2$, then $\ta$ also acts by translation on the set of needles, sending $X_{2i}$ on $X_{2i+\frac c2}$. Since $\tb=\tk$, we have $\ta\tk\ta\ms=\tk\ms$, so $\nu_{i+\frac c4}=-\nu_i$ and $((\nu_i),\frac c4)\in \Sp^-$. 

If $\tk=\ta^2$, then $\ta$ acts by symmetry on the set of needles, ie there exists $p\in \Z$ such that $\ta\cdot X_{2i}=X_{-2i+2p}$. The action of $\ta$ on $X$ commutes with the one of $\tk=\ta^2$, therefore $\nu_{-i+p}=\nu_i$ and $((\nu_i),\frac c2,p,1)\in \Spp$.

Let $\rho'$ be a  $\Gamma$-action on a projective needle line $Y$ such that $\mathcal J_0^{\mrm{ve}}(\rho')=(1,((\nu_i),\frac c4)\mod \Z)$ (resp $\mathcal J_0^{\mrm{ho}}(\rho')=(1,((\nu_i),\frac c2,p)\mod \Z)$) if $\rho$ is vertical (resp. horizontal). Let $\cY=(Y_i)_{i \in \ZZ}$ be the partition of $Y$ such that the sets $Y_{2i}$ are the singletons whose element is $\tk$-fixed, indexed so that $\nu_i=1$ if and only if $Y_{2i}$ is attractive. Clearly,  $(Y,\cY)$ is a partitioned needled line and the actions $\Gamma\curvearrowright (X,\cX)$ and $\Gamma\curvearrowright (Y,\cY)$ are nonproduct coupled.
\begin{rema}\label{r.nombrefc}
Let $(\ff,\gg)$ be the pair of transverse foliations whose holonomy actions are $\Gamma\curvearrowright X,Y$ from the proof above. The number of compact leaves of $\gg$ is equal to the number of Reeb components of $\ff$ which is the minimum possible value.
\end{rema}
\subsection{Simplest transverse foliations} 
\begin{prop}\label{p.kk}
Let $\ff$ be a foliation without Reeb component on a closed surface $M$. Let $X$ be its needled line. There exists a foliation $\gg$ with closed leaves that is  transverse to~$\ff$. 

Let $(\ta,\tb)$ be a basis on $\Gamma=\pi_1(M)$. If $\tr\in \{\ta,\tb\}$ is such that $\tr^2$ does not fix any points of $X$, then it is possible to choose $\gg$ such that $\tr^2$ acts trivially on the needled line of $\gg$.
\end{prop}
\begin{proof} 
It is well known that if $\ff$ is a foliation without Reeb component then there exists a simple loop $\gamma$ transverse to $\ff$ intersecting every leaf, a "complete transversal", see \cite{HH}. Cutting $M$ along $\gamma$ gives a surface with boundary $N$ that is either homeomorphic to a cylinder, a Möbius band or two Möbius bands. Each leaf of the foliation induced by $\ff$ on $N$  is a segment whose end points are in the boundary. It follows, see \cite[Lemma 4.2.5]{HH}, that it is equivalent to the natural fibration on $N$ by segments. The vertical foliations (by circles) of the cylinder or the Möbius band give the wanted foliation. 

If $M$ is torus (or if $\ff$ is a horizontal foliation on the Klein bottle) then $\ff$ can be seen as the (classical) suspension of a diffeomorphism $f$ of the circle. Otherwise said, $\ff$ is equivalent to the horizontal foliation of the quotient space $\R\times S^1/(x,y)\sim (x+1,f(y))$. The paths $t\mapsto (pt,qt)$, with $p$, $q$ integers such that $p\neq 0$ and $p\wedge q=1$ provide complete transversals in any primitive homotopy class.

Assume now that $M$ is a Klein bottle. Let $(\ta,\tb)$ be a basis of $\Gamma$. We can assume that $\gamma$ is two-sided. Since $\gamma$ is a simple loop, according to \cite{Lickorish}, it is freely homotopic to $\ta^{\pm 2}$ or~$\tb$.
\end{proof}
\begin{rema}\label{r.notwist}
Let $\gg$ be a transversely projective foliation on $\T^2$ with non trivial holonomy ie whose holonomy action is non-free and faithful.  Let $(\tk,\bar \tr)$ be a marking of its holonomy action and $\tr\in \bar \tr$. We denote by $p_\tr:\R^2\to \R^2/\langle \tr \rangle$ the associated covering map. 

Let  $\delta_\gg:\R^2\rightarrow \mathbb P$ be the composition of a developing map of $\gg$ and the projection of $\wP$ on $\mathbb P$ and $\bar\roic_\gg$ the reduced geometric holonomy homomorphism.  
There exists a map $\overline \delta_\gg:\R^2/\langle \tr\rangle\mapsto \mathbb P$ such that $\delta_\gg=\overline \delta_\gg\circ p_\tr$ if and only if $\bar \roic_\gg(\tr)=\mrm{id}$. It means that $(\tk,\tr)$ is an adjusted basis of the holonomy action and that its twist coefficient is trivial. Note that $\overline \delta_\gg$ is a submersion whose fibers are unions of leaves of the lift of $\gg$ to $\R^2/\langle \tr \rangle$.
\end{rema}
\begin{prop}\label{lemmeenforme}
Let $\ff$ be a $C^r$-foliation ($r\in \N\cup\{\infty,\omega\}$) on $\T^2$ with $k>0$ Reeb components and $(\tk,\tr)$ a basis of $\pi_1(\T^2)$ such that 
any compact leaf of $\ff$ is in the free homotopy class of $\tk$. 
There exists a hyperbolic transversely projective $C^r$-foliation $\mathcal G$ (with any arbitrary non zero Lyapunov coefficient)  transverse to $\ff$  such that 
\begin{itemize}
\item the foliation  $\gg$ has $k$ compact leaves,
\item 
$(\tk, \tr)$ is an adjusted basis of the holonomy action of $\gg$,
\item the twist coefficient of the holonomy action of $\gg$ vanishes. 
\end{itemize}
Moreover, if $\ff$ is the lift of a foliation on the Klein bottle $\mathbf K$, then $\gg$ can be chosen so that it induces a transversely projective foliation on $\mathbf K$.
\end{prop}
\begin{lem}\label{le.fefe}
Let $\ff, \tk, \tr$ as in \Cref{lemmeenforme}. There exists a $C^r$-foliation $\hh$ with compact leaves and $k$ circles $T_1,\dots T_k$, one in each Reeb component of $\ff$, such that  $\ff$ and $\hh$ are transverse on $\T^2\smallsetminus \bigcup_i T_i$ and such that the leaves of $\hh$ are in the free homotopy class defined by $\tk$.
\end{lem}
\begin{proof}
On each open Reeb component $\mathcal C_i$ of $\ff$ we consider an open neighborhood $U_i$ of a closed transversal to $\ff|_{\mathcal C_i}$. There exists a $C^r$-foliation by circles $\hh$ that is transverse to $\ff$ outside of $\bigcup_i U_i$ and whose leaves are freely homotopic to $\tk$. On each $U_i$ the foliation $\ff$ is trivial therefore there exists coordinates on $U_i$  in which $\ff$ reads as the horizontal foliation of $(-1,1)\times S^1$. The foliation $\hh$ being transverse to $\ff$ near $\partial U_i$ it is possible to modify $\hh$ so that  each leaf of $\hh$ is now tangent at a single point in $\mathcal C_i$ to a leaf of $\ff$. 

Moreover, we can assume that the set of contact points is the circle $T_i=\{0\}\times S^1$ and that in $(-\frac 12,\frac 12)\times S^1$ the  leaves of $\hh$ reads as the graph of strictly convex functions (i.e. the leaves have an order $1$ contact). However, the foliation $\hh$ obtained is smooth but not analytic. When $r=\omega$, we need another argument. Since $\hh$ has only closed leaves, its leaves are the fibers of a fibration $p:\T^2\rightarrow S^1$. According to Nachbin's Theorem \cite{tothemulle}, it is possible to approximate $p$ by analytic maps in the $C^2$-topology. An analytical map $p'$ that is $C^2$-close to $p$ is also a submersion, the fibers of $p'$ also read as graphs on strictly convex function in the above coordinates and the fiber of $p'$ are transverse to $\ff$ away from these sets.  Note that the contact locus between $\ff$ and the foliation formed by the fibers of $p'$ is automatically a union of circles.
\end{proof}

\begin{proof}[Proof of \cref{lemmeenforme}] 
 We can find global $C^r$-coordinates $(x,y)$ on $\T^2\simeq S^1\times S^1$ such that $\partial_x$  is tangent to the foliation $\hh$ given by \Cref{le.fefe} and $\partial_y$ is tangent to the circles $T_1,\dots,T_k$ (or at least $C^1$-close to be tangent to them, when $r=\omega$).
We will say that a circle $T_i$ is positive if at any point of $T_i$ the leaves of $\ff$ are tangent to $\partial_x$ on the side where $\partial_y$ is, otherwise we say it is negative. 



We assume first that $k$ is even i.e. that $\ff$ is orientable.
On each neighborhood $U_i=I_i\times S^1$ of a contact circle 
we make a Seke-turbulization along the contact circles (cf. \cite{BoboSeke}). To do so we consider a $C^r$-function $f:S^1\rightarrow \R/\pi\Z$  such that $f(x)=0$ (respectively $\frac \pi2$) if and only if $\{x\}\times S^1$ is a positive (resp. negative) circle and such that $f(x)\equiv 0 \mod \frac \pi2$ implies $f'(x)\neq 0$ (such a map exists since $k$ is even). Let  $$\begin{aligned}Q: S^1\times \R&\rightarrow \mathbb P \\ (x,y)&\mapsto [\cos(f(x)) e^{\frac 12 y}:\sin(f(x))e^{-\frac 12 y}].\end{aligned}$$ It is a submersion, therefore its fibers define a foliation $\widehat \gg$ on $S^1\times \R\simeq \R^2/\langle \tk\rangle$. 

 We choose $f$  so that $\widehat \gg$ is transverse to the lift of $\ff$.
If $r\leq \infty$, it is sufficient to choose $f$ such that the support of $f'_+$ (resp. $f'_-$) is a small enough neighborhood of the positive circles (resp. negative circles).   When $r=\omega$, we use again Nachbin's Theorem to find an analytical map close enough to the smooth one.

 Moreover, the foliation $\widehat \gg$ is invariant under the maps $(x,y)\mapsto (x,y+c)$. Since $Q(x,y+c)=\left(\begin{smallmatrix}e^{\frac 12 c}&0\\0&e^{-\frac 12 c}\end{smallmatrix}\right)\cdot Q(x,y)$, the foliation $\gg$ induced by $\widehat \gg$ on $\T^2$ is transversely projective, the linear holonomy of its compact leaves is $e^{\pm c}$, where $c$ is the period of $\partial_y$ (that can be chosen arbitrarily). The transverse projective structure 
of $\gg$ has a developing map inducing a map from $S^1\times \R$
to $\mathbb P$, therefore, according to  \Cref{r.notwist}, $(\tk, \tr)$ is an adjusted basis of the holonomy action of $\gg$ and the twist coefficient vanishes. 

If $k$ is odd  $\ff$ is not orientable and no foliation transverse to it is 
defined by a submersion.  
In this case, we lift $\ff$ to a $2$-cover of the cylinder $S^1\times\R$. We can assume that the non trivial deck transformation of this covering reads $N:(x,y)\mapsto (x+1,y)$. We do the above construction with a function $f$ such that $f(x+1)=-f(x)$ (possible since $\widehat \ff$ is invariant by $N$).
Thus, the function $Q$ obtained satisfies $Q\circ N=\begin{pmatrix}-1&0\\0&1\end{pmatrix}\circ Q$ therefore $\widehat \gg$ induces a transversely projective foliation on the initial cylinder and on the torus that has the wanted properties.

If $\ff$ is the lift of a foliation on $\mathbf K$ then we can assume that it is either invariant by $\sigma_1:(x,y)\mapsto (-x,y+\frac 12)$ or by $\sigma_2:(x,y)\mapsto (x+\frac 12, -y)$. 
In order to find $\gg$ invariant by $\sigma_1$ (respectively $\sigma_2$), we choose $f$ odd i.e. such that $f(-x)=-f(x)$ (resp. such that $f(x+\frac 12)=(-1)^{\frac k2} f(x)$, $k$ is even in this case). We leave the details to the reader.
\end{proof}

\section{Proof of  \Cref{surjectif}, \Cref{auboisdormant}; corollaries}\label{s.item2}
\begin{theo}\label{the}
Let $\ff$ and $\gg$ be $C^r$-foliations on a closed surface $M$. If the holonomy actions of $\ff$ and $\gg$ are $C^r$-isomorphic (resp. $C^r$-conjugated) then $\ff$ and $\gg$ are $C^r$-equivalent ($C^r$-isotopic).
\end{theo}
\begin{proof} Let $\Gamma$ be the fundamental group of $M$ and  $\rho:\Gamma\curvearrowright X$ be a needle moving $C^r$-action. Let $\ff$ be a $C^r$-foliation on $M$ whose holonomy action is $C^r$-isomorphic to $\rho$. There exists a $C^r$-diffeomorphism $\Phi$ (isotopic to Id if the actions are only conjugated) such that the holonomy action of $\Phi^*\ff$ is $\rho$.  Hence, we can assume without loss of generality that $\rho$ is the holonomy action of $\ff$.


The construction from the proof of \Cref{surjectif} \Cref{elabett} in \Cref{s.proof} 
provides a needle-moving \emph{projective} action $\rho':\Gamma\curvearrowright Y$ 
such that $\rho$ and $\rho'$ are coupled.
  We denote by  $(\ff',\hh)$ 
  the pair of transverse foliations that is the suspension of these coupled actions, see \Cref{t.toto2}. 
 We prove now that $\ff$ is isotopic to $\ff'$.
\hip

Assume first that $X$ is Hausdorff. It implies that $\ff$ has no Reeb components. In this case, the action $\rho'$ is non-faithful therefore all the leaves of $\hh$ are compact. According to \Cref{p.kk}, there exists a foliation  with compact leaves $\kk$ that is transverse to $\ff$ and whose 
leaves are homotopic to those of $\hh$. The 
holonomy action of $\kk$ is therefore conjugated to  $\rho'$. It follows from \Cref{t.toto2} that the pair $(\ff,\kk)$ and $(\ff',\hh)$ are isotopic.
\hip

Assume now that $X$ has needles and $\Gamma=\Z^2$ i.e. $M=\T^2$. Denote by $k>0$ the number of Reeb components of $\ff$. We choose a marking $(\tk,\bar \tr)$ of $\rho$ (that is non-free and faithful) and we denote by $(\tk,\tr)$ the associated adjusted basis. Note that we can choose $\rho'$ so that $(\tk,\tr)$ is also one of its adjusted basis.
According to \Cref{r.nombrefc}, $\hh$ is a hyperbolic transversely projective foliation with $k$ compact leaves.
Let $\kk$ be a  hyperbolic transversely projective foliation transverse to $\ff$ having $k$ compact leaves provided by \Cref{lemmeenforme}. We denote by $\rho''$ its holonomy action. 
We can choose $\kk$ so that  $(\tk,\tr)$ is also an adjusted basis of $\rho''$ and that the Lyapunov coefficients of $\rho'$ and $\rho''$ are equal.

Let $Z$ be the needled line of $\kk$ and $\cX,\cZ$ be the incidence partitions of $X$ and $Z$ associated to the pair $(\ff',\kk)$. Since any compact leaf of $\kk$ is in a Reeb component of $\ff$,
each open interval of  $\cX$ is a needle and every segment of $\cZ$ is a point. It follows that, $(\nu_i)$,  the germ-sequence of $(\rho'',(\tk,\bar\tr))$, is defined by  $\nu_i = 1$ if the needle $X_{i}$ is $\tk$-attracted, $\nu_i = -1$ otherwise. 
We recognize the germ-sequence of $(\rho',(\tk,\bar \tr))$. In both cases, the period induced by $\tr$ is $k$, the number of compact leaves of $\hh$ and $\kk$. Moreover in both cases the twist coefficient vanishes, hence \Cref{p.izero} implies that $\rho'$ and $\rho''$ are conjugated therefore, by \Cref{t.toto2}, $\ff$ and $\ff'$ are isotopic. 
 
 We assume now that $M$ is a Klein bottle. We choose a basis $(\ta,\tb)$ of the Klein bottle group.   We define $\hh$ and $\kk$ as before. 
Since the holonomy actions $(\rho,\rho')$ and $(\rho,\rho'')$ are coupled, the action of $\ta$ and $\tb$ on the germ-sequence of $\hh$ or $\kk$ is completely determined by their actions on the partition $\cX$. Since, these sequences are equal (cf. the toric case), the images of $\rho'$ and $\rho''$ by either $\mathcal J^{\mrm{ve}}_0$ or $\mathcal J_0^{\mrm{ho}}$ are the same. As above, \Cref{t.toto2} implies that $\ff$ and $\ff'$ are isotopic.
\end{proof}
%
\begin{cor}\label{prop_42}
Let $X$ be a needled line and $\Gamma\curvearrowright X$ be a non-free, faithful and  needle-moving  action of $\Z^2$ or the Klein bottle group. 
The foliation $\ff$ obtained by suspending this action is invariant by a faithful locally free $S^1$-action if and only if there exists a flow $\Phi^u$  on $X$ such that 
\begin{itemize}
\item if $\Gamma=\Z^2$, $\Phi^1$ is a generator of the subgroup $K=\{\gamma\in \Z^2|\, \exists x\in X, \gamma\cdot x=x \}$,
\item if $\Gamma=\langle\ta,\tb | \, \ta\tb=\tb\ms\ta \rangle$, $\Phi^1=\ta^{\pm 2}$.
\end{itemize}
\end{cor}
\begin{proof} 
Recall that the action of $\Gamma$ on $X$ is non-free and faithful if and only if $\ff$ is a foliation with non trivial holonomy. 
Let $V$ be the nowhere vanishing vector field generating the $S^1$-action and $\widetilde V$ be its lift to $\R^2$. If $V$ is transverse to a compact leaf of $\ff$ then all the leaves of $\ff$ must be compact and $\ff$ has trivial holonomy. Therefore any  compact leaf of $\ff$ is an orbit of the $S^1$-action. Since  $\widetilde V$ is $\Gamma$ invariant and preserves the lift of $\ff$, it induces a flow $\Phi^u$ on $X$ commuting with the $\Gamma$-action and fixing the lifts of the compact leaves of $\ff$. Moreover, since the flow of $V$ is $1$-periodic, $\Phi^1$  belongs to $\Gamma$. If $\Gamma=\Z^2$, then the $S^1$ action on $\T^2$ is free and $\Phi^1$ must be a generator of the subgroup $K$ mentioned in the statement. If $\Gamma$ is the Klein bottle group then $\Phi^1$ must be in its center, therefore $\Phi^1=\ta^{\pm 2}$ (note that  the foliation is horizontal).

We prove now the converse implication. Let $\Phi^u$ be a flow of a vector field $W$ on a needled line $X$.  Let $\tb\in \Gamma$ such that $\langle \Phi^1,\tb\rangle=\Gamma_0$. Since  $\Phi^1$ is in the center of $\Gamma$,
%
Szekeres' Theorem \cite{Szekounou}, applied to each connected component of 
$X\smallsetminus \{W=0\}$, implies that for any $u\in \R$, $\Phi^u$ commutes any $\gamma\in\Gamma$.

If $X\simeq \R$, $\ff$ is obtained by the classical suspension of the diffeomorphism $\alpha$ of the circle $X/\langle \tb \rangle$ induced by $\ta$ or $\Phi^1$ which is 
the vertical foliation of $S^1\times \R/ (x,y)\mapsto (\alpha(x), y+1)$.  It is clearly invariant by the flow of $(\Phi^u,\Psi^u)$ where $\Psi^u$ is the flow of $\partial_y$. 

Otherwise, we consider another needle-moving  action $\Gamma \curvearrowright Y$ coupled to the initial one and such that $Y$ is endowed with a flow $\Psi^u$ satisfying also the hypothesis of the statement. 
%
We suspend the initial action with the help of the new one. The flow $(\Phi^u,\Psi^u)$ on $X\times Y$ commutes with the product action of $\Gamma$ and $(\Phi^1,\Psi^1)\in \Gamma$, 
 it leaves the 
intersection locus
 $\cU\subset X\times Y$  invariant and preserves the foliation $\wff$ and $\wgg$ (using the notations from the proof of \Cref{t.toto2}).  Hence, this flow induces the action of $S^1$ we were looking for. 
\end{proof}
\begin{cor}\label{caracproj}
A $C^r$-foliation, $r\geq 2$, on $\T^2$ has a  transverse projective structure if and only if 
\begin{itemize}
\item it is invariant by an action of $S^1$ and
\item there exists a direct homography $f$ fixing $0$ such that  the holonomy group of each compact leaf is conjugated to the group generated by the germ of $f$ at $0$.
\end{itemize}
\end{cor}
\begin{proof} The direct implication is a consequence of  \Cref{prop_42} when the foliation has non trivial holonomy. Moreover a transversely projective foliation with trivial holonomy is linearizable and therefore invariant by a $S^1$-action.
We prove the reciprocal.

Let $V$ be the vector field on $X$, the needled line of $\ff$, induced by the action of $S^1$. 
The time-$1$ map of its flow is an element ${\tk}\in \Z^2$.
The germ of $\tk$ at any fixed point is either conjugated to  $f$ or to $f\ms$.
Let $W$ be the vector field on $\wP$ whose flow has time-$1$ map equal to $f$, we denote by $f^u$ its flow. If $\tk$ has no fixed point then take $W=\partial_x$.

Let $U_i$ be a line of $X$ (ie a maximal open subset homeomorphic to $\R$). 
Since $V$ and $W$ have the same zeros, there exist a local diffeomorphism $\Phi_i:U_i\rightarrow \wP$ sending $V$ on $W$. Doing so for each line of $X$ gives a projective structure on $X$ (By Kopell's Lemma, since  the transition functions of $X$  preserve $W$ and are $C^2$, they must read $f^t$ for some $t$), clearly invariant by $\tk$. Since for any $\tt c \in \Z^2$,  ${\tt c}_*V=V$, each $\Phi_{j}\circ {\tt c}\circ \Phi_i\ms$ sends $W$ on itself, therefore it reads $f^s$ for some  $s$ in $\R$. Hence $\ff$ has a transverse projective structure.
\end{proof}
As an immediate consequence of \Cref{the} and \Cref{d.isomo} we state:
\begin{cor}\label{coco}
Two  transversely projective $C^r$-foliations on a closed surface are projectively $C^r$-equivalent if and only if their holonomy actions are isomorphic  projective actions. Furthermore, they are isotopic if and only if their holonomy actions are conjugated.
\end{cor}
It has been proven by Chihi \cite{chichinou} (see also \cite{God} page 177), that a codimension $1$ foliation with non trivial holonomy has at most one transverse projective structure. 
Otherwise said, for transversely projective foliations with non trivial holonomy it is equivalent to classify up to diffeomorphism (forgetting about the transverse structure) or up to isomorphism. 
\begin{rema}\label{r.analyt}
A direct consequence of \Cref{coco} is that any $C^r$-transversely projective foliation is projectively $C^r$-equivalent to a $C^\omega$ one. Consequently,  transversely projective foliations will be assumed to be $C^\omega$ from now on.
\end{rema}
Recall that a transversely projective foliation $\ff$ on $\T^2$ is 
\begin{itemize}
\item with non trivial holonomy if and only if its holonomy action is faithful but non-free,
\item without compact leaves if and only if its holonomy action is free,
\item has only compact leaves if and only if its holonomy action is non-faithful.
\end{itemize}
Hence,  \Cref{kuikui3} and \Cref{p.infidele} readily provide parameterizations of the corresponding subsets of isotopy or isomorphism classes of transversely projective  foliations. In order to apply \Cref{p.izero} we need to mark the holonomy action.
\begin{defi}\label{d.marking}
Let $\ff$ be a foliation on the torus that has a compact leaf $F$. A marking of $\ff$ is given by an orientation of $F$ and of a transverse orientation of $F$. 
\end{defi}
\begin{rema}\label{r.marking}
The orientation of $F$ defines a primitive element $\tk$ in $\pi_1(\T^2)=\Z^2$ and its transverse orientation a generator $\bar \tr$ of $\Z^2/\langle \tk\rangle$. Therefore, the holonomy action of a marked foliation with non trivial holonomy is naturally a marked non-free faithful needle moving $\Z^2$-action.

Since the compact leaves of $\ff$ are freely homotopic the pair $(\tk,\bar \tr)$ defines an orientation and a transverse orientation on any compact leaf of $\ff$.
\end{rema}

A marking of a transversely projective foliation $\ff$ provides a cyclic order $[F_1,\dots ,F_\ell]$ on the (finite) set of its compact leaves and generators $\tk_1,\dots,\tk_\ell$ of their holonomy groups. For each $1\leq i\leq \ell$, let $\nu_i=1$ if $\tk_i$ is left attractive and $\nu_i=-1$ if is left repulsive. We call the cyclically ordered $\ell$-uplet $[(\nu_1,\dots,\nu_\ell)]$ the necklace of $(\ff,(\tk,\bar\tr))$.

Note also that, according to \Cref{caracproj}, the absolute value of the Lyapunov exponent of $\tk_i$ does not depend on $i$, we call it the Lyapunov coefficient of $\ff$. 

\begin{cor}\label{c.w*}
There exists a bijection between $\mathcal W^*$, the set of isomorphism class of a \emph{marked} transversely projective $C^\omega$-foliations with non trivial holonomy,   and $\R_{\geq 0}\times\Sp/\Z\times\R/\Z$.

More precisely, the isomorphism class of a foliation in $\mathcal W^*$
is uniquely determined by its necklace $[(\nu_1,\dots,\nu_\ell)]$, its Lyapunov coefficient $\lambda$  and a twist parameter $\bar s\in \R/\Z$.
\end{cor}
\begin{proof}
Let $(\ff,(\tk,\bar\tr))\in \mathcal W^*$ and $(\rho,(\tk,\bar\tr))$ be its marked holonomy action. Their necklaces and  Lyapunov coefficients are clearly equal. The result is therefore a direct consequence of \Cref{p.izero} and \Cref{the}.
\end{proof}
The same arguments enable to deduce \Cref{theointro2} from \Cref{t.toto2} and \Cref{the}.
\begin{rema}\label{r.lecture}
Denoting by $k$ the number of Reeb components of $\ff\in \mathcal W^*$ and by $\overline{\mrm{Hol}}_\ff$ its reduced holonomy group, we have:
\begin{itemize}
\item if $\lambda >0$, then $k=\#\{i\in \Z/\ell\Z\,;\, \nu_i=\nu_{i+1}\}$ and $\overline{\mrm{Hol}}_\ff$ is conjugated to $\langle (-\Id)^k\circ h^{s\lambda}, h^\lambda\rangle$. 
\item if  $\lambda=0$, then  $k=\#\{i\in \Z/\ell\Z\,;\, \nu_i=-\nu_{i+1}\}$ (which is even) and $\overline{\mrm{Hol}}_\ff$ is conjugated to $\langle p^s, p^1\rangle$.
\end{itemize}
\end{rema}
\begin{rema}[About the twist coefficient]\label{r.twist}
If $(\ff,(\tk,\bar\tr))$ is a marked transversely projective foliation with holonomy, then we have seen that it is invariant by a $\R/\Z$ action. Any orbits of this action cutting a non compact leaf of $\ff$ is transverse to $\ff$. 
Cutting along one of these orbits defines a foliation on $S^1\times [0,1]$ transverse to the boundary. For any $\bar t\in \R/\Z$, let $\T_{\bar t}= S^1\times [0,1]/(x,0)\sim (\bar t\cdot x,1)$. The marked foliation $\ff$ induces a marked transversely projective foliation $\ff_{\bar t}$ on the torus $\T_{\bar t}$. Clearly, all these marked foliations have same necklaces and Lyapunov coefficients, but different  twist parameters.
\end{rema}
\begin{cor}\label{c.omic}
The isotopy class of a marked transversely projective foliation on the torus with non trivial holonomy  is uniquely determined by its isomorphism class and its adjusted basis (cf. \Cref{f.adjust}). 

Equivalently, there exists a bijection $\mathcal W^*_0\rightarrow \R_{\geq 0}\times\Sp/\Z\times\R/\Z\times \mrm{GL}(2,\Z)$, where $\mathcal W^*_{0}$ denotes the set of isotopy classes of marked transversely projective foliations with non-trivial holonomy, 
\end{cor}
\begin{example}\label{e.susp}
Let $f\in \{p,h\}$, $0\leq s< 1$ and $k\in \N_{>0}$, denote  $\mathbb P^k_{f,s}=\wP/\langle \tau^k\circ f^s\rangle$. For any $t\in \R$, $f^t$ induces an automorphism of $\mathbb P^k_{f,s}$, that we stil denote $f^t$. We choose $t\neq 0$. Let $M=\mathbb P^k_{f,s}\times [0,1]/(x,0)\sim(f^t(x),1)$ and $\ff$ be its horizontal foliation. It has a natural marking induced by the natural orientation of $[0,1]$ and the orientation on $\mathbb P^k_{f,s}$ induced by an orientation on $\wP$.  Clearly, $M\simeq \T^2$ and $\ff$ is transversely projective.  We fix a diffeomorphism $\Phi$ between $M$ and $\R^2/\Z^2$ sending the image of $\mathbb P^k_{f,s}\times \{0\}$ on $\R/\Z\times \{0\}$ and a compact leaf of $\ff$ on $\{0\}\times\R/\Z$. For any $g\in \mrm{GL}(2,\Z)$, we denote by $\ff_g^*$ the foliation $g\circ \Phi(\ff)$ with its marking. These marked foliations are pairwise isomorphic and have non trivial holonomy since $t\neq0$.

Since $s\in [0,1)$, $g$ is the adjusted basis of $\ff_g$. Therefore, the invariants of the isotopy class of $\ff_g^*$ reads 
  $(|t|,[+,-,\dots ,+,-], \bar s, g)$, if  $f=h$;  $(0,[+,\dots ,+], \bar s, g)$,  if $f=p$ and $t>0$ and $(0,[-,\dots ,-], \bar s, g)$, if $f=p$ and $t<0$.  
\end{example}
Of course,  similar statements about transversely projective foliations on the Klein bottle could be deduced from Corollaries \ref{c.kleinvertical} and \ref{c.kleinhorizon}. 
\section{{\((\mathbb P\times \mathbb P)\)}-tori}
\begin{defi}
A $\ppp$-torus is a $C^\omega$-torus endowed with two transverse transversely projective $C^\omega$-foliations $\ff$ and $\gg$. The $\ppp$-torus\footnote{The reader familiar with $(G,X)$-structure can verify that the $\ppp$-tori are the tori endowed with a  $(\widetilde{\mathrm{PGL}(2,\R)}\times \widetilde{\mathrm{PGL}(2,\R)}, \wP\times \wP)$-structure} hence defined will be denoted $\ff\times\gg$. 


\end{defi}
\begin{defi}
The developing maps and holonomy homomorphisms of a $\ppp$-torus $\ff\times\gg$ are respectively the product of the developing maps and the product of the geometric holonomy homomorphisms of $\ff$ and $\gg$. 

The image of the holonomy morphism of $\ff\times \gg$ is called the holonomy group. Its projection on $\mathrm{PGL}(2,\R)\times \mathrm{PGL}(2,\R)$ is called the reduced holonomy group of $\ff\times\gg$.
\end{defi}

It is clear from \Cref{t.toto2} and \Cref{coco} that $\ppp$-tori are classifiable. We split this classification into a product and a nonproduct case, as defined in \Cref{s.ouris}.

\subsection{Product case}\label{ss.product} 
We denote by $\mathcal S_0$ 
the set formed by the isotopy classes of Reebless transversely projective foliations.
Note that the group $\mrm{MCG}(\T^2)=\mrm{Diff}(\T^2)/\mrm{Diff}_0(\T^2)\simeq \mrm{GL}(2,\Z)$ acts naturally on it. 

\begin{defi}\label{d.dirfo} Let $\ff$ be a Reebless foliation on $\T^2$. The direction of its holonomy action is called the direction of $\ff$, we denote it $\delta_\ff$. Note that it is a line in $\pi_1(\T^2)\otimes\R=\mrm{H}^1(\T^2)$ ie an element in $\mathbb P(H^1(\T^2))$.
\end{defi}

We denote by $\pppp$ the set of isomorphism classes of $\ppp$-tori of product type. 
\begin{prop}\label{p.broum}
There exists an injective map $\Phi_p: \pppp\rightarrow (\mathcal S_0\times \mathcal S_0)/\mrm{MCG}(\T^2)$. A class $[[\ff],[\gg]]$ is in the image $\Phi_p$ if and only if $\ff$ and $\gg$ have distinct directions.
\end{prop}
\begin{proof}
The map sending $\ff\times\gg$ on $(\ff,\gg)$ is obviously equivariant under the action of $\mrm{Diff}(\T^2)$. Quotienting first by $\mrm{Diff}_0(\T^2)$ and on a second time by $\mrm{Diff}(\T^2)/\mrm{Diff}_0(\T^2)$ defines the map $\Phi_p$. The characterization of its image is a consequence of \Cref{l.tratra}.  Its injectivity is a consequence of \Cref{t.toto2}.
\end{proof}
\begin{lem}\label{l.tratra}
Let $\ff$ and $\gg$ be two  foliations on $\T^2$. There exists  $\Phi,\Psi\in \mrm{Diff}_0(\T^2)$ such that $(\Phi(\ff),\Psi(\gg))$ is a pair of transverse foliations of  product type if and only if $\ff$ and $\gg$ are Reebless and have distinct directions. 
\end{lem}
\begin{proof}
Recall that $\ff$ (resp. $\gg$)  contains a Reeb component if and only if its needled line $X$ (resp. $Y$) contains a needle. It is well known that a foliation with a Reeb component cannot be a factor of a pair of transverse foliations of product type. Moreover, cf. proof of \Cref{p.np=pcl}, foliations with the same direction cannot form a pair of transverse foliations of product type.

Reciprocally, if $\ff$ and $\gg$ are both Reebless and have distinct directions, the product holonomy action on $X\times Y$ is free and properly discontinuous by \Cref{c.line} and defines the wanted pair of foliations.
\end{proof}
With the help of \Cref{coco},  \Cref{kuikui3} and \Cref{p.infidele}, one can easily deduce from \Cref{p.broum} a classification of $\ppp$-tori whose foliations are both with trivial holonomy. Indeed if $\ff\times\gg$ is such a $\ppp$-torus, then its isomorphism class is completely determined by the orbit of the pair of directions $(\delta_\ff,\delta_\gg)$ under the diagonal action of $\mrm{GL}(2,\Z)$ and the transverse projective structure of each foliation. 

We focus now on $\ppppmh$ the set of isomorphism class of marked $\ppp$-tori of product type whose first foliation has non trivial holonomy. 
\begin{defi}
Let $\ff\times\gg$  be a $\ppp$-torus of product type.

A marking\footnote{it is coherent with our previous definition of marking when both can be defined} of $\ff$ (resp.  $\gg$) is the choice of an orientation and a transverse orientation of $\ff$ (resp. $\gg$). A marking defines an orientation of $\T^2$.

A marking of $\ff\times \gg$ is the choice of compatible markings of $\ff$ and $\gg$ ie such that the orientation of $\ff$ (resp. $\gg$) induces the transverse orientation of $\gg$ (resp. $\ff$).
\end{defi}

The choice of a transverse orientation of a Reebless foliation $\ff$ induces an orientation on its needled line $X$ and allows us to distinguish a positive and a negative side of its direction~$\delta$, see \Cref{p.slope}. The choice of an orientation of $\ff$ gives an orientation of $\T^2$ and therefore of $\mrm{H}^1(\T^2)$. A non zero vector $u\in \delta$  is then called positive if for any vector $v$ on the positive side of $\delta$, the basis $(u,v)$ is direct. Positive vectors of $\delta$ form the positive direction of~$\ff$.

We choose a basis  of $\pi_1(\T^2)$ and identify it to $\Z^2$. Doing so we have oriented the torus. 
We consider marked transversely projective Reebless foliations whose positive direction is spanned by $(a,b)$ with $b>0$ and inducing the negative orientation on $\T^2$. We denote by $\mathcal S_0^\bullet$ the set of their isotopy classes.

\begin{prop}\label{p.koko}
There exist a bijection  $\Pi: \ppppmh\rightarrow (\mathcal W^*\cap \mathcal S^*)\times \mathcal S_0^\bullet$
\end{prop}
\begin{proof}
We first define an injective map $ \ppppmh\rightarrow (\mathcal S_0^*\cap \mathcal W_0^*\times \mathcal S_0^*)/\mrm{MCG}(\T^2)$, proceding the way we defined $\Phi_p$, but with marked foliations. According to \Cref{c.omic}, there exists a bijection  $\mathcal S_0^*\cap \mathcal W_0^*\rightarrow \mathcal S^*\cap \mathcal W^*\times \mrm{GL}(2,\Z)$, recall that we have identified $\pi_1(\T^2)$ and $\Z^2$. Note that the action of the mapping class group on $\mathcal S^*\cap \mathcal W^*\times \mrm{GL}(2,\Z)$ induced by this bijection is trivial on the first factor and simply transitive on the second one. 
Hence, the $\mrm{MCG}(\T^2)$-orbit of an element of $\mathcal S^*\cap \mathcal W^*\times \mrm{GL}(2,\Z)\times \mathcal S_0^*$ contains a unique element whose $\mrm{GL}(2,\Z)$ factor is trivial. It defines a natural map $$(\mathcal S^*\cap \mathcal W^*\times \mrm{GL}(2,\Z)\times \mathcal S_0^*)/\mrm{MCG}(\T^2)\rightarrow \mathcal S^*\cap \mathcal W^*\times \mathcal S_0^*.$$

Composing these maps together defines an injective map $ \ppppmh\rightarrow\mathcal S^*\cap \mathcal W^*\times \mathcal S_0^*$. The second component of an element in the image of this map is the isotopy class of a marked foliation $\gg^*$ that is the the second component of a marked $\ppp$-torus $\ff^*\times\gg^*$ such that the adjusted basis of $\ff^*$ is $((1,0);(0,1))$. Consequently, it belongs to $\mathcal S_0^\bullet$. By \Cref{l.tratra}, this map is surjective too.
\end{proof}

We can give more precise classification statements by restricting ourselves even more.
For any $(f,g)\in \{h,p\}^2$,  denote by $\ppppmfg$ the set of marked product $\ppp$-tori whose two foliations have non trivial holonomy, of  types $f$ and $g$ respectively. 

\begin{cor}
Let $(f,g)\in \{h,p\}^2$. 
The map  $\Pi$ 
induces a bijective map  $$\Pi_{f,g}: \ppppmfg\rightarrow (E(f)\times \N_{>0}\times \R/\Z)\times (E(g)\times \N_{>0}\times \R/\Z\times A),$$ where $E(h)=\R_{>0}$, $E(p)=\{\pm 1\}$ and $A=\{\left(\begin{smallmatrix} a &c\\b &d\end{smallmatrix}\right)\in \mrm{GL}(2,\Z)\,|\, b>0, ad-bc=-1\}$.
\end{cor}
\begin{proof} Suppose that $(f,g)=(h,p)$, the other cases being left to the reader.
Let $\ff^*\times\gg^*\in \ppppmhp$. We can assume that the adjusted basis of $\ff^*$ is the canonical basis. Note that it implies that the adjusted basis of $\gg^*$ is in $A$. 

Let $(\lambda, \ell_1,\bar s_1)$ be the Lyapunov coefficient of $\ff^*$, half its number of compact leaves  and its twist coefficient. Since the germ-sequence of a Reebless hyperbolic foliation is $((-1)^i)$ (see \Cref{e.susp}) this triplet determines the isomorphism class of $\ff^*$. 

Let $(\eta, \ell_2,\bar s_2,g)$ be the constant coefficient of the germ-sequence of $\gg^*$ (recall  that the germ-sequence of a marked parabolic Reebless foliation is constant), its number of compact leaves, its twist coefficient and its adjusted basis. These data determine the isotopy class of $\gg^*$. 

It follows from  \Cref{p.koko} that the map sending $\ff^*\times\gg^*$ to $(\lambda, \ell_1,\bar s_1,\eta, \ell_2,\bar s_2,g)$ has the required properties.
\end{proof}
The inverses of these maps are in fact explicit. For example, the preimage of $(\lambda, \ell_1,\bar s_1,\eta, \ell_2,\bar s_2,\left(\begin{smallmatrix} a &c\\b &d\end{smallmatrix}\right))$  by $\Pi_{h,p}$ is  $\wP^2/\langle (h^{\lambda},\tau^{b\ell_2} \circ p^{s_2b-\eta d}),(\tau^{\ell_1}\circ h^{s_1},\tau^{-\ell_2a} \circ p^{\frac 1b(\eta-a(s_2b-\eta d))})\rangle$ with the marking induced by the orientation of $\wP$ following from its identification to $\R$.

\subsection{Nonproduct case}\label{ss.nonproduct}
\begin{defi}
Let $\ff\times \gg$ be a nonproduct $\ppp$-torus. A $\gg$-\emph{ribbon} (resp. $\ff$-ribbon) of $\ff\times \gg$ is the $\ff$-saturation (resp. $\gg$-saturation) of a closed leaf of $\gg$ (resp. $\ff$).
\end{defi}
The term ribbon comes from \cite{BetM}. They can be defined for any pair of transverse foliations of nonproduct type. In fact, they are the images in $\T^2$ of the subsets denoted $\Delta_i$ in the proof of \Cref{t.toto2}.
Note that Reeb components of $\ff$ are $\ff$-ribbons. The number of $\ff$-ribbons of $\ff\times \gg$ is finite and equal to its number of $\gg$-ribbon. Projective foliations have a finite number of compact leaves hence a $\ff$-ribbon contains a finite number number of compact leaves of $\gg$. We call this number the \emph{width} of the ribbon. 


If $\ff\times\gg$ is a nonproduct  $\ppp$-torus then the compact leaves of $\ff$ and $\gg$ are freely homotopic. Consequently,  marking $\ff$, as defined in \Cref{d.marking}, is equivalent to marking $\gg$ and therefore to marking $\ff\times \gg$. Note that such a marking induces a cyclic order on the ribbons of $\ff\times \gg$. 

\begin{defi}
Let $\ff^*\times\gg^*$ be a marked nonproduct $\ppp$-torus and $F$ be a compact leaf of $\ff$. Let $r$ be the number of $\ff$ (and  $\gg$) ribbons,   $(R_{i}, 1\leq i\leq 2r)$  be the set of ribbons of $\ff\times \gg$  with the indexation respecting their cyclic order such that $R_1$ is the $\gg$-ribbon containing $F$.
For any $1\leq i\leq 2r$, we denote by $c_i$ the width of $R_i$. We call  $(c_1,\dots,c_{2r})$ the \emph{ribbon-sequence} of $(\ff\times\gg,F)$.
\end{defi}

\begin{lem}\label{l.ribbon}
Let $\ff^*\times\gg^*$ be a marked nonproduct $\ppp$-torus and $F$ be a compact leaf of $\ff$. The germ-sequences of $\ff$ and $\gg$ are determined by the value at $F$ of the germ-sequence of $\ff$, the ribbon-sequence of $(\ff^*\times\gg^*,F)$ and the types (parabolic or hyperbolic)  of $\ff$ and $\gg$.
\end{lem}
\begin{proof}
Let $(X,\cX)$ and $(Y,\cY)$ be the partitioned needled lines associated to a $\ppp$-torus $\ff\times \gg$, cf. \Cref{e.partitionedSL}, with an indexation respecting the orientations of $X$ and $Y$  induced by the markings. Let $\tk$ be the marked generator of the subgroup of $\Z^2$ that fixes the needles.

Let $(\nu_i)$ be the germ-sequence of $\ff^*$. It follows from \Cref{r.lecture}, that the type of $\ff$, the position of the needles in $X$ and the value of $\nu_1$ determines $(\nu_i)$. We see now, how these positions can be deduced from our data.

The holonomy actions being coupled, see \Cref{e.partitionedSL}, if $X_i\in \cX$ is an open interval that is $\tk$-attracted by $X_{i-1}$ (i.e. left attracted), then $Y_{i-1}$ is an open interval that is $\tk$-attracted by  $Y_i$ (i.e. right attracted). Moreover,
\begin{itemize}
\item $X_i$ is also right attracted if and only if $X_i$ is a needle (ie corresponds to a Reeb component of~$\ff$),
\item the open interval $Y_{i+1}$ is left attracted if and only if the action $\tk$ on $Y$ is hyperbolic and the number of its  fixed points in $Y_i$ is odd (since $Y_i$ is a segment it does not contain any needle).
\end{itemize}
It proves that a $\ff$-ribbon is a Reeb component if and only if its width is odd and $\gg$ is hyperbolic.\end{proof}
\begin{fact}\label{r.parite}
The number of compact hyperbolic leaves of a nonproduct $\ppp$-torus is even.
\end{fact}
\begin{proof} 
Let $\ff\times\gg$ be a nonproduct $\ppp$-torus. The proof of \Cref{l.ribbon} shows that the number of compact hyperbolic leaves of $\gg$ (resp. $\ff$) and the number of Reeb components of $\ff$ (resp. $\gg$) are equal modulo $2$.  The result follows from the observation that $\ff$ and $\gg$ have the same number of Reeb component modulo $2$ (they are both orientable or both non-orientable).
\end{proof}

\begin{defi}
 Two pairs $((r_i),\ell)$ and $(\lambda_1,\lambda_2)$ in $\Sp$ and $\R_{\geq 0}^2$ are compatible if $\ell$ is even and $\sum_{k=1}^2j_k\sum_{i=1}^{\ell/2} r_{2i-k}$ is also even, where $j_k\in\{1,2\}$ is equal to $0$ if and only if $\lambda_k>0$
\end{defi}
We denote by $\nppppt$ the set of isomorphism classes of pairs $(\ff^*\times\gg^*,F)$ where $\ff^*\times\gg^*$ is a marked nonproduct $\ppp$-torus and $F$ is a compact leaf of $\ff$. 
\begin{theo}\label{Theo2}
There exists an injective map $$\Xi:\nppppt\rightarrow \{\pm 1\}\times \Sp \times \R_{\geq 0}^2\times (\R/\Z)^2 \times \Z.$$  Moreover, $(\nu_1,((r_i),\ell), (\lambda_1,\lambda_2), (\bar s_1,\bar s_2), n)\in \Xi(\nppppt)$ if and only if the pairs $((r_i),\ell)$ and $(\lambda_1,\lambda_2)$ are compatible.
\end{theo}
\begin{proof}
Let $(\ff^*\times\gg^*,F)\in\nppppt$, let $(\tk,\tr)$ be the adjusted basis of $\ff$ and let 
\begin{itemize}
\item $\nu_1$ be the value at $F$ of the germ-sequence of $\ff$,
\item $((r_i),d)$ be the  ribbon-sequence of $(\ff^*\times\gg^*,F)$,
\item $\lambda_1$ and $\lambda_2$ be the Lyapunov coefficients of $\ff$ and $\gg$,
\item $\bar s_1$, $\bar s_2$ be their twist coefficients,
\item  $n$ be the integer such that $(\tk,\tr+n\tk)$ is the adjusted basis of $\gg^*$.
\end{itemize}
We set $\Xi(\ff^*\times\gg^*,F)=(\nu_1,((r_i),\ell),(\lambda_1,\lambda_2), (\bar s_1,\bar s_2),n)$.
It follows from \Cref{l.ribbon}, \Cref{c.omic} and \Cref{t.toto2} that $\Xi$ is injective and from \Cref{r.parite} that $((r_i),\ell)$ and  $(\lambda_1,\lambda_2)$ are compatible.

Reciprocally, let $\delta = (\nu_1,((r_i),2m),(\lambda_1,\lambda_2), (\bar s_1,\bar s_2),n)$. By the method used to prove \Cref{l.ribbon}, we deduce from $\delta$ two potential germ-sequences $((\nu^1_i),\ell_1=\sum_{i=1}^{m} r_{2i-1})$ and $((\nu_i^2),\ell_2=\sum_{i=1}^{m} r_{2i})$.

For $k=1,2$, let   $\rho_k:\Z^2\curvearrowright X_k =\mathcal I^*{}\ms(\lambda_k,((\nu^k_i),\ell_k),\bar s_k,\left(\begin{smallmatrix}1&(k-1)n\\0&1\end{smallmatrix}\right) )$, where $\mathcal I^*{}$ is the map defined in \Cref{p.izero}.  By construction, these two needle moving actions are coupled, therefore, cf.\ \Cref{t.toto2}, they define a marked nonproduct $\ppp$-torus that is a preimage of $\delta$.
\end{proof}
\begin{rema}\label{r.not}
Let $\ff^*\times\gg^*$ be a marked nonproduct $\ppp$-torus and $(\tk,\tr)$ be the adjusted basis of $\ff^*$. Let $\overline \roic$   be a reduced holonomy morphism of $\ff\times\gg$. There exists $t_f,t_g$ in $\R_{>0}$, $s_f\in [0,1)$ and $s_g\in \R$ 
such that the pair $(\overline\roic(\tr);\overline\roic(\tk))$ is conjugated to one of the following:
\begin{enumerate}
\item $(((-\mrm{Id})^k \circ h^{s_ft_f}, (-\mrm{Id})^k \circ h^{s_gt_g});(h^{t_f},h^{t_g}))$,  if $\ff$ and $\gg$ are both hyperbolic;
\item $((h^{s_ft_f},p^{s_g}); (h^{t_f},p^1))$, if $\ff$ is hyperbolic and $\gg$ parabolic;
\item  $((p^{s_f},h^{s_gt_g}); (p^1,h^{t_g}))$,  if $\ff$ is parabolic and $\gg$ hyperbolic;
\item $((p^{s_f},p^{s_g}); (p^1,p^1))$, if $\ff$ and $\gg$ are both parabolic;
\end{enumerate}
where $k$ is the number of Reeb components of $\ff$ (or of $\gg$ since they have the same parity) and $\lfloor s_g\rfloor=n$ (the integer corresponding to the last component of  $\Xi(\ff^*\times\gg^*,F)$, $F$ being any leaf of $\ff$).
\end{rema}
\appendix

\section{Actions of $\Z^2$ on $\RR$ and their directions.}\label{s.addend}

In this appendix, we mainly deal with a continuous action $\Z^2\curvearrowright \R$ without globally fixed points. 
We introduce a new notion of {\em direction} for such an action. 

We have the notable  property that two actions $\Z^2\curvearrowright \R$ and $\Z^2\curvearrowright \R$ without globally fixed points have different directions if and only if the product action $\Z^2\curvearrowright \R^2$ is free and properly discontinuous.
The direction notion also gives an elementary and intrinsic way to recover the "unoriented projective asymptotic cycle" of a foliation on the torus, as explained in \Cref{r.avioli}. 

\subsection{Preliminaries on group actions}
For the sake of completeness, we recall elementary definitions and properties.
An action $\Gamma\curvearrowright X$ is {\em properly discontinuous} if for any compact set $K\subset X$, there are only finitely many $\gamma\in \Gamma$ such that $\gamma\cdot K\cap K\neq \emptyset$, \emph{free} if the only element of $\Gamma$ having fixed points is $1$, and \emph{wandering} if any point $x\in X$ is wandering i.e. admits a neighborhood $U\subset X$ such that $\#\{\gamma\in \Gamma\,|\, \gamma\cdot U\cap U\neq\emptyset\}<\infty$.
\begin{prop}\label{p.wand.propdiscont}
    An action on a $1$-dimensional Hausdorff manifold is wandering if and only if it is properly discontinuous. 
\end{prop}

\begin{proof}
The converse implication is obvious since the manifold is locally compact. 
Let us prove the direct implication.
Let $X$ be a $1$-dimensional Hausdorff manifold and $K\subset X$ a compact set. Then $K$ is included in a finite union of segments. If $\gamma\cdot K$ intersects $K$ for infinitely many $\gamma\in \Gamma$ then there are two of these segments $I$ and $J$ such that $\gamma\cdot I$ intersects $J$ for infinitely many $\gamma\in \Gamma$. In a $1$-dimensional Hausdorff manifold two segments meet if and only if one of them contains one extremity of the other. Therefore for one extremity $x$ of these segments, the point $\gamma\cdot x$ lies in the other segment for infinitely many $\gamma\in \Gamma$. By compactness, there is a sequence $\gamma_n$ of pairwise distinct elements of $\Gamma$ such that $\gamma_n\cdot x$ converges to some $y$. Thus $y$ is not wandering.
\end{proof}

The following is left as an exercise:
\begin{fact}\label{f.illeduproviseur}
Let $\Gamma_0$ be a finite index subgroup  of a group $\Gamma$.
Then an action $\Gamma\curvearrowright X$ is properly discontinuous if and only if the action $\Gamma_0\curvearrowright X$ is.
\end{fact}

\begin{fact}\label{r.ouge}
There is no wandering action of $\Z^2$ on $\R$. \end{fact}

\begin{proof}
 Given a free action of $\Z^2$ on $\R$, since $e=(0,1)\in \Z^2$ does not fix any point in $\R$, we can consider the induced action of the quotient $\Z^2/\langle e\rangle$ on the circle $\langle e\rangle\!\!\smallsetminus\! \R$. By the Poincaré classification, a circle homeomorphism has non-wandering points, that is, the action $ \Z^2/\langle e\rangle \curvearrowright\langle e\rangle\!\!\smallsetminus\! \R$ is not wandering. Hence neither is the action of $\Z^2$ on $\R$.
\end{proof}

The following lemma may be folklore, but we give a prove for completeness:

\begin{lem}\label{l_admissible_characterisation}
    An action of $\Z^2$ by homeomorphisms on $\R$  has no globally fixed point if and only if $\Z^2$ acts by orientation preserving homeomorphisms and  $e=(1,0)$ or $f=(0,1)$ acts without fixed point in $\R$. 
\end{lem}

By abuse of notation, we identify each $\gamma\in \Z^2$ with the homeomorphism it induces on $X$. 
Only the direct implication is non-trivial. 

\begin{proof}[Proof of \Cref{l_admissible_characterisation}]
Consider an action $\ZZ^2\curvearrowright \R$ without a globally fixed point. Then we have to find $\gamma\in \Z^2$ such that $(x\mapsto \gamma\cdot x)$ fixes no point. 
    By commutativity, $f$ leaves invariant the set of fixed points of $e$. If $e$ (resp. $f$) reversed orientation, it would have a unique fixed point which would then also be fixed by $f$ (resp. $e$). This would contradict the absence of a globally fixed point. Therefore $e$ and $f$ preserve orientation.
    
    Let $I$ be a maximal interval for the property that either $e$ or $f$ has no fixed point inside $I$. By symmetry, we assume that $e$ has no fixed point inside $I$. It suffices to prove that $I=\R$. By continuity of the action, $I$ is an open interval $(a,b)$ where $a,b\in \RR\cup\{\pm \infty\}$. We assume by contradiction that $a$ is finite. By commutativity $f$ sends $I$ on another maximal interval $J=\Bigl(f(a),d\Bigr)$ without fixed points by $e$. The maximality of $I$ and $J$ implies that $a$ and $f(a)$ are fixed by $e$, in particular $a,f(a)\notin I\cup J$. Moreover, by absence of a globally fixed point, $a\neq f(a)$. Therefore $I$ and $J$ are disjoint. This implies that the orientation preserving homeomorphism $f$ has no fixed point on the convex hull of $I\cup J$, contradicting the maximality of $I$ and $J$. Therefore, $a=-\infty$. We get symmetrically $b=+\infty$. 
\end{proof}

\subsection{Directions of $\mathbb Z^2$-actions on lines}
Here, we may instead of $\R$ work with {\em lines}, that is, spaces homeomorphic to $\R$. We want indeed to make clear that our results are independent from a choice of orientation on those lines.

A {\em half-plane} $H\subset \RR^2$ is a submanifold of whose boundary $\partial H$ is a vector line in $\RR^2$ and we write $\Int H=H\smallsetminus \partial H$. 
Given an oriented topological space $X$ homeomorphic to a line, we  denote by $\leq$ the total order on $X$ that makes it isomorphic to $(\RR,\leq)$ through a non-decreasing homeomorphism. 

\begin{prop}\label{p.slope}
    Let $\ZZ^2\curvearrowright X$ be a continuous action without a globally fixed point on a line $X$. 
    Fix an orientation on $X$ and $x\in X$. Then the closed convex hull of the set $\Delta=\{g\in \ZZ^2,g\cdot x\geq x\}$ is a half-plane $H$ such that 
    \begin{equation}
     \Delta \cap\Int H = \ZZ^2 \cap \Int H.\label{e.poc}
\end{equation}
Moreover the  vector line $\partial H$ does not depend on $x$ nor on the chosen orientation
on $X$. 
\end{prop}
\begin{defi}\label{d.cadente}
    The vector line $\partial H$ given by \Cref{p.slope} is the {\em direction} of the action. 
\end{defi}
\begin{rema}\label{r.avioli} Given an action $\ZZ^2\curvearrowright X$ by diffeomorphisms without a globally fixed point, \Cref{l_admissible_characterisation} gives that 
\begin{itemize}\item either $e=(1,0)$ acts without a fixed point. Then we may right compose by a diffeomorphism $\phi\colon X\to \R$ to obtain an action $\ZZ^2\curvearrowright \R$ such that $e\cdot x = x+1$ for all $x$. This new action has the same direction.
Let then $f$ be the diffeomorphism defined by $(0,1)\cdot x=f(x)$. Then the direction of the action reads as the line $\{u-\tau_f  v=0\}$, where $\tau_f$ is the translation number of~$f$. 
\item or $e=(1,0)$ has a fixed point and the direction of the action is the line $\{u=0\}$.
\end{itemize}
It follows that the direction of such an action is equal to the "unoriented projective asymptotic cycle" of the foliation on the torus obtained by suspending the $\Z^2$-action, cf. \cite{SS}, \cite{KY} or more recently \cite{MMM}.
\end{rema}

The action $\ZZ^2\curvearrowright \R$ has a point $x$ with a non-trivial stabilizer if and only if the action by $e=(1,0)$ has a fixed point, or if not, if 
and only if the induced action by $(0,1)$ on the circle $X/\langle(1,0)\rangle$ has a periodic point, which by the Poincaré theorem is equivalent to saying that the rotation number of the action by $(0,1)$ on the circle $X/\langle(1,0)\rangle$ is rational. This summarizes as follows:

\begin{rema}\label{r.rationalaction}The action $\ZZ^2\curvearrowright \R$ is not free if and only if the direction of the action is {\em rational}, that is, $\delta \cap \Z^2$ is not reduced to $\{0\}$.
\end{rema}

\begin{rema}
    Using the Poincaré classification of circle diffeomorphisms, one could actually show the following much more precise result, under the same assumptions: for any bilateral accumulation point $x$ in the non-wandering set of the action,\footnote{After Poincaré, the non wandering set $\Omega$ of a continuous action $\Z^2\curvearrowright \R$ without globally fixed points is either $\R$ or a locally finite union of pairwise disjoint Cantor sets, in particular it is uncountable. On the other hand, all but countably many points $x$ of $\Omega$ are bilateral accumulation points.} the distance from a sequence $\gamma_n\in \Z^2$ to the line $\delta$ tends to $0$ if and only if $\gamma_n\cdot x$ tends to $x$. 
\end{rema}

\begin{lem}\label{l.l.slope}
    Let $\Delta\subsetneq \ZZ^2$ such that $0\in \Delta$ and both $\Delta$ and $\Delta^c$ are stable by addition, then the closed convex hull of $\Delta$ is a half-plane $H$ that satisfies \Cref{e.poc}.
\end{lem}

\begin{proof}
 In the following, a {\em closed half-line} in $\Q^2$ is a set of the form $L=\{\lambda\cdot v, \lambda \in \Q_{\geq 0}\}$, where $v\in \Q^2$. The {\em associated open half-line} is the set $L\smallsetminus \{0\}$.
Let $\widetilde H$ be the union of closed half-lines in $\Q^2$ whose associated open half-lines meet $\Delta$. The set $\Delta$ is not reduced to $\{0\}$ because $\Delta^c$ is stable by addition, therefore $\widetilde H\neq \emptyset$.
Let $a,b\in \widetilde H\smallsetminus \{0\}$. Then there exists $r\in \Q_{>0}$ such that $r a\in \Delta$, therefore by stability by addition, there exists $p\in \NN_{>0}$ such that $pa\in \Delta$. Likewise, there is $q\in \NN_{>0}$ such that $qb\in \Delta$. Finally let $\tfrac mn\in \Q\cap [0,1]$, then $pqn\biggl[(1-\tfrac mn)a+\tfrac mn b\biggr]$ is a linear combination with coefficients in $\NN_{>0}$ of the elements $pa$ and $qb$ of $\Delta$, therefore is in $\Delta$. Thus $(1-\tfrac mn)a+\tfrac mn b\in \widetilde H$. We proved that $\widetilde H$ is convex in $\Q^2$. 

Let $\widetilde G$ be union of open half-lines in $\Q^2$ that meet $\Delta^c$. By the same proof $\widetilde G$ is a nonempty convex set in $\Q^2$. 
By stability by addition, each open half-line meets either $\Delta$ or $\Delta^c$ but not both at the same time. Therefore $\Delta=\widetilde H\cap \ZZ^2$ and $\Delta^c=\widetilde G\cap \ZZ^2$ and $\widetilde H$ and $\widetilde G$ form a partition of $\Q^2$ into two $\Q$-convex sets whose closures contain  $(0,0)$. 

This implies that the closure $H_\Q$ of $\widetilde H$ in $\Q^2$ is a half-plane  of $\Q^2$ whose symmetric difference with $\widetilde H$ is in the boundary $\partial H_\Q\subset \Q^2$. The equality $\Delta=\widetilde H\cap \ZZ^2$ implies in particular
\[ \Delta \cap \Int_{\Q^2} H_\Q=\ZZ^2\cap \Int_{\Q^2} H_\Q\]
and the fact that $0\in \Delta$ implies finally that the $\Q$-convex hull of $\Delta$ is dense in $H_\Q$.
The closure $H$ of $H_\Q$ in $\RR^2$ satisfies then \Cref{e.poc} and is the closed convex hull of $\Delta$ in $\RR^2$.
\end{proof}

\begin{proof}[Proof of \Cref{p.slope}]
Note that the set $\Delta$ in \Cref{p.slope} satisfies $0\in \Delta\subsetneq \Z^2$ and $\Delta$ and $\Delta^c$ are both stable by addition. We can then apply \Cref{l.l.slope}.  We are left to prove that the vector line $\partial H$ does not depend on the choices. Let $\Delta_x:=\{g\in \ZZ^2,g\cdot x\geq x\}$. 
\begin{fact}\label{f.amille}
For all $x\in X$, the set $\Sigma_x=\Delta_x\cdot x$ is not upper bounded. 
\end{fact}

\begin{proof}
Note that $\ZZ^2\cdot x$ is invariant by each  homeomorphism $x\mapsto g\cdot x$, which is orientation preserving by \Cref{l_admissible_characterisation}. If $\ZZ^2\cdot x$ were upper-bounded, that bound would be fixed by each of those homeomorphisms, 
contradicting the absence of a globally fixed point. Therefore $\Sigma_x=\ZZ^2\cdot x\cap \{y\in X, y\geq x\}$ is not upper-bounded.
\end{proof}

Let $y>x$ and let $\gamma\in \Delta_x$ such that $\gamma\cdot x>y$. As the action preserves orientation, $g\cdot x\geq y$ implies $g\cdot y\geq y$, therefore we get $\Delta_y\supset \gamma+\Delta_x$. Denoting by $H_x$ and $H_y$ the closed convex hulls of $\Delta_x$ and $\Delta_y$, we deduce that $\gamma+H_x\subset H_y$. Since both are closed half-planes, we get $H_x=H_y$. Finally changing orientation on $X$ transforms $\Delta$ into $-\Delta$ and $H$ into $-H$, which does not change $\partial H$. This ends the proof of \Cref{p.slope}.
\end{proof}

\begin{prop}
 \label{c.line}
    Let two lines $X$ and $Y$ and two continuous actions $\ZZ^2\curvearrowright X$ and $\ZZ^2\curvearrowright Y$ without globally fixed points.
    The product action  $\ZZ^2\curvearrowright X\times Y$ defined by \[a\cdot (x,y)=(a\cdot x,a\cdot y)\] is free and properly discontinuous if and only if the actions have different directions.
\end{prop}
Note that since $\ZZ^2$ has no torsion, proper discontinuity implies that the action is free.
\begin{lem}\label{l.euclochard}
    Let $X$ be a line and $\ZZ^2\curvearrowright X$ be a continuous action without a globally fixed point, with direction a vector line $L\subset \RR^2$. Then for any compact set $K\subset X$ there exists $\delta>0$ such that if $a\in \ZZ^2$ is at distance $>\delta$ from $L$ then $a\cdot K\cap K=\emptyset$.
\end{lem}

Given subsets $A,B$ of an ordered set $(X,\leq)$, we write $A< B$ (resp. $A\leq B$) if $a<b$ (resp. $a\leq b$) for all $a\in A$ and $b\in B$.

\begin{proof}[Proof of \Cref{l.euclochard}]
Choose an orientation on $X$, and let $\alpha=\inf K$ and $\beta=\sup K$. Let $\Delta_\alpha$ as in the proof of \Cref{p.slope} and $\gamma$ given by \Cref{f.amille} such that $\gamma\cdot \alpha>\beta$. Then $(\gamma+\Delta_\alpha)\cdot \alpha\geq \gamma\cdot \alpha >\beta$. By preservation of orientation, we deduce $(\gamma+\Delta_\alpha)\cdot K >K$, that is, any $a\in \ZZ^2$ on one side of the line $\gamma+L$ satisfies $a\cdot K>K$. We may repeat the same reasoning on $X$ endowed with the opposite orientation, and writing the conclusion with our initial orientation, we get $\delta\in \ZZ^2$ such that any $a\in \ZZ^2$ on one side of the line $\delta+L$ satisfies $a\cdot K<K$. In conclusion, any $a\in \ZZ^2$ outside  the strip delimited by $\gamma+L$ and $\delta+L$ satisfies $a\cdot K\cap K=\emptyset$.
\end{proof}

\begin{proof}[Proof of \Cref{c.line}]
Suppose first that the actions have different directions. If $a\in \Z^2$ fixes a point of $X\times Y$ then it belongs to the directions of both actions, therefore $a=(0,0)$ and the product action is free.  
Since the set of points in $\ZZ^2$ which are at distance $<\delta$ both from two different vector lines, is finite, by \Cref{l.euclochard} the product action is also properly discontinuous.  

Assume now the actions have the same direction $L\subset \RR^2$, and fix $x\in X,y\in Y$. We may exchange the coordinates of $\ZZ^2$ and assume that $e=(1,0)\notin L$. 
Let $A$  be the infinite set of elements $\gamma\in \ZZ^2$ such that $\gamma-e$ and $\gamma+e$ are in $\Z^2\smallsetminus L$ on either side of $L$.
Given $\gamma\in A$, orient $X$ so that $\gamma+e$ is in $\Delta^X_x$ but not $\gamma-e$. 
Then $(\gamma-e)\cdot x<x\leq (\gamma+e)\cdot x$ therefore $\gamma\cdot x\in I:=[(-e)\cdot x,e\cdot x]$. 
Likewise $\gamma\cdot  y\in J:=[(-e)\cdot y,e\cdot y]$. Therefore the compact set $K=I\times J$ satisfies $K\cap \gamma\cdot K\neq \emptyset$ for all  $\gamma$ in the infinite set $A$. The product action is not properly discontinuous.
\end{proof}
\section{A bit of conformal Lorentzian geometry}\label{a.2}
It is well known that two non-definite and non-degenerate quadratic forms are proportional if and only if their isotropic cones are equal; similarly the conformal class of a Lorentzian manifold is given by its isotropic cone field and to a conformal class of an \emph{orientable} Lorentzian surface corresponds a pair of transverse foliations, the so-called \emph{lightlike bifoliation}\footnote{a non orientable Lorentzian surface also has a lightlike bifoliation but that does does not split into $2$ foliations.}. Since any $S^1$-action preserves a volume form, any $S^1$-invariant pair of transverse foliations is the conformal class of a $S^1$-invariant Lorentzian torus (ie having a non-trivial periodic Killing field). Conformal classes of $S^1$-invariant Lorentzian tori have been classified by the second author in \cite{MBLMS}. Such a conformal class (ie any $S^1$-invariant bifoliation) is determined by an analogue of the ribbon-sequence defined in \Cref{ss.nonproduct}, a vector field on $\R/\Z$ and one twist coefficient (not two).

This appendix is an attempt to determine how $S^1$-invariant $\ppp$-tori appear in the classification of \cite{MBLMS} and to explicit a Lorentzian metric in the corresponding conformal class.
For example, as already noted by M.Mion-Mouton in \cite{MMM}, constant curvature Lorentzian surfaces have a natural $\ppp$-structure. However, on a torus these structures are linear or singular, consequently they will not be discussed further here. 
Let us give a first example of the kind of correspondence we have in mind:
\begin{example}[Generalized Clifton-Pohl tori] \label{popol}\ 

Let $\Lambda=\{(k\frac \pi2,h\frac \pi2)\in \wP^2\,|\, (k,h)\in \Z^2, k+h\equiv 1\mod2\}$.  
Following \cite{BMT}, we consider  the metric $$\alpha_{0}=\displaystyle {\frac{2dxdy}{\cos^2(x)\sin^2(y)+\sin^2(x)\cos^2(y)}}$$
on  $(\wP\times \wP)\smallsetminus \Lambda$. 
Note that its   lightlike bifoliation is the restriction of the product bifoliation
on  $(\wP\times \wP)\smallsetminus \Lambda$.

The isometry group of $\alpha_0$ is a one dimensional subgroup of $\widetilde {\mrm{PGL}(2,\R})^2$. Its neutral component is composed by the maps $\Phi^t_K:(x,y)\mapsto (h^t(x),h^t(y))$, ie the flow of the vector field $K_H=\sin(2x)\partial_x+\sin(2y)\partial_y$. It contains many other elements that will be helpful latter on: the translations in $\pi\Z^2$, the so-called   
"generic reflections" (the one permuting the lightlike foliations) ie $(x;y)\mapsto (y-\frac \pi2,x+\frac\pi2)$, $(x;y)\mapsto (-y+\frac \pi2,-x+\frac\pi2)$ and their conjugates (each non lightlike geodesic through a saddle point of $K_H$ is fixed by a generic reflection).

Let $\ff\times \gg$ be a $\ppp$-torus of hyperbolic type whose holonomy group $H$ is $\langle  ((-\mrm{id})^k \circ h^{s}\circ \tau^\ell, (-\mrm{id})^k \circ h^{s}\circ \tau^m),(h^{t},h^{t})\rangle$. 
The image of a developing map $D$ of $\ff\times \gg$ in  $\wP\times \wP$ does not contain any point fixed by $H$ therefore  no point of $\Lambda$. Clearly, $H$ is contained in the isometry group of $g_{0}$, therefore the metric $D^*\alpha_0$, the pullback of $\alpha_0$ on the universal cover of the torus, is invariant by the action of the fundamental group and induces a metric on the torus whose lightlike bifoliation is $\ff\times\gg$.
%

This defines a first family of Lorentzian $\ppp$-tori, that we call the Clifton-Pohl\footnote{the classical Clifton-Pohl torus is $(\R^2\smallsetminus\{(0,0)\},\frac{2dxdy}{x^2+y^2})$ modded out by an homothety, but it is isometric to $((-\frac\pi2,\frac\pi2)^2
\smallsetminus\{0\}, \alpha_0)$ modded out by an element of the flow of $K_H$.}
family. Using the notations of \Cref{r.not}, it is defined by the conditions $t_f=t_g$ and $s_f=s_g$.
\end{example}


In \cite{BetM} (see also \cite{MBLMS}, for a text in english) a (almost injective) process is described that associates with any $f:\R\rightarrow \R$ a Lorentzian surface $E_f$ having a (non trivial) Killing field. 
For example, when $f(x)=\sin(2x)$ the surface obtained is the universal cover of $((\wP\times \wP)\smallsetminus \Lambda,\alpha_0)$ given in \Cref{popol}, see \cite[Exemple 3.27]{BetM} for a proof. Hence, the Clifton-Pohl family is the family of tori locally modeled on $E_{\sin(2x)}$. 

More generally, it is proven in \cite{BetM} that any Lorentzian torus with a Killing field is locally modeled on a unique surface $E_f$, for a \emph{periodic} function $f$.
Moreover, the main result of \cite{MBLMS} is that a torus locally modeled on $E_f$ is conformal to one of the tori locally modeled on $E_g$ if and only if the vector fields on the circle induced by $f(x)\partial_x$ and $g(x)\partial_x$ are conjugagte. It is therefore natural to look for functions $f$ such that the conformal class of any torus locally modeled on $E_f$ is a $\ppp$-torus. 
\subsection{Mehidi's tori}
\begin{defi}
Mehidi's tori are the tori locally modeled on a space $E_f$ with $f$  periodic, vanishing and such that  there exists $u>0$ such that $f(x)=0$ implies $|f'(x)|=u$.
\end{defi}
Let $\mathcal T$ be a Lorentzian torus modeled on a surface $E_f$, denote by $\ff$ and $\gg$  its lightlike foliations. Both of them read locally
as the foliation on $S^1\times I$ tangent to the kernel of $2dx-f(x)dy$ (for different intervals $I$ of course), see \cite[Section 2]{MBLMS}).  Hence, if $\mathcal T$ is a Mehidi's torus then for any  compact leaf $L$ of $\ff$ or $\gg$, $|\log(\mathrm{hol}(L))|=t$, where $\mathrm{hol}(L)$ is the linear holonomy of $L$. Since $\mathcal T$ is $S^1$-invariant \Cref{caracproj} implies that $\ff\times\gg$ is a $\ppp$-torus made of two hyperbolic foliations.
%
Its 
reduced holonomy group is therefore conjugated to $\langle  ((-\mrm{id})^k \circ h^{s_ft}, (\mrm{id})^k \circ h^{s_gt}),(h^{t},h^{t})\rangle$, cf. \Cref{r.not}. 


For any $0\leq b<1$, we denote by $(E_{f_b},\alpha_b)$ the Lorentzian surface associated by the process mentioned above to the map $f_b:x\mapsto \sin(2x)(1+b\sin(2x))$. We will call $E_{f_b}$-torus any Lorentzian torus locally modeled on $E_{f_b}$. Clearly, any $E_{f_b}$-torus is a Mehidi's torus. Moreover, 
 \cite[Corollary 5.15]{MBLMS} says that the reciprocal is conformally true, any Mehidi's torus is conformal to a $E_{f_b}$-torus. The following proposition tells us how $t,s_f, s_g$ and $b$ are (implicitly) related. Unfortunately, its proof relies  on arguments developed in \cite{BetM} and \cite{MBLMS} and is not self contained at all.
\begin{prop}
Let $\ff\times \gg$ be a nonproduct $\ppp$-tori satisfying Mehidi's condition. Let $\Gamma=\langle((-\mrm{id})^k \circ h^{s_ft}, (-\mrm{id})^k \circ h^{s_gt}),(h^{t},h^{t})\rangle$  be its marked holonomy group, let  $\ell$ be its number of compact leaves. 
There exists  $b$ in $[0,1)$, determined by the value of $\frac{(s_f-s_g)t}{\ell}$, such that $\ff\times \gg$ is equivalent to the lighlike bifoliation of a $E_{f_b}$-torus.
\end{prop}
\begin{proof}
Since the vector fields $f_0(t)\partial_t$ and $f_b(t)\partial_t$ are conjugate, it follows 
 from \cite[Theorem 5.2]{MBLMS} that $E_{f_b}$ is conformal to $E_{f_0}$, ie  there exists a function $\varphi_b$ on $E_{f_0}$ such that $(E_{f_b},\alpha_b)$ is isometric to $(E_{f_0},e^{\varphi_b}\alpha_0)$. Moreover, $\alpha_b$ (and therefore $\varphi_b$) is invariant by  $\mathrm{Is}_{gen}(E_{f_0})$ the group generated by the generic reflexions of $E_{f_0}$. In particular the lift of $K_H=\sin(2x)\partial_x+\sin(2y)\partial_y$ is a Killing field of $\alpha_b$. The action of $\mathrm{Is}_{gen}(E_{f_0})$ on the set of lightlike geodesics transverse to $K_H$ is simply transitive (see \cite[Proposition 4.1]{BetM}), therefore the isometry group of $E_{f_b}$ is spanned by $\mathrm{Is}_{gen}(E_{f_0})$ and the stabilizer of one of these geodesics.
 
The stabilizer of such a geodesic is isomorphic to the infinite diedral group $\Z/2\Z\ltimes \Z$, see \cite[Proposition 4.1]{BetM}, we denote by $T_b$ a generator of the factor $\Z$.
%
 %
 This isometry preserving $K_H$ and the lightlike bifoliation, it preserves the $\ppp$-structure of $E_{f_0}$ (whose developing map is the universal covering map), therefore it is the lift of an element $\tau_b$  of  
   $\widetilde{\mathrm{PGL}(2,\R)}\times \widetilde{\mathrm{PGL}(2,\R)}$. 
   The action of $\tau_b$ on one  coordinate is clearly trivial ($T_b$ preserves every lightlike geodesic close to $\gamma$) we can assume this coordinate is $y$, while the action of $\tau_b$ on the other coordinate commutes with the flow $h^u$. It means that there exists $s_b\in \R$ and $c\in \Z$ such that $\tau_b$ reads $(x,y)\mapsto (h^{s_bt}x+c\pi, y)$. There are exactly two $K_H$-invariant lightlike geodesics crossing $\gamma$ between $p\in \gamma$ and $T_p(x)$ (because there exists coordinates around $\gamma$ such that $\alpha_b$ reads $2dudv+f_b(u)dv^2$ and $T_b(u,v)=(u+\pi,v)$, see \cite{BetM}), therefore we can assume that $c=1$, hence, $\tau_b= (h^{s_bt}\circ \tau)\times\mathrm {id}$. We can assume $s_b\geq 0$ by changing the orientation of $\widetilde P$.
  Note that $ts_b$ determines $T_b$ that determines $\mathrm{Is}(E_{f_b})$ that determines $b$.

By (the proof of) \cite[Proposition 5.2]{BetM},  one generator of the holonomy of a $E_{f_b}$-torus reads $\gamma T_b^n$ with $\gamma\in \mathrm{Is}_{gen}(E_{f_0})$ and $2n=\ell$ the number of isolated compact leaves, while the other is an element of the flow of $K_H$.
 If follows that $E_{f_b}$-tori are $\ppp$-tori whose marked holonomy group reads $\langle  ((-\mrm {id})^k \circ h^{s_ft}, (-\mrm {id})^k \circ h^{s_gt}),(h^{t},h^{t})\rangle$ with $t\neq 0$ and either $b=0$ or $2\left|\frac{s_f-s_g}{s_b}\right|=\ell$ (the flow of $K_H$ is in $\mathrm{Is}_{gen}(E_{f_0})$).
 %
 \end{proof}

 
\subsection{Parabolic tori}
\begin{example}[Anti-Clifton-Pohl type] 
We consider now the vector field $K_P=\cos^2(x)\partial_x+\cos^2(y)\partial_y$ on $\wP\times \wP$, whose flow reads $(t,x,y)\mapsto (p^t(x),p^t(y))$. It is a Killing field of the metric $$
\beta_0=\frac{2dxdy}{2\cos^2(x)+2\cos^2(y)-\sin(2x)\sin(2y)}.
$$
defined on $\wP\times \wP\smallsetminus \Sigma$, $\Sigma$ being the set of zero of $K_P$. One can check that the universal cover of ($\wP\times \wP\smallsetminus \Sigma,\beta_0)$ is isometric to the surface $E_{\cos^2(x)}$.

We proceed as in the Clifton-Pohl case: we remark that the isometry group of 
$\beta_0$ 
contains any subgroup 
$\langle (p^{s},p^{s}), (p^t,p^t) \rangle$. 
It follows that the bifoliations of $E_{\cos^2(x)}$-tori are exactly the $\ppp$-tori whose reduced holonomy group is conjugate to some $\langle (p^{s},p^{s}), (p^t,p^t) \rangle$.

As before, we enlarge our family of model spaces. Let $v:x\mapsto \cos^2(x)(1+\frac 12\cos^2(x))$ and $E_v$ the  model space associated to it.
\end{example}
\begin{prop}
Let $\ff\times\gg$ be a nonproduct $\ppp$-torus of parabolic type ie whose marked holonomy group reads 
$\langle (p^{s_f},p^{s_g}), (p^1,p^1) \rangle$. If $s_f=s_g$ then $\ff\times \gg$ is equivalent to the lightlike bifoliation of a $E_{\cos^2(x)}$-torus otherwise it is equivalent to the lightlike bifoliation of a $E_{v}$-torus.
\end{prop}


\begin{proof}
Let $\mathcal T$ be a $E_f$-torus whose lightlike foliation is a parabolic $\ppp$-torus $\ff\times\gg$. 
The holonomy of any isolated compact leave of $\ff\times \gg$ is therefore the germ of a parabolic projective transformation. Since, the foliations $\ff$ and $\gg$ are locally defined by the form $2dx-f(x)dy$ (see \cite{MBLMS}), the vector field $f(x)\partial_x$ has only parabolic zeros. 
By \cite[Theorem 5.2]{MBLMS}, the conformal class of $\mathcal T$ is determined by the vector field on the circle induced by $f(x)\partial_x$ (remember that $f$ is periodic). More precisely, a $E_f$-torus is conformal to a some $E_j$-torus if and only if the vector fields on the circle given by $f(x)\partial_x$ and $j(x)\partial_x$ are conjugate.  Vector fields on the circle with parabolic zeros are classified in \cite{Nigel}: they are conjugate to a lift to a finite cover of $\R/\pi\Z$  of the vector fields  $\cos^2(x)\partial_x$ or  $\lambda v(x)\partial_x, \lambda\in\R^*$. By \cite[Theorem 5.2]{MBLMS} again, up to a conformal factor, $\mathcal T$ is a $E_{\cos^2(x)}$-torus or a $E_{v}$-torus.
\end{proof}

\subsection{General case}
Let $\ff\times\gg$ be a nonproduct $\ppp$-torus that is neither the lightlike bifoliation of a parabolic torus nor of a $E_{f_b}$-torus. 
There exists a $1$-periodic function $f$ such that $\ff\times\gg$ is the lightlike bifoliation of a $E_f$-torus.  Comparing the holonomy groups of $\ff$ and $\gg$, we see that there exist $u$ and $v$ in $\R$ such that $f(u)=f(v)=0$ but $|f'(u)|\neq |f'(v)|$. Then, according to \Cref{caracproj}, the "horizontal" lightlike foliation of the simplest $E_f$-torus, that is $(\R^2, 2dxdy+f(y)dx^2)/\Z^2$, has no transversely projective structure and this torus is not a $\ppp$-torus. Consequently, it seems difficult to extend  further our correspondence.

\bigskip
\begin{tabular}{ll}
 Address: & Univ. Bordeaux, IMB, UMR 5251, F-33400 Talence, France\\
& CNRS, IMB, UMR 5251, F-33400 Talence, France\\
\\
E-mail:&{\tt pierre.mounoud@math.u-bordeaux.fr}\\
& \tt nicolas.gourmelon@math.u-bordeaux.fr
\end{tabular}
\end{document}